\documentclass[11pt,a4paper]{article}
\usepackage[margin=24mm,top=23mm,bottom=24mm,headheight=15pt,headsep=7mm,footskip=12mm]{geometry}
\usepackage[T1]{fontenc}
\usepackage{amsmath,amssymb,amsthm,mathpazo}
\usepackage[scaled=.9]{helvet}
\usepackage{microtype,xcolor,fancyhdr,booktabs}
\usepackage{tikz}
\definecolor{ink}{HTML}{172838}
\definecolor{accent}{HTML}{006574}
\definecolor{muted}{HTML}{486175}
\definecolor{pale}{HTML}{EDF5F5}
\usepackage[colorlinks=true,linkcolor=accent,citecolor=accent,urlcolor=accent,pdftitle={A half-plane bound for spectral zeta zeros on round spheres}]{hyperref}
\hypersetup{bookmarksdepth=2,pdfauthor={Hao Xu and Jingyuan Xu}}
\makeatletter
\renewcommand\section{\@startsection{section}{1}{\z@}{-3.1ex plus -.7ex minus -.2ex}{1.25ex plus .2ex}{\normalfont\Large\bfseries\color{accent}}}
\renewcommand\subsection{\@startsection{subsection}{2}{\z@}{-2.2ex plus -.7ex minus -.2ex}{.75ex plus .2ex}{\normalfont\large\bfseries\color{ink}}}
\makeatother
\newtheorem{theorem}{Theorem}[section]
\newtheorem{proposition}[theorem]{Proposition}
\newtheorem{corollary}[theorem]{Corollary}
\newtheorem{lemma}[theorem]{Lemma}
\renewcommand{\Re}{\operatorname{Re}}
\renewcommand{\Im}{\operatorname{Im}}
\newcommand{\la}{\lambda}

\newcommand{\diff}{\,\mathrm{d}}
\newcommand{\R}{\mathbb R}
\newcommand{\C}{\mathbb C}
\newcommand{\FP}{\operatorname{FP}}
\newcommand{\doi}[1]{\href{https://doi.org/#1}{\texttt{#1}}}
\begin{document}
\color{ink}
\thispagestyle{plain}
\noindent{\sffamily\small\bfseries\color{accent} SPECTRAL GEOMETRY \quad / \quad ANALYTIC NUMBER THEORY}\par
\vspace{.6em}
\noindent{\fontsize{23}{27}\selectfont\bfseries\raggedright A half-plane bound for\\ spectral zeta zeros on round spheres\par}
\vspace{.5em}
\noindent{\large\textbf{Hao Xu} and \textbf{Jingyuan Xu}\par}
\par\medskip
\noindent\textbf{Abstract.}
On the unit circle, $Z_1(s)=2\zeta(s)$ makes the Riemann hypothesis
equivalent to the assertion that every nonreal zero of $Z_1$ has real
part at least $1/2$. For the unit round sphere $S^n$ we study
$Z_n(s)=\operatorname{Tr}'(-\Delta_{S^n})^{-s/2}$, omitting the constant
mode. We give a computer-assisted proof that for every integer $n\ge2$
all nonreal zeros of $Z_n$ satisfy $\Re s>1/2$. A signed moment bounds
the number of sign changes in real-axis data, including at possible
cancellations of poles. This reduces the proof to a winding number.
For $2\le n\le24$ we compute it by interval arithmetic. For
$n\ge25$ we deform two integral representations continuously in the
dimension parameter and determine the winding by matching their
arguments.

\addtocontents{toc}{\protect\par\protect\addvspace{15pt}\protect\noindent{\protect\color{accent}\protect\sffamily\protect\bfseries\protect\normalsize Main results and background}\protect\par\protect\nobreak}
\section{Main results}\label{sec:introduction}
Let $-\Delta$ be the nonnegative scalar Laplacian on the unit round
sphere $S^n$, $n\ge1$. We omit the constant mode and use the frequency
variable $s$. Let $Z_n$ denote the meromorphic continuation of the spectral
zeta function defined for $\Re s>n$ by
\begin{equation}\label{eq:spec}
 \begin{gathered}
 Z_n(s)=\operatorname{Tr}'(-\Delta)^{-s/2}
       =\sum_{k\ge1}d_{n,k}\lambda_k^{-s/2},\\[4pt]
 \lambda_k=k(k+n-1),\qquad
 d_{n,k}=\frac{(2k+n-1)(k+n-2)!}{k!(n-1)!}.
 \end{gathered}
\end{equation}
\begin{theorem}[Strict half-plane bound]\label{con:strict}
For every integer $n\ge2$,
\[
 \boxed{\quad Z_n(\rho)=0,\qquad \Im\rho\ne0
              \quad\Longrightarrow\quad \Re\rho>\tfrac12.\quad}
\]
\end{theorem}

Since $Z_n(1/2)<0$ by Theorem~\ref{th:sign}, the entire line is
zero-free for $n\ge2$. On the circle $Z_1=2\zeta$, and Hardy's
theorem \cite{Hardy} gives infinitely many zeros on that line.

Theorem~\ref{con:strict} settles the case of $S^n$, $n\ge2$, in
our conjecture for all compact rank-one symmetric spaces
\cite[Conjecture~1.1]{XuXuRank}.
\begin{theorem}[The two- and three-spheres]\label{th:small}
For $n=2,3$ the strict bound holds, and every real zero of $Z_n$ is
simple. The following lists are exhaustive.
\begin{itemize}
\item For $Z_2$ there is one zero in $(-2j-1,-2j)$ for each $j\ge1$.
\item For $Z_3$ there is one zero in $(1,3)$, a zero at each $-2j$ for $j\ge1$, one zero in $(-2,-1)$, and one in $(-2j-1,-2j)$ for each $j\ge2$.
\end{itemize}
\end{theorem}
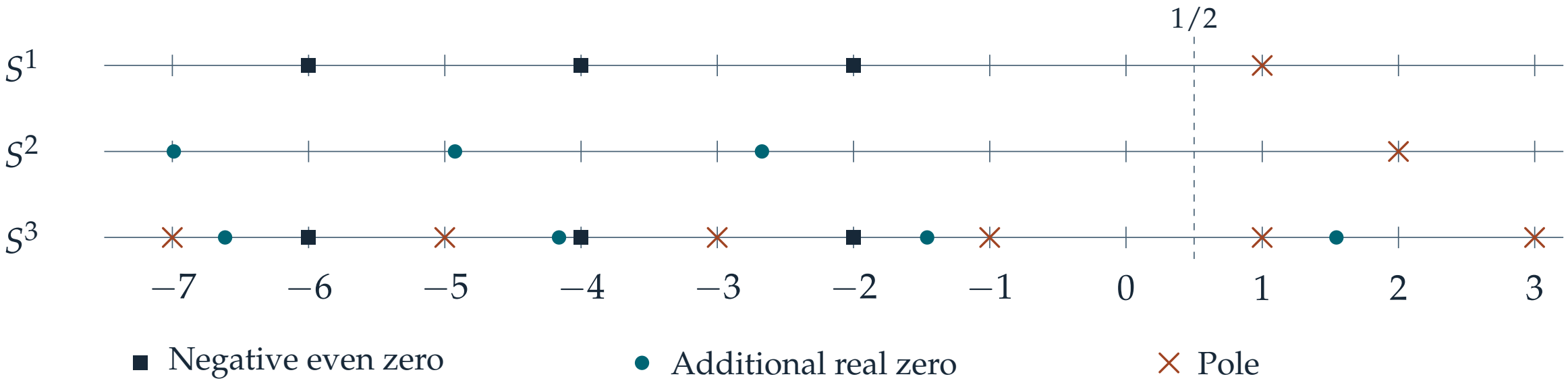
\begin{center}
\begingroup
\definecolor{pole}{HTML}{A04423}
\setlength{\unitlength}{1pt}
\newcommand{\realpole}[2]{\put(#1,#2){\makebox(0,0){\color{pole}\small$\boldsymbol\times$}}}
\newcommand{\extra}[2]{\put(#1,#2){\color{accent}\circle*{4.4}}}
\newcommand{\exactz}[2]{\put(#1,#2){\makebox(0,0){\color{ink}\rule{4.1pt}{4.1pt}}}}
\begin{picture}(445,107)
\small
\put(8,90){\makebox(0,0)[l]{$S^1$}}\put(8,66){\makebox(0,0)[l]{$S^2$}}\put(8,42){\makebox(0,0)[l]{$S^3$}}
{\color{muted}\linethickness{0.32pt}
\multiput(36,42)(0,24){3}{\line(1,0){407}}
\multiput(55,39)(38,0){11}{\line(0,1){6}}
\multiput(55,63)(38,0){11}{\line(0,1){6}}
\multiput(55,87)(38,0){11}{\line(0,1){6}}
\multiput(340,36)(0,4){16}{\line(0,1){2}}
}
\put(340,103){\makebox(0,0){\scriptsize$1/2$}}
\put(55,28){\makebox(0,0){$-7$}}\put(93,28){\makebox(0,0){$-6$}}
\put(131,28){\makebox(0,0){$-5$}}\put(169,28){\makebox(0,0){$-4$}}
\put(207,28){\makebox(0,0){$-3$}}\put(245,28){\makebox(0,0){$-2$}}
\put(283,28){\makebox(0,0){$-1$}}\put(321,28){\makebox(0,0){$0$}}
\put(359,28){\makebox(0,0){$1$}}\put(397,28){\makebox(0,0){$2$}}\put(435,28){\makebox(0,0){$3$}}
\exactz{93}{90}\exactz{169}{90}\exactz{245}{90}\realpole{359}{90}
\extra{55.409}{66}\extra{133.852}{66}\extra{219.460}{66}\realpole{397}{66}
\exactz{93}{42}\exactz{169}{42}\exactz{245}{42}
\extra{69.713}{42}\extra{162.854}{42}\extra{265.530}{42}\extra{379.689}{42}
\realpole{55}{42}\realpole{131}{42}\realpole{207}{42}\realpole{283}{42}\realpole{359}{42}\realpole{435}{42}
\exactz{46}{7}\put(54,7){\makebox(0,0)[l]{\footnotesize Negative even zero}}
\extra{186}{7}\put(194,7){\makebox(0,0)[l]{\footnotesize Additional real zero}}
\realpole{333}{7}\put(341,7){\makebox(0,0)[l]{\footnotesize Pole}}
\end{picture}
\endgroup
\par\smallskip{\small Real zeros and poles in $[-7.5,3.2]$. The dotted line marks $\Re s=1/2$.}
\end{center}

\noindent The proofs of Theorems~\ref{con:strict} and~\ref{th:small}
conclude in Sections~\ref{sec:match} and~\ref{sec:count}, respectively.

\subsection{Classical properties of \texorpdfstring{$Z_n$}{Zn}}\label{sec:classical}
\begingroup
\setlength{\abovedisplayskip}{7pt plus 2pt minus 2pt}
\setlength{\belowdisplayskip}{7pt plus 2pt minus 2pt}
\noindent\textbf{Spectrum and normalization.}
The spherical harmonics of degree $k$ form an eigenspace of dimension $d_{n,k}$ \cite[\S1.1]{Polt}. The prime omits the constants. Write $\zeta_{-\Delta}$ for the zeta function in the eigenvalue convention and $Z_{n,R}$ for the frequency zeta function on a sphere of radius $R>0$. Then
\[
 \zeta_{-\Delta}(z)=\operatorname{Tr}'(-\Delta)^{-z}=Z_n(2z),
 \qquad Z_{n,R}(s)=R^s Z_n(s).
\]
Thus $\Re s=1/2$ corresponds to $\Re z=1/4$. Rescaling replaces $\la_k$ by $\la_k/R^2$ and preserves all zeros and poles with their orders. On $S^1$, $\la_k=k^2$ and $d_{1,k}=2$, so $Z_1(s)=2\zeta(s)$.

\medskip\noindent\textbf{Convergence and real values.}
Write $s=\sigma+it$ and $C_n=2/(n-1)!$. Since $d_{n,k}\sim C_n k^{n-1}$ and $\sqrt{\la_k}\sim k$, the absolute values of the summands are asymptotic to $C_n k^{n-1-\sigma}$. The series converges absolutely and locally uniformly for $\sigma>n$. It diverges for $\sigma\le n$ even without absolute values. Indeed, choose $c>1$ with $|t|\log c<\pi/3$. For $N\le k\le cN$ the phases lie in an arc of length at most $|t|\log c$, since $\sqrt{\la_k/\la_N}\le k/N$. Projection onto the middle direction bounds the modulus of the block sum below by a positive constant times $N^{n-\sigma}$, contradicting the Cauchy criterion.

For real $\sigma>n$, the series is positive. For each integer $r\ge1$, termwise differentiation gives
\[
 (-1)^r Z_n^{(r)}(\sigma)
 =\sum_{k\ge1}d_{n,k}\bigl(\log\sqrt{\la_k}\bigr)^r\la_k^{-\sigma/2}>0.
\]
The logarithmic factors preserve local uniform convergence. Thus $Z_n$ decreases strictly on $(n,\infty)$. By continuation, $Z_n(\bar s)=\overline{Z_n(s)}$, so conjugate zeros have equal multiplicity.

\medskip\noindent\textbf{A zero-free region on the right.}
Since $\la_1=n$ and $d_{n,1}=n+1$, we have
\[
 \left|\frac{n^{s/2}Z_n(s)}{n+1}-1\right|
 \le \sum_{k\ge2}\frac{d_{n,k}}{n+1}\left(\frac{n}{\la_k}\right)^{\sigma/2}
 \longrightarrow 0\qquad(\sigma\to+\infty).
\]
Dominated convergence applies with any fixed $\sigma_0>n$ as a lower bound for $\sigma$. Thus $Z_n(s)\ne0$ for all sufficiently large $\sigma$, uniformly in $t$.

\medskip\noindent\textbf{Heat trace and meromorphic continuation.}
The full heat trace $H(u)=1+\sum_{k\ge1}d_{n,k}e^{-u\la_k}$ includes the constant mode. The gamma integral and the heat expansion \cite{MP,Polt} give
\[
 \Gamma(s/2)Z_n(s)=\int_0^\infty u^{s/2-1}(H(u)-1)\diff u\quad(\sigma>n),
 \qquad H(u)\sim\sum_{j\ge0} A_j\,u^{j-n/2}\quad(u\downarrow0).
\]
The integral over $[1,\infty)$ is entire by exponential decay. On $(0,1)$ subtract the first $J$ terms of the expansion of $H$. The remainder is $O(u^{J-n/2})$, so for $\sigma>n-2J$ we obtain
\[
 \Gamma(s/2)Z_n(s)=\sum_{j=0}^{J-1}\frac{2A_j}{s-n+2j}-\frac{2}{s}+E_J(s),
\]
where $E_J$ is holomorphic there and $-2/s$ comes from omitting the constant mode. Taking $J$ arbitrarily large continues $Z_n$ meromorphically to $\C$.

\medskip\noindent\textbf{Poles and residues.}
The only possible poles are simple and occur at $s_j=n-2j$ for integers $j\ge0$. If $s_j\notin\{0,-2,-4,\ldots\}$ the residue is $2A_j/\Gamma(s_j/2)$. In particular,
\[
 A_0=\frac{\operatorname{vol}(S^n)}{(4\pi)^{n/2}}=\frac{\Gamma(n/2)}{(n-1)!},
 \qquad \operatorname*{Res}_{s=n}Z_n(s)=\frac{2}{(n-1)!}.
\]
The volume formula and the duplication formula give the second expression for $A_0$. Section~\ref{sec:pos} proves that every positive $s_j$ is a pole with positive residue. For even $n$ these are the only poles. For odd $n$ a negative odd integer $s_j$ is a pole exactly when $A_j\ne0$. For example, Polterovich \cite[\S1.2 and Eq.~(1.3.4)]{Polt} gives
\[
 A_j(S^3)=\frac{\sqrt\pi}{4j!},\qquad
 A_j(S^5)=\frac{4^{j-3}(6-j)\sqrt\pi}{3j!}.
\]
Thus every negative odd integer is a pole for $S^3$, whereas $s=-7$ is regular for $S^5$.

\medskip\noindent\textbf{Special values and the determinant.}
At $s=-2m$ for integers $m\ge0$, $\Gamma(s/2)$ has residue $2(-1)^m/m!$. Dividing by this factor gives regularity and the following values \cite[\S7]{MP}.
\[
\begin{array}{c|cc}
 & Z_n(0)&Z_n(-2m),\quad m\ge1\\ \hline
 n\ \text{odd}&-1&0\\[2pt]
 n\ \text{even}&A_{n/2}-1&(-1)^m m!\,A_{n/2+m}
\end{array}
\]
In odd dimensions this proves vanishing at negative even integers without determining multiplicity. For $S^2$, \cite[Eq.~(1.4.4)]{Polt} gives $A_1=1/3$, $A_2=1/15$ and $A_j>0$ by the Bernoulli signs. Thus $Z_2(0)=-2/3$, $Z_2(-2)=-1/15$ and the signs at negative even integers alternate. The zeta-regularized determinant with the zero mode omitted is
\[
 \det{}'(-\Delta)=\exp\bigl(-\zeta_{-\Delta}'(0)\bigr)=\exp\bigl(-2Z_n'(0)\bigr).
\]

\noindent\textbf{Hurwitz zeta expansion.}
For $n\ge2$ put $b=n-1$, $a=b/2$, $x=k+a$ and $L_0=\lfloor(n-2)/2\rfloor$. Pairing the factors of the multiplicity about $x$ gives
\[
 \la_k=x^2-a^2,\qquad
 d_{n,k}=C_n x^{n-1}\prod_{h=1}^{L_0}\left(1-\frac{(a-h)^2}{x^2}\right)
   =C_n x^{n-1}\sum_{\ell=0}^{L_0}c_\ell x^{-2\ell},\qquad c_0=1.
\]
For an integer $K\ge1$ put $X=K+a$. With $(v)_0=1$ and $(v)_j=v(v+1)\cdots(v+j-1)$, expand $(1-a^2/x^2)^{-s/2}$ for $k\ge K$ as in \cite{CM,Teo}. This yields
\begin{equation}\label{eq:hz}
 Z_n(s)=\sum_{k=1}^{K-1}d_{n,k}\la_k^{-s/2}
  + C_n\sum_{\ell=0}^{L_0}c_\ell\sum_{j\ge0}
   \frac{(s/2)_j a^{2j}}{j!}\zeta(s+1-n+2\ell+2j,X).
\end{equation}
Here $\zeta(w,X)=\sum_{r\ge0}(r+X)^{-w}$ for $\Re w>1$. Absolute convergence justifies the interchange for $\sigma>n$. On any compact set of $s$, the rising factorial divided by $j!$ grows at most polynomially in $j$ and the Hurwitz factor is $O(X^{-2j})$ for large $j$. Since $a/X<1$, the tail converges normally. We interpret the finitely many singular terms by meromorphic continuation.

In particular $Z_n(-2m)\in\mathbb Q$ for every integer $m\ge0$ \cite[Corollary~2.17]{Teo}. For $j\le m$ the Hurwitz argument is a nonpositive integer $-q$, so $\zeta(-q,X)=-B_{q+1}(X)/(q+1)$ is rational by the Bernoulli polynomial formula \cite[\S25.11]{DLMF}. For $j>m$, $(s/2)_j$ vanishes at $s=-2m$. Only a pole of the Hurwitz factor can cancel this zero. Its residue is $1$, so the product then equals the derivative of $(s/2)_j$ at $s=-2m$ by continuity. This derivative, the coefficients and the finite sum are all rational.

\medskip\noindent\textbf{Growth and symmetry.}
On every fixed vertical strip $Z_n(\sigma+it)$ grows at most polynomially as $|t|\to\infty$. For $n\ge2$, truncate the binomial expansion before $j=J$ with $\sigma+2J>n$ throughout the closed strip. Taylor's integral remainder for $(1-u)^{-s/2}$ at $u=a^2/x^2$ is $O((1+|s|)^J u^J)$ uniformly since $u\le(a/X)^2<1$. Its weighted sum is $O((1+|s|)^J)$, and the finitely many Hurwitz terms have polynomial growth by Euler--Maclaurin summation \cite[\S25.11]{DLMF}. For $n=1$ use $Z_1=2\zeta$. The Riemann functional equation reflects the nonreal zeros of $Z_1$ across $\Re s=1/2$. In higher dimensions the functional relation in \cite{CMF} involves an auxiliary series and gives no such reflection for $Z_n$.
\par\endgroup

\clearpage
\subsection{The geometric observation and the circle \texorpdfstring{$S^1$}{S1}}
The critical line is the perpendicular bisector of the segment from $0$ to $1$ in $\C$. The M\"obius map $M(s)=(s-1)/s$ is classical. Powers of $M(\rho)$ enter the sums over Riemann zeros in Li's criterion \cite{Li,BL}. For $s\ne0$ its modulus is the ratio of the distances to the two points,
\[
 |M(s)|=\frac{|s-1|}{|s|},\qquad
 |M(s)|=1\quad\Longleftrightarrow\quad \Re s=\tfrac12 .
\]
Since $Z_1(s)=2\zeta(s)$, identifying $\C$ with $\R^2$ gives the geometric form of the Riemann hypothesis
\[
 \boxed{\quad \mathrm{RH}\quad\Longleftrightarrow\quad
 M(\rho)\in S^1\ \text{for every nonreal zero $\rho$ of $Z_1$}.\quad}
\]
Even the condition $|M(\rho)|\le1$ for all such zeros implies RH. Indeed, it gives $\Re\rho\ge1/2$, and applying the same bound to the reflected zero $1-\overline\rho$ gives $\Re\rho\le1/2$. Hardy's theorem \cite{Hardy} places infinitely many images on the circle unconditionally. The real zeros of $Z_1$ are exactly $-2,-4,\ldots$, all simple, by the zeta functional equation for $s<0$, the alternating series for $0<s<1$, and $Z_1(0)=-1$.

For $n\ge2$ the weak bound $\Re\rho\ge1/2$ is immediate from
Theorem~\ref{con:strict}. The reflection argument for the circle
does not extend to these spectra. Indeed, Section~\ref{sec:right}
proves that $Z_n$ has nonreal zeros with $\Re\rho>n$.

\subsection{An explicit transformation into \texorpdfstring{$\R^{n+1}$}{R to the power n+1}}
Fix $u=(u_1,\ldots,u_n)\in S^{n-1}$ independently of the spectrum. Write $s=\sigma+it$ and $r^2=\sigma^2+t^2$. Define $T_{n,u}\colon\C\setminus\{0\}\to\R^{n+1}$ by
\[
 \boxed{\quad T_{n,u}(s)
  =\left(1-\frac{\sigma}{r^2},\frac{tu_1}{r^2},\ldots,\frac{tu_n}{r^2}\right)
  =\bigl(\Re M(s),\,\Im M(s)\,u\bigr).\quad}
\]
For $n=1$ and $u=1$ this is precisely $M$ in real coordinates. In every dimension, $\sum_j u_j^2=1$ gives
\[
 \|T_{n,u}(s)\|^2
 =\left(1-\frac{\sigma}{r^2}\right)^2+\frac{t^2}{r^4}
 =1+\frac{1-2\sigma}{r^2}.
\]
Thus the two open half-planes and their common boundary have distinct images relative to $S^n=\{x\in\R^{n+1}:\|x\|=1\}$.
\[
 \begin{array}{c|ccc}
  \Re s & <1/2 & =1/2 & >1/2\\ \hline
  T_{n,u}(s) & \text{outside the unit ball} & \text{on } S^n & \text{inside the unit ball}
 \end{array}
\]
For fixed $u$ the image lies in a meridian plane. As $u$ varies, the critical line sweeps out $S^n$ except for $(1,0,\ldots,0)$, since $M^{-1}(w)=1/(1-w)$ for $w\ne1$. For example, $T_{n,u}((1+i)/2)=(0,u)$ traces the equator.

\begin{corollary}[Geometric form of the bound]\label{con:main}
For $n\ge2$ every nonreal zero $\rho$ of $Z_n$ lies in the closed
half-plane $\Re\rho\ge1/2$. More precisely, for every $u\in S^{n-1}$,
\[
 \|T_{n,u}(\rho)\|<1 .
\]
\end{corollary}
\begin{proof}
By the norm identity, the strict inequality is equivalent to
$\Re\rho>1/2$, which is Theorem~\ref{con:strict}. Replacing both
inequalities by weak ones gives the corresponding closed-ball
formulation.
\end{proof}

\clearpage
\subsection{How the proof works}\label{sec:overview}
There are infinitely many real zeros to the left of $1/2$. To exclude
nonreal zeros there, we compare two counts in a large left half-disk.
The argument principle gives the total number of zeros after we
account for the poles. Independently, signs on the real axis force a
minimum number of real zeros. The two counts agree.

\paragraph{The common reduction.}
Sections~\ref{sec:pos} and~\ref{sec:formula} describe the real poles
and give a contour formula for the values and residues on the real
axis. In Section~\ref{sec:left} we choose a Hurwitz zeta function
$F_n$ such that $G_n=Z_n/(C_n F_n)$ approaches one on large left
semicircles. Here $C_n=2/(n-1)!$. Consequently the variation of the
argument along the diameter $\Re s=1/2$ determines the winding of
$G_n$ on the full contour.

In Section~\ref{sec:momentcriterion} we express the real-axis data
as moments of a signed weight. Bounding their sign changes gives a
lower bound on the real zero count even when a possible pole is
removable. If the boundary is free of zeros and the winding is $w_n$,
the number of nonreal zeros to its left is at most
$w_n+\lceil n/2\rceil$. Thus in each dimension we must exclude
boundary zeros and show that $w_n=-\lceil n/2\rceil$.

\paragraph{Computing the winding.}
For $2\le n\le24$ we bound the infinite rays and enclose the image
of every point of the intervening segment by interval arithmetic.
For $n\ge25$ we vary $b=n-1$ continuously in a pair of integrals,
keeping the two parity choices separate. This lets us choose a
continuous argument for all real $b\ge24$ at once. We fix the
integer ambiguity in that argument by taking $b\to\infty$ at one
height. The argument principle itself is used only in integer
dimensions.

\begin{center}
\small\renewcommand{\arraystretch}{1.17}
\begin{tabular}{@{}lll@{}}
\toprule
Dimensions & Boundary argument & Sections\\
\midrule
$2,3$ & Separate tail bounds and exact real zero counts
 & \ref{sec:high2}--\ref{sec:count}\\
$4\le n\le24$ & A common tail bound and 21 certified windings
 & \ref{sec:tail}--\ref{sec:comp}\\
$n\ge25$ & Continuous deformation and phase matching
 & \ref{sec:transition}--\ref{sec:match}\\
\bottomrule
\end{tabular}
\end{center}

Sections~\ref{sec:right} and~\ref{sec:examples} locate nonreal zeros
to the right and discuss the sharpness of the lower bound.
Figure~\ref{fig:zeros} shows the zeros of $Z_2$ and $Z_3$ between
heights $1$ and $200$ on the same scale.
Section~\ref{sec:applications} gives two applications.

\medskip
\noindent{\bf Disclosure of AI assistance.}
GPT was used as an assistive tool for literature search
and proof development.
The authors take full responsibility for all content of this paper.

\clearpage

\setcounter{tocdepth}{1}
\begingroup
\setlength{\parskip}{0pt}
\small
\hypersetup{linkcolor=ink}
\tableofcontents
\endgroup
\clearpage

\section{Historical background}
\subsection{From arithmetic zeros to the heat trace}
Riemann's 1859 memoir \cite{Riemann} put the complex zeros of $\zeta$ at the center of the prime-counting problem. The circle enters by a different route. Fourier modes $e^{ik\theta}$ have eigenvalues $k^2$, so the two modes at each positive frequency give $2\sum_{k\ge1}k^{-s}$. This exact coincidence explains why the normalization in \eqref{eq:spec} is useful. The higher-dimensional frequencies $\sqrt{k(k+n-1)}$ and their multiplicities change the Dirichlet series. An analogy with RH needs a separate argument for its proposed geometry.

In 1949 Minakshisundaram studied a zeta kernel on the sphere \cite{Min}. Its diagonal is constant by rotational invariance. Integration of that diagonal converts the kernel into a spectral trace, with a volume factor as discussed in \cite[\S5]{DeN}. In the same year Minakshisundaram and Pleijel \cite[\S7, p.~255]{MP} studied the Laplacian on closed manifolds. Their theorem already gives $Z(0)=-1$ and $Z(-2j)=0$ for $j\ge1$ on connected closed manifolds of odd dimension, in our normalization. In even dimension the corresponding values involve integrated heat coefficients. These facts predate explicit Hurwitz expansions on the sphere.

\subsection{Explicit formulas on spheres}
Cahn and Wolf \cite[\S\S9--10]{CW} studied the heat trace on compact symmetric spaces of rank one in 1976. They used the term \emph{zeta function} for a heat trace, whose Mellin transform appears in Section~\ref{sec:classical}. Ikeda \cite{Ike88} treated differential forms on standard spheres. In 1994 Carletti and Monti Bragadin studied polynomially weighted Dirichlet series \cite{CMP} and gave a Hurwitz zeta expansion for the scalar sphere spectrum \cite{CM}. Completing the square in the eigenvalue is also the basis for our numerical calculations.

Carletti and Monti Bragadin \cite[Corollary, p.~267]{CMF} subsequently gave a functional relation involving gamma factors and an auxiliary Bessel series. The arguments $-v$ and $v-1$ in their eigenvalue convention correspond here to $-2v$ and $2v-2$. They sum to $-2$, and the auxiliary factor would itself require control of zeros and poles. This identity gives no reflection of the zeros of $Z_n$ about $\Re s=1/2$.

Camporesi \cite{Camp} studied continuation on compact symmetric spaces of rank one, and Ikeda \cite{Ike00} studied spectral zeta functions in that setting. Polterovich \cite[Theorems 1.3.1 and 1.4.1]{Polt} gave formulas for spherical heat coefficients. Gilkey and Miatello \cite[Lemma 3.2]{GM} obtained an eventual sign in even dimension. We explain its consequence for real zeros in Section~\ref{sec:negative}.

Mizuno \cite[Eq.~(2)]{Miz} expressed the sphere function in terms of a two-variable Dirichlet series. The functional equation there concerns that auxiliary series. Hattori \cite[Theorem 2.1]{Hat} gave a recursion for spherical residues. Teo \cite[Theorems 2.9, 2.13, 2.15, 2.16 and Corollary 2.17]{Teo} revisited the Hurwitz expansion, residues, special values in odd dimensions and rationality at nonpositive integers in the eigenvalue variable. For further context see \cite{DeN,Haj,Awon}.

\subsection{Scope of the comparison}
The operator and the exponent matter in comparing zero sets. We use the positive spectrum of the unshifted scalar Laplacian, with multiplicities. Adding a constant to each eigenvalue changes the Dirichlet series. A related connection between spectral zeta functions of graphs and the Riemann hypothesis \cite{FK} concerns a different family. The unit-circle identity, continuation and special values above are established antecedents. A formula for a special value can force a particular zero, while an interval count also requires control between the special arguments.

In the sources examined we found no matching statement of the strict bound in Theorem~\ref{con:strict} or of the full counts in Theorem~\ref{th:small}, in either normalization. This comparison is selective and does not establish priority.

\addtocontents{toc}{\protect\par\protect\addvspace{15pt}\protect\noindent{\protect\color{accent}\protect\sffamily\protect\bfseries\protect\normalsize Reduction to a winding number}\protect\par\protect\nobreak}
\section{Positive poles and positive real zeros}\label{sec:pos}

The heat expansion gives a list of possible positive poles.
To determine which ones occur and how many zeros lie between them,
we examine the multiplicity polynomial.

\subsection{Residues from the multiplicity polynomial}
Write $v=s/2$ and assume $n\ge2$. In the variable $s$ a residue is twice the corresponding residue in $v$, since $(v-v_0)^{-1}=2/(s-2v_0)$. See \cite[Remark 2.10]{Teo} for a separate factor-of-two correction to an earlier formula in the variable $v$. Set \(b=n-1\), \(D=b!\), \(\lambda(x)=x(x+b)\) and extend \(d_{n,k}\) to the polynomial
\[
d_n(x)=\frac{2x+b}{D}\prod_{j=1}^{b-1}(x+j).
\]
Write \(g_n(\lambda(x))=d_n(x)/(2x+b)\) for \(x>0\). The poles on the positive axis are determined by
\[
\int_1^\infty d_n(x)\lambda(x)^{-v}\,dx
=\int_n^\infty g_n(\lambda)\lambda^{-v}\,d\lambda .
\]
Indeed, Euler--Maclaurin summation shows that the difference between the series and this integral extends holomorphically to \(\Re v>0\). The derivative of order \(q\) of the summand in \(x\) is \(O(x^{n-1-2\Re v-q})\), locally uniformly in \(v\), so an even \(q>n\) suffices for the remainder. A term \(c\lambda^{r-1}\) with \(r>0\) in the large-\(\lambda\) expansion of \(g_n\) gives \(c n^{r-v}/(v-r)\), with residue \(2c\) in the \(s\) variable.

\subsection{Positivity in even and odd dimensions}
For \(n=2m\), pairing factors gives
\[
D g_n(\lambda)=\prod_{j=1}^{m-1}\bigl(\lambda+j(b-j)\bigr).
\]
All coefficients are positive. For \(n=2m+1\), \(m\ge1\), the corresponding formula is
\[
D g_n(\lambda)=\lambda^{m-1/2}A_m(1/\lambda),\qquad
A_r(z)=\sqrt{1+m^2z}\prod_{j=1}^{r-1}\bigl(1+(m^2-j^2)z\bigr)
\quad(1\le r\le m).
\]
We show inductively that the coefficients of \(A_r\) through degree \(r\) are positive. The constant term is 1. For \(r>1\), multiplication of \(A_{r-1}\) by \(1+(m^2-(r-1)^2)z\) gives positivity through degree \(r-1\). For the coefficient of degree \(r\), use
\[
\sqrt{1+m^2 z}=1+\frac z\pi\int_0^{m^2}
\sqrt{\frac{m^2-u}{u}}\,\frac{du}{1+uz}.
\]
This identity follows by substituting \(u=m^2\sin^2\theta\). The coefficient of $z^{r-1}$ in $\prod_{j=1}^{r-1}(1+(m^2-j^2)z)/(1+uz)$ is $\prod_{j=1}^{r-1}(m^2-j^2-u)$, by the geometric series. Expanding at zero and then putting \(y=\sqrt{m^2-u}\) gives
\[
[z^r]A_r(z)
=\frac{2}{\pi}\int_0^m
\frac{P_r(y)}{\sqrt{m^2-y^2}}\,dy,\qquad
P_r(y)=y^2\prod_{j=1}^{r-1}(y^2-j^2).
\]
On the successive unit intervals from 0 to \(r\) the signs alternate, with the last interval positive. The absolute values of their integrals increase strictly, since away from the roots
\[
\left|\frac{P_r(y+1)}{P_r(y)}\right|
=\frac{y+1}{y}\frac{y+r}{|y+1-r|}>1\qquad (y>0)
\]
and the weight increases. Pairing intervals from the right gives a positive sum. The integrand is also positive on \((r,m)\) when \(r<m\). This proves the induction. The remainder after degree \(m\) in the expansion of \(D g_n\) is \(O(\lambda^{-3/2})\), so it introduces no further positive poles.

Thus the positive poles are precisely $s=n,n-2,\ldots$ down to $1$ or $2$, all simple with positive residues. Between consecutive positive poles the function tends to \(+\infty\) at the left endpoint and \(-\infty\) at the right endpoint. Continuity proves at least $\lfloor(n-1)/2\rfloor$ distinct positive real zeros. The series is positive on $s>n$.

\section{A contour formula and a sign theorem}\label{sec:formula}

We need the values of $Z_n$ at negative even integers and the
residues at possible negative odd poles. The same contour formula
will also supply the sign at $s=1/2$ and the integral representation
used in Section~\ref{sec:transition}.

\subsection{The half-step Abel--Plana formula}
We record the half-step Abel--Plana formula used twice below. For the functions $f$ here, holomorphic on a neighborhood of the closed right half-plane, real on the positive axis and decaying throughout that half-plane as $O((1+|z|)^{-1-\epsilon})$ with $\epsilon>0$, it reads
\begin{equation}\label{eq:half}
 \sum_{j\ge0} f(j+1/2)=\int_0^\infty f(x)\diff x+
 \frac{1}{i}\int_0^\infty\frac{f(it)-f(-it)}{e^{2\pi t}+1}\diff t.
\end{equation}
Indeed, subtract the ordinary Abel--Plana formula for $f(z)$ from the one for $f(z/2)$ \cite[Eq.~(2.10.2)]{DLMF}. In these applications the derivatives of orders $j=1,2$ decay as $O((1+|z|)^{-1-\epsilon-j})$ by differentiation of the polynomial and the powers of linear factors. Thus the right endpoint terms in the finite formula with one Bernoulli correction tend to zero. The terms at zero cancel. After rescaling the first integral correction, use
$2/(e^{4\pi t}-1)-1/(e^{2\pi t}-1)=-1/(e^{2\pi t}+1)$.

\subsection{An integral representation}
For $n=2d$ or $2d+1$, $d\ge1$, recall $a=(n-1)/2$ and $C_n=2/(n-1)!$ from Section~\ref{sec:classical}. Set $\kappa=(-1)^{d-1}C_n$. Use the polynomial
\[
 P(z)=\begin{cases}
 z\displaystyle\prod_{j=1}^{d-1}((j-\tfrac12)^2-z^2)& n=2d,\\
 z^2\displaystyle\prod_{j=1}^{d-1}(j^2-z^2)& n=2d+1.
 \end{cases}
\]
Then $d_n(k)=\kappa P(k+a)$. For real $u>0$ put
\begin{align*}
 A(u)&=\int_0^a P(y)(a^2-y^2)^u\diff y,&
 D_0(u)&=\int_0^a P(y)h(y)(a^2-y^2)^u\diff y,\\
 B(u)&=2\int_0^\infty\frac{|P(it)|(a^2+t^2)^u}{e^{2\pi t}+\eta}\diff t,
 & (h(y),\eta)&=\begin{cases}
 (\tan(\pi y),1)&n\text{ even},\\
 (\cot(\pi y),-1)&n\text{ odd}.
 \end{cases}
\end{align*}
The polynomial removes the interior singularities of $h$, and the integrand of $D_0$ is $O((a-y)^{u-1})$ at $a$.
In fact $B$ is entire in $u$. Both $A$ and $D_0$ are holomorphic for $\Re u>0$ and extend meromorphically. Near $y=a$, set $x=a-y$. The integrands are $x^u H(x,u)$ and $x^{u-1}J(x,u)$, respectively, where $H,J$ are analytic near $x=0$ and entire in $u$. Integrating finitely many Taylor terms and bounding the remainder locally uniformly in $u$ gives continuation to arbitrarily far left half-planes.

\begin{lemma}\label{lem:ap}
As identities of meromorphic functions, with limiting values taken at removable singularities,
\begin{equation}\label{eq:ap}
 \frac{Z_n(-2u)}{\kappa}=
 \begin{cases}
 (A+B)\cos(\pi u)-D_0\sin(\pi u)&n\text{ even},\\
 \sin(\pi u)\bigl(B+D_0-A\tan(\pi u)\bigr)&n\text{ odd}.
 \end{cases}
\end{equation}
\end{lemma}
\begin{proof}
Put $c=a+1/2$ and
$f(z)=P(z)\exp\{u(\operatorname{Log}(z-a)+\operatorname{Log}(z+a))\}$, using principal logarithms and upper boundary values when approaching the cut from above. Initially take $u<-n/2$ real. Apply \eqref{eq:half} to $f(c+z)$. Since $c+1/2=a+1$ and $f(z)=O(|z|^{n-1+2u})$ in $\Re z\ge c$, this gives
\[
 \frac{Z_n(-2u)}{\kappa}
 =\int_c^\infty f(y)\diff y+
 2\Re\int_c^{c+i\infty} f(z)K(z)\diff z,
 \qquad K(z)=-\frac{1}{1+e^{-2\pi i(z-c)}} .
\]
Indeed the second term is $2\int_0^\infty\Im f(c+it)/(e^{2\pi t}+1)\diff t$. For complex continuation replace twice the real part by the sum with its reflected integral, keeping $u$ unchanged. The correction is entire in $u$ by exponential decay.

Continue the first integral separately using the incomplete beta expression below, and now take $u>0$ away from poles. Move the vertical correction to the imaginary axis, traversing the upper bank from $c$ back to $0$. Horizontal integrals at large height vanish exponentially. The indentation at $a$ contributes $O(r^u)$ for radius $r$, and $P$ cancels all other kernel poles on this path. For $y$ real the kernel is $-(1+i\tan\pi y)/2$ in even dimension and $-(1-i\cot\pi y)/2$ in odd dimension. On $(0,a)$ the upper bank power has phase $e^{i\pi u}$. Its contribution is $A\cos\pi u-D_0\sin\pi u$ for even $n$ and $A\cos\pi u+D_0\sin\pi u$ for odd $n$. At the origin the pole of $K$ for odd $n$ is canceled by $P(z)=O(z^2)$. For $t>0$ we have $K(it)=-1/(e^{2\pi t}+1)$ in even dimension and $1/(e^{2\pi t}-1)$ in odd dimension. On the imaginary axis, $P(it)$ equals $i|P(it)|$ or $-|P(it)|$, respectively. The contributions are $B\cos\pi u$ and $B\sin\pi u$.

The interval $(a,c)$ adds $\int_a^c f(y)\diff y$. To combine it with the continued first integral, consider a monomial $y^r$ of $P$. Put $\alpha=-u-(r+1)/2$, $\beta=u+1$, $z_0=a^2/c^2$. Substitution gives the sum
\[
 \frac{a^{r+2u+1}}2
 \left(\mathrm B_{z_0}(\alpha,\beta)+\mathrm B_{1-z_0}(\beta,\alpha)\right)
 =\frac{a^{r+2u+1}}2\mathrm B(\alpha,\beta).
\]
Here $\mathrm B_z$ is the incomplete beta function. The identity continues first in two independent parameters and then restricts to the indicated values. This avoids assuming simultaneous convergence at $a$ and infinity. The right side vanishes for odd $r$ by the reciprocal gamma factor $1/\Gamma((1-r)/2)$. For even $r$ the reflection formula makes it $-1/\cos(\pi u)$ times $\int_0^a y^r(a^2-y^2)^u\diff y$. Combining the terms proves \eqref{eq:ap}.
\end{proof}

\subsection{Below the first positive pole}
\begin{theorem}\label{th:sign}
Let $p_n=2$ for even $n$ and $p_n=1$ for odd $n$. Then $Z_n(s)<0$ on $0\le s<p_n$. In particular $s=1/2$ is never a zero.
\end{theorem}
\begin{proof}
On the circle $Z_1(0)=-1$ by the heat expansion. For $0<s<1$ the alternating series $(1-2^{1-s})\zeta(s)$ is positive and its prefactor is negative. For $n\ge2$ put $s=2v$, $0<v<p_n/2$. We continue \eqref{eq:ap} to $u=-v$. Substitute $x=a-y$, use $d_n(-x)=\kappa P(a-x)$ and
\[
 d_n(-x)=\frac{\sin(\pi x)}{\pi}(1-x/a)\mathrm B(x,b-x).
\]
This identity follows by the gamma reflection formula or by expanding the finite product. The tangent in even dimensions becomes $\cot\pi x$, and the cotangent in odd dimensions becomes $-\cot\pi x$. Consequently
\begin{align}
 Z_n(2v)&=\frac{b^{-v}}{\pi}\FP\!\int_0^a x^{-1-v}w(x)f_v(x)\diff x + E,\label{eq:fp}\\
 w(x)&=x(1-x/a)\mathrm B(x,b-x)(1-x/b)^{-v},\notag\\
 (f_v(x),E)&=
 \begin{cases}
 (\sin\pi(v+x),\ \kappa\cos(\pi v)B(-v))&n\text{ even},\\
 (\tan(\pi v)\cos\pi(v+x),\ -\kappa\sin(\pi v)B(-v))&n\text{ odd}.
 \end{cases}\notag
\end{align}
The finite part has a direct meaning. For $g=w f_v$ replace the integral from $0$ by the one from $\epsilon$ and subtract $g(0)\epsilon^{-v}/v$, then let $\epsilon\downarrow0$. This is precisely analytic continuation, since subtracting $g(0)$ leaves a locally integrable remainder for $\Re v<1$, and the constant term contributes $-g(0)a^{-v}/v$.

By the infinite products for $\cosh$ and $\sinh$,
\[
 |\kappa P(it)|\le
 \begin{cases}2t\cosh(\pi t)&n\text{ even},\\
 2t\sinh(\pi t)/\pi&n\text{ odd}.
 \end{cases}
\]
Indeed the products of the constant factors in $P(it)$ are at most $b!$, and extending the normalized products increases them. Since $\int_0^\infty t e^{-\pi t}\diff t=\pi^{-2}$ this gives
\[
 |E|\le
 \begin{cases}2|\cos\pi v|a^{-2v}/\pi^2&n\text{ even},\\
 2\sin(\pi v)a^{-2v}/\pi^3&n\text{ odd}.
 \end{cases}
\]
Now $w(0)=1$ and $w$ is positive and decreasing on $(0,a)$. Indeed the monotonicity and recurrence of the digamma function give
\[
 \frac{w'}w=\psi(x+1)-\psi(b-x)-\frac1{a-x}+\frac v{b-x}
 \le\frac{1+v}{b-x}-\frac1{a-x}<0
\]
because $x\le b-x$ and $v<1$. After the first zero $c$ of $f_v$ the integral up to $a$, if present, is nonpositive. Successive intervals of length one start with a negative contribution and alternate with decreasing absolute size, including a possible final partial interval. On the first positive interval one may use $w\le1$ and extend a positive upper bound up to $c$ if $a<c$. Each majorant used below agrees with $w f_v$ at zero, so the divergent subtractions on the two sides of each comparison coincide.

For odd $n$ we have $c=1/2-v$ and $f_v\le\sin\pi v$ on $[0,c]$. The finite part is at most $-(\sin\pi v)c^{-v}/v\le-2$, whereas $\pi b^v |E|\le (2/\pi^2)(4/b)^v<0.29$ since $b\ge2$.

For even $n$ let $c=1-v$. If $v\ge1/2$, the sine decreases on $[0,c]$, so the finite part is at most $-(\sin\pi c)c^{-v}/v\le-2c^c/v\le-2e^{-1/e}$. When $b\ge3$ the error after multiplication by $\pi b^v$ is at most $8/(3\pi)$. When $b=1$, $E\le0$ directly.

Finally let $0<v\le1/2$ and put $C=\cos(\pi v)$. Bound the sine by its tangent line $\sin\pi v+\pi xC$ up to $x=1/4$ and by $1$ from $1/4$ to $c$. Integrating the line in the finite-part sense, and using $x^{-v}\le4^v$ in the second integral, gives
\[
 \frac{\pi b^v}{4^v}Z_n(2v)
 \le -\frac{\sin\pi v}{v}
 +\left(\frac{\pi}{4c}+\frac2\pi\right)C+\log(4c).
\]
As $\tan(\pi v/2)\ge\pi v/2$, the first term is at most $-\pi(1+C)/2$. For fixed $c$ the resulting bound is affine in $C\in[0,1]$. At $C=0$ it is at most $-\pi/2+\log 4<0$. At $C=1$ it is at most $-\pi/2+2/\pi+\log 2<0$, by maximizing $\pi/(4c)+\log(4c)$ at the endpoints of $[1/2,1]$. These strict uniform margins extend the sign to $v=0$ by continuity.
\end{proof}

\section{A comparison in the left half-plane}\label{sec:left}

We next choose a comparison function with a known divisor on
the left. The leading term in the Hurwitz expansion
\eqref{eq:hz} suggests shifting the initial point to $1$ or $1/2$
according to the parity of $n$. Theorem~\ref{thm:left} justifies
this choice uniformly on the closing arcs of our contours.

Fix \(n\ge2\). Put \(b=n-1\), \(a=b/2\), \(x=k+a\) and
\(C_n=2/(n-1)!\). Define
\[
 q_n=\begin{cases}1& n\ \text{odd},\\ 1/2& n\ \text{even},\end{cases}
 \qquad D=n-s,\qquad m=\Re D,\qquad R=|D|,
\]
\[
 F_n(s)=\zeta(1-D,q_n),\qquad
 G_n(s)=\frac{Z_n(s)}{C_n F_n(s)} .
\]
Here \(\zeta(w,q)\) denotes the Hurwitz zeta function.

\begin{theorem}\label{thm:left}
Let \(\delta>0\) and \(0<\epsilon<\delta/2\). Uniformly for
\(m\ge1+\delta\) and \(\operatorname{dist}(D,\mathbb Z)\ge1/4\),
as \(R\to\infty\),
\[
 G_n(s)=1+O_{n,\delta,\epsilon}\left(
 \frac{\log R}{R}+(2\pi e)^m R^{-(m-1)/2+\epsilon}\right)=1+o(1).
\]
In particular, \(Z_n\) has only finitely many nonreal zeros in
\(\Re s\le n-1-\delta\). For every sufficiently large integer $h$,
the disk $|D-h|<1/4$ contains at most one zero of $Z_n$, counted with multiplicity, and any such zero is real. For odd $h$ there is exactly one. For even $h$ there is one precisely when $Z_n$ has a pole at $s=n-h$.
\end{theorem}

\begin{proof}
The multiplicity polynomial has the form
\[
 d_{n,k}=C_n x\prod_{r=1}^{n-2}(x+r-a)
        =C_n x^{n-1}\sum_{\ell=0}^{L} c_\ell x^{-2\ell},
 \qquad L=\lfloor(n-2)/2\rfloor,\qquad c_0=1.
\]
Indeed the shifts \(r-a\) pair with their negatives, with a single
zero shift when \(n\) is odd. The eigenvalue is \(x^2-a^2\).
Use the cutoff and the Taylor order
\[
 K=\sqrt R,\qquad J=\lceil m/2\rceil+2,\qquad
 h_j(s)=\frac{(s/2)_j a^{2j}}{j!},
\]
where \((z)_j=z(z+1)\cdots(z+j-1)\) and \((z)_0=1\).
We take \(R\) sufficiently large that \(K>a+1\).
Since \(J\le R/2+3\), some constant \(A_n\) satisfies
\[
 |h_j(s)|\le (A_nR)^j/j!\qquad(0\le j\le J).
\]

\paragraph{Expansion of the tail.}
For \(x>K\) expand \((1-a^2/x^2)^{-s/2}\) through degree
\(J-1\) in \(x^{-2}\). Keep \(K,J\) fixed when making the
meromorphic continuation from \(\Re s>n\) to \(m<2J\).
In this region the remainder series converges locally uniformly,
since its terms are locally \(O(x^{m-1-2J})\).
At the specified point we have \(4\le 2J-m<6\), so
\(\Re(s/2+J)\) is bounded in terms of \(n\). The integral Taylor remainder for a single factor is
\[
 h_J(s)x^{-2J}\int_0^1 J(1-v)^{J-1}(1-v a^2/x^2)^{-s/2-J}\diff v.
\]
The weight $J(1-v)^{J-1}$ has unit mass, and the modulus of the remaining factor in the integral is bounded independently of $J$ for $x>K$.
Summing with the multiplicities and \(x^{-s}\) gives a total error
\[
 \ll_n \frac{(A_nR)^J}{J!}K^{m-2J}\ll_n R^{m/2}.
\]
The last bound uses \(A_n^J/J!\le e^{A_n}\).
The original terms with \(x\le K\) also total \(O_n(R^{m/2})\)
in absolute value. Each is \(O_n(x^{m-1})\) because
\((1-a^2/x^2)^{(m-n)/2}\) is bounded for \(x\ge a+1\), \(m\ge1\).

Write \(\mathcal X=q_n+\mathbb Z_{\ge0}\), which agrees with the
sequence of \(x\)-values above \(K\). We have proved
\[
 \frac{Z_n(s)}{C_n}=
 \sum_{\ell=0}^{L}\sum_{j=0}^{J-1} c_\ell h_j(s)
 \left(F_n(s+p)-\sum_{\substack{x\in\mathcal X\\x\le K}}
 x^{D-p-1}\right)+O_n(R^{m/2}),
 \qquad p=2j+2\ell .
\]
The continuation with fixed \(K,J\) also shows that the only
possible poles are simple and occur at \(D=0,2,4,\ldots\), since
\(J\) may be taken arbitrarily large.

\paragraph{Terms near and beyond the convergence boundary.}
Put \(u=m-p\) and \(\eta_R=1/\log R\).
For \(u<-\eta_R\) the expression in parentheses is an absolutely
convergent tail, bounded by
\[
 \sum_{\substack{x\in\mathcal X\\x>K}} x^{u-1}
 \le K^{u-1}+\frac{K^u}{|u|}\ll K^u\log R.
\]
For \(u\ge-\eta_R\) the subtracted finite sum alone is
\(O(K^u\log R)\). This follows on bounding \(x^u\) by \(K^u\)
when \(u\ge0\), and using \(K^u\ge e^{-1/2}\) and \(x\ge1/2\)
when \(-\eta_R\le u<0\). The total contribution of these bounds is
\(O_n(R^{m/2}\log R)\), since
\[
 |h_j(s)|K^u\le \frac{A_n^j}{j!}R^{m/2-\ell}.
\]

For \(-\eta_R\le u<1+\eta_R\) the remaining complete zeta functions
satisfy
\[
 |F_n(s+p)|\ll_\epsilon R^{u/2+\epsilon}.
\]
To see this, write
\[
 F_n(s+p)=Q_n(w)\zeta(w),\qquad w=1-D+p,\qquad
 Q_n(w)=
 \begin{cases}1& n\ \text{odd},\\ 2^w-1& n\ \text{even}.\end{cases}
\]
The factor \(Q_n(w)\) is bounded in this strip, and
\(|w-1|\ge1/4\) by the distance hypothesis. For completeness,
take \(0<\alpha<\min(1/2,\epsilon)\) fixed and \(R\) large enough
that \(\eta_R<\min(\alpha,\delta)\). On the lines
\(\Re z=-\alpha,1+\alpha\) the function
\(H(z)=(z-1)\zeta(z)/(z+1)\) has respective bounds
\(O_\alpha((2+|\Im z|)^{1/2+\alpha})\) and \(O_\alpha(1)\)
by the functional equation \cite{Titch}, Stirling's formula and absolute
convergence. It has polynomial growth in the intervening strip
by Euler--Maclaurin summation with the second Bernoulli polynomial.
Apply the maximum principle on expanding rectangles to
\[
 H(z)\exp((z-w)^2)\,(2+|\Im w|)^{(z-1-\alpha)/2}.
\]
On the left boundary the growth factor after scaling is at most a constant times $(1+|\Im(z-w)|)^{1/2+\alpha}$, since $2+|\Im z|\le(2+|\Im w|)(1+|\Im(z-w)|)$. The Gaussian bounds both vertical sides uniformly in \(w\)
and forces the horizontal bounds to tend to zero for fixed \(w\).
At \(z=w\) this gives
\(|\zeta(w)|\ll_\alpha(2+|\Im w|)^{(u+\alpha)/2}\),
using $|w-1|\ge1/4$ to remove the rational prefactor. Since $u+\alpha>0$ and $|\Im w|\le R$, this proves the estimate. Summing these terms with
their coefficients costs \(O_{n,\epsilon}(R^{m/2+\epsilon})\).

\paragraph{Comparison of the remaining terms.}
The term $p=0$ lies in the range $m-p\ge1+\eta_R$ because $m\ge1+\delta$ and $\eta_R<\delta$. The functional equation gives
\[
 F_n(s)=2Q_n(1-D)(2\pi)^{-D}\Gamma(D)
               \cos(\pi D/2)\zeta(D).
\]
The factors \(|Q_n(1-D)|\) and \(|\zeta(D)|\) are bounded below
by positive constants depending only on \(\delta\), by the
reverse triangle inequality and the Euler product, respectively.
Writing \(v=\Im D\), the distance condition gives
\(|\cos(\pi D/2)|\gg e^{\pi |v|/2}\). Uniform Stirling estimates
in \(|\arg D|\le\pi/2\) give
\[
 |\Gamma(D)|\gg R^{m-1/2}\exp(-m-v\arg D).
\]
Since \(v\arg D\le\pi|v|/2\), we obtain
\[
 |F_n(s)|\gg_\delta (2\pi e)^{-m} R^{m-1/2}.
\]

For \(p>0\) and \(m-p\ge1+\eta_R\), apply the same functional
equation to \(F_n(s+p)\). The cosine factors agree up to sign
because \(p\) is even. Also \(|Q_n(1-D+p)|\le2\) and
\(|\zeta(D-p)|\le 1+1/\eta_R\).
For \(1\le i\le p\) we have \(|D-i|/R\ge1-i/m\).
As \(m\ge p+1\), this implies
\[
 \prod_{i=1}^p |D-i|\ge R^p \prod_{i=1}^p(1-i/m)
 \ge R^p\frac{p!}{(p+1)^p}\ge (R/(2e))^p .
\]
By the gamma recurrence,
\[
 \left|\frac{F_n(s+p)}{F_n(s)}\right|
 \ll_\delta \log R\left(\frac{4\pi e}{R}\right)^p .
\]
After multiplying by \(c_\ell h_j(s)\), these terms sum to
\(O_{n,\delta}(\log R/R)\). Indeed, for \(\ell=0\) the sum
over \(j\ge1\) is bounded apart from the logarithm by
\(\exp(A_n(4\pi e)^2/R)-1\), and each \(\ell\ge1\) contributes
an extra factor \(O_n(R^{-2\ell})\) even when \(j=0\).
Dividing the earlier absolute errors by the lower bound for
\(|F_n(s)|\) proves the claimed estimate. Its second error term
decreases with \(m\) once \(\sqrt R>2\pi e\), and at
\(m=1+\delta\) tends to zero since \(\epsilon<\delta/2\).

\paragraph{The integer disks.}
It remains to consider \(|D-h|<1/4\) for large positive integers
\(h\). On each bounding circle the estimate just obtained gives
\(|Z_n-C_n F_n|<|C_n F_n|\).
By the meromorphic form of Rouch\'e's theorem the functions
\(Z_n\) and \(C_n F_n\) have equal numbers of zeros minus poles
inside, counted with multiplicity. Equivalently, their quotient
has winding number zero because its boundary values lie in
\(|z-1|<1\). The functional equation shows that in each such disk
the only possible zero of \(F_n\) comes from the cosine and there
is no pole. For odd \(h\) there is one simple zero and \(Z_n\)
has no pole, so \(Z_n\) has exactly one zero. For even \(h\)
there is no zero of \(F_n\) and \(Z_n\) has at most one simple
pole, so \(Z_n\) has at most one zero. Every such zero is real
by conjugation symmetry. Outside the disks the comparison excludes
zeros for sufficiently large \(R\). Isolated zeros of a nonzero meromorphic function give finiteness
in the remaining compact region.
\end{proof}

\subsection{Location of the sufficiently negative zeros}\label{sec:negative}
For $S^{2d}$, the eventual sign of the heat coefficients in \cite[Definition 1.3 and Lemma 3.2]{GM} already implies $(-1)^{m+d-1}Z_{2d}(-2m)>0$ for large $m$, by the Mellin formula. Continuity then supplies a real zero in $(-2m-2,-2m)$. We narrow the interval and count multiplicities in both parities.

\begin{theorem}\label{th:far}
For every fixed $n\ge2$ there is, for each sufficiently large integer $j$, exactly one simple real zero in $(-2j-1,-2j)$. Its distance from $-2j-1$ tends to zero. In odd dimensions there is also a simple zero at each sufficiently negative even integer. These exhaust the real zeros sufficiently far to the left.
\end{theorem}
\begin{proof}
Divide $A,B,D_0$ in \eqref{eq:ap} by $a^{2u}$ and write the results as $\widehat A,\widehat B,\widehat D$. As $u\to+\infty$, $\widehat A,\widehat D$ are bounded and eventually positive. Indeed the absolute values are bounded for $u\ge1$ by integrating the absolute normalized integrands at $u=1$. Near $0$, $P(y)$ and $P(y)h(y)$ behave like positive constants times $y,y^2$ in even dimension and $y^2,y$ in odd dimension. Choose $\epsilon>0$ so that both are positive on $(0,\epsilon)$. The contribution of any closed subinterval of positive length of $(0,\epsilon/2)$ eventually dominates the integral on $[\epsilon,a]$ in absolute value. For the latter, take one power of $1-y^2/a^2$ to absorb the endpoint singularity and bound the remaining powers by $(1-\epsilon^2/a^2)^{u-1}$. On the other hand $\widehat B$ grows at least exponentially by restriction to a fixed positive interval of $t$.

In even dimension the root equation in $j<u<j+1/2$ is $\cot\pi u=\widehat D/(\widehat A+\widehat B)$. In odd dimension it is $\cot\pi u=\widehat A/(\widehat B+\widehat D)$. Each right side is positive and tends to zero. As $\cot(\pi u)$ decreases from $+\infty$ to $0$, continuity supplies at least one solution in each such interval. If the right side is $R(u)$, then $j+1/2-u=\arctan(R(u))/\pi$ at a solution, proving the endpoint limit. Odd dimensions also have the zeros from $\sin\pi u$. The odd-dimensional half-integers are genuine poles for large $u$, since $A(u)>0$. These sign observations exclude other locations.

For uniqueness and simplicity, apply the integer-disk count of Theorem~\ref{thm:left}. Each such additional zero eventually lies within radius $1/4$ of $-2j-1$. Each disk contains at most one zero counted with multiplicity, and the same bound applies at $-2j$.
\end{proof}

\section{A winding criterion valid in every dimension}\label{sec:momentcriterion}
Fix an integer $n\ge2$ and put $d=\lfloor n/2\rfloor$.
The comparison in Section~\ref{sec:left} controls $G_n$ on the
curved part of a large half-disk. To interpret the winding on the
full contour, we must account for all real zeros and poles inside.
The individual zeros of Theorem~\ref{th:far} describe only the far
left tail. We obtain the required lower count on the entire real
interval by using the signs of one moment.

For a continuous closed curve $w$ avoiding zero, let
$\operatorname{wind}(w,0)$ denote its total change of argument
divided by $2\pi$.
For $1/4<c\le1/2$, let $\Gamma_{N,c}$ be the positively oriented
boundary of $\{\Re s\le c,\ |s-c|\le 2N+2\}$, with its diameter
traversed upwards. Write $\Gamma_N=\Gamma_{N,1/2}$. Assume $Z_n$
is nonzero on $\Re s=c$ and put
\[
 w_n(c)=\lim_{N\to\infty}\operatorname{wind}(G_n\circ\Gamma_{N,c},0).
\]
Let $L_n(c)$ be the number of nonreal zeros of $Z_n$ in $\Re s<c$,
counted with multiplicity.

\begin{theorem}\label{thm:momentcriterion}
Under these assumptions $w_n(c)$ exists, $L_n(c)$ is finite, and
\[
 0\le L_n(c)\le w_n(c)+\lceil n/2\rceil,\qquad
 w_n(c)\equiv\lceil n/2\rceil\pmod 2.
\]
In particular, the minimum possible winding $-\lceil n/2\rceil$
suffices to exclude all nonreal zeros in $\Re s<c$.
\end{theorem}

\subsection{Sign changes of a moment}
Use $\kappa,P,A,B$ of Section~\ref{sec:formula}.
Set $M(u)=A(u)+B(u)$ for even $n$ and $M(u)=A(u)$ for odd $n$.
The contour formula \eqref{eq:ap} gives
\begin{align*}
 Z_{2d}(-2j)&=\kappa(-1)^jM(j) &&(j\ge1),\\
 \operatorname*{Res}_{u=j+1/2}Z_{2d+1}(-2u)
 &=\frac{\kappa}{\pi}(-1)^j M(j+1/2) &&(j\ge0).
\end{align*}
In the odd case the only potentially singular term near $u=j+1/2$
is $-\kappa\sin(\pi u)A(u)\tan(\pi u)$. Thus a zero moment gives
a removable singularity. Also $Z_{2d+1}(-2j)=0$ for every $j\ge1$.

For $1\le h\le d-1$ put $r_h=a^2-(h-1/2)^2$ in the even case and
$r_h=a^2-h^2$ in the odd case. All $r_h$ are distinct and lie in
$(0,a^2)$. Substituting $x=a^2-y^2$ and, for $B$, $x=a^2+t^2$, gives
\[
 M(u)=\int_0^\infty x^u W(x)\prod_{h=1}^{d-1}(x-r_h)\,dx ,
\]
where for $n=2d$, $W(x)=1/2$ on $(0,a^2)$ and
$W(x)=(e^{2\pi\sqrt{x-a^2}}+1)^{-1}$ on $(a^2,\infty)$.
For $n=2d+1$, $W(x)=\tfrac12\sqrt{a^2-x}$ on $(0,a^2)$ and zero
on $(a^2,\infty)$. The integral is holomorphic for $\Re u>-1$,
also after any finite number of differentiations under the integral,
since the extra powers of $\log x$ are locally integrable with these
weights and the tail is exponentially decreasing in $\sqrt x$ or zero.
Consequently, for real $u>-1$,
\[
 \prod_{h=1}^{d-1}\left(\frac{d}{du}-\log r_h\right)M(u)
 =\int_0^\infty x^u W(x)
 \prod_{h=1}^{d-1}\left((x-r_h)\log\frac{x}{r_h}\right)\,dx>0 .
\]
Every factor in the integrand is nonnegative and the integrand is
positive on an interval. The operator $D-\lambda$, $D=d/du$, acts as
$e^{\lambda u}D e^{-\lambda u}$. By Rolle's theorem it takes $k$
real zeros counted with multiplicity to at least $k-1$ such zeros
between the extreme zeros, endpoints included. Hence $M$ has at most
$d-1$ real zeros in $(-1,\infty)$. The assertion includes $d=1$,
when the product of operators is the identity. In particular any
increasing sequence of real arguments there yields at most $d-1$
sign changes of $M$ after zero entries are deleted.

\subsection{Real zeros forced inside the contour}
Let $R_N$ and $K_N$ be the numbers of real zeros and poles of $Z_n$
inside $\Gamma_{N,c}$, counted with multiplicity. In the coordinate
$u=-s/2$ the real interval extends from $-c/2$ to $N+1-c/2$.
We will show
\[
 R_N\ge N+K_N-d.
\]

\paragraph{Even dimension.}
Here $K_N=0$. Consider $M(1),\ldots,M(N)$. Each vanishing entry
already supplies a zero of $Z_n(-2u)$. Between consecutive nonzero
entries at indices $i<j$, let $\ell=j-i$. There are $\ell-1$
intermediate zeros at the integer arguments. If the endpoint moments
have the same sign, the endpoint signs of $Z_n(-2u)$ differ by the
factor $(-1)^\ell$. The total zero multiplicity in $(i,j)$ is
therefore congruent to $\ell$ modulo two, so is at least $\ell$.
If the signs of the moments differ, the lower bound is $\ell-1$.
Counting initial and terminal zero entries as well, we obtain at
least $N-1-(d-1)=N-d$ real zeros. If all entries vanish, there
are at least $N$.

\paragraph{Odd dimension.}
The possible poles are at $u=j+1/2$, $0\le j\le N$.
The $K_N$ nonzero entries in the list $M(j+1/2)$ correspond
precisely to genuine simple poles. The $N$ integers $1,\ldots,N$
already give $N$ zeros. Consider consecutive genuine poles at indices
$i<j$. Between them there are $\ell=j-i$ integer zeros. The sign
immediately to the right of the first pole is the sign of its residue
in $u$, and the sign immediately to the left of the second is the
opposite of its residue sign. If the two moments have the same sign,
these interior signs differ by the factor $(-1)^{\ell+1}$. Thus the
total multiplicity in that interval is at least $\ell+1$. This gains
one over the integer count in at least $K_N-1-(d-1)$ disjoint
intervals. The lower bound $N+K_N-d$ follows, including when $K_N=0$.

\subsection{Winding, parity and the precise scope of the criterion}
\begin{proof}[Proof of Theorem~\ref{thm:momentcriterion}]
Every point on the semicircle has distance at least $c$ from the
integers by the reverse triangle inequality, since the radius is an
integer. On the arc and line, $D=n-s$ has $\Re D\ge n-c>1$.
For large heights on the line the distance condition is automatic.
Theorem~\ref{thm:left} gives
$G_n(s)=1+o(1)$ uniformly on these arcs as $N\to\infty$ and at large
height on $\Re s=c$. It also gives the asserted finiteness of $L_n(c)$.
The tails and large closing arcs lie in the open right half-plane
under $G_n$, so all sufficiently large contours give the same winding.

In $\Re s\le c$, the functional equation writes $F_n$ as
\[
 2Q(1-D)(2\pi)^{-D}\Gamma(D)\cos(\pi D/2)\zeta(D),\qquad
 D=n-s,\qquad Q(z)=
 \begin{cases}2^z-1&n\text{ even},\\1&n\text{ odd}.\end{cases}
\]
Since $\Re D>1$, the cosine gives all zeros and there are no poles.
These zeros are simple and occur at $-1,-3,\ldots$ for even $n$,
and at $0,-2,\ldots$ for odd $n$. In both cases $N+1$ lie inside
the contour. All poles of $Z_n$ are real. For large $N$ the argument
principle now gives
\begin{equation}\label{eq:divisor-count}
 w_n(c)=R_N+L_n(c)-K_N-(N+1).
\end{equation}
It follows from the real count that $L_n(c)\le w_n(c)+d+1$.

By Theorem~\ref{th:sign}, $Z_n(c)<0$.
The displayed formula for $F_n$ gives
$\operatorname{sgn}G_n(c)=(-1)^{\lceil n/2\rceil}$.
The opposite real point on the arc has $G_n>0$ for large $N$.
The change of argument along the upper half of the contour from
$c$ to that point is thus congruent to $\pi\lceil n/2\rceil$
modulo $2\pi$. Conjugation and reversal give the same change on
the lower half. This proves the winding parity. Since $L_n(c)$ is
even by conjugation, for even $n$ the bound improves to
$L_n(c)\le w_n(c)+d$, as claimed.
\end{proof}

More precisely, set $E_N=R_N-(N+1+K_N-\lceil n/2\rceil)$.
The real count and the parity just established imply that $E_N$ is
a nonnegative even integer. Indeed the count gives $E_N\ge-1$ in
even dimension and $E_N\ge0$ in odd dimension. For all large $N$,
\[
 w_n(c)+\lceil n/2\rceil=L_n(c)+E_N .
\]
Thus minimal winding is equivalent to the conjunction of exclusion
of nonreal zeros to the left and the minimum real multiplicity count.
Exclusion alone does not imply minimal winding by this argument.
One would also need to rule out excess real multiplicity. Conversely,
a larger winding is not by itself a counterexample.

\subsection{What remains to be shown}
We take $c=1/2$ from now on. By Theorem~\ref{thm:momentcriterion},
it suffices to establish the following two assertions in each dimension,
\begin{equation}\label{eq:target}
 Z_n(1/2+it)\ne0\quad(t\in\R),\qquad
 w_n(1/2)=-\lceil n/2\rceil .
\end{equation}
For $2\le n\le24$ we find a cutoff $T$ such that
$|G_n(1/2+it)-1|<1$ for $|t|\ge T$. These two rays and the large
closing arc then map into the same open half-plane. It remains to
follow the argument on a finite segment. For $n\ge25$ we instead
use a continuous argument on a two-parameter family of boundary
integrals.

\addtocontents{toc}{\protect\par\protect\addvspace{15pt}\protect\noindent{\protect\color{accent}\protect\sffamily\protect\bfseries\protect\normalsize The proof in dimensions 2 through 24}\protect\par\protect\nobreak}
\section{The boundary for the two-sphere at large height}
\label{sec:high2}

We prove the strict comparison
\[
 \left|\frac{Z_2(s)}2-(2^{s-1}-1)\zeta(s-1)\right|
 < |(2^{s-1}-1)\zeta(s-1)|
 \qquad \left(s=\tfrac12+it,\quad |t|\ge500\right).
\]
In particular, \(Z_2\) has no zeros on this part of the boundary.
The argument is analytic for \(|t|\ge64000\) and uses a finite
interval calculation for \(500\le |t|\le64000\).
Conjugation reduces the proof to positive \(t\).

\subsection{Separating the leading term}

Put \(q=2^{-1/2}\). For \(x=k+1/2\), \(k=1,2,\ldots\), define
\[
 L_x=-\tfrac12\log(1-1/(4x^2)),\qquad e_x=\exp(L_x/2).
\]
Since \(k(k+1)=x^2-1/4\), we have
\begin{align*}
 Z_2(s)/2 &= F_2(s)+E(s),\\
 F_2(s)&=(2^{s-1}-1)\zeta(s-1),\\
 E(s)&=-(1/2)^{1-s}+\sum_{k\ge1}x^{1-s}\bigl(\exp(sL_x)-1\bigr).
\end{align*}
Indeed, \(F_2(s)=\zeta(s-1,1/2)\). The identity holds first for
\(\Re s>2\), and the series for \(E\) converges locally uniformly
for \(\Re s>0\) since \(L_x=O(x^{-2})\).

On the line \(\Re s=1/2\) the functional equation gives
\[
 |\zeta(s-1)|=\frac{|s|}{2\pi}|\zeta(2-s)|.
\]
Here the exact factor follows from
\(\lvert\Gamma(1/2+it)\rvert^2=\pi/\cosh(\pi t)\) and
\(\lvert\sin(\pi(s-1)/2)\rvert^2=\cosh(\pi t)/2\).
Set \(c_p=\cos(t\log p)\), \(a_p=p^{-3/2}\), and
\(\mathcal P=\{3,5,7,11,13\}\).
Keeping the factor at \(2\) together with \(2^{s-1}-1\) and
retaining the primes in \(\mathcal P\), we obtain
\begin{align*}
 \frac{|F_2(s)|}{|s|}&\ge B(t),\\
 B(t)&=\frac{(1+q/2)\zeta(3)}{2\pi\zeta(3/2)}
 \sqrt{\frac{1+q^2-2q c_2}{1+q^2/4-q c_2}}
 \prod_{p\in\mathcal P}\frac{1+a_p}{\sqrt{1+a_p^2-2a_pc_p}}.
\end{align*}
For all remaining primes we used \(|1-a_p e^{it\log p}|\le1+a_p\)
and \(\prod_p(1+a_p)^{-1}=\zeta(3)/\zeta(3/2)\).
The square root decreases with \(c_2\), and the other factors
increase with their respective \(c_p\). Hence
\[
 B(t)\ge
 \frac{(1+q/2)\zeta(3)}{2\pi\zeta(3/2)}
 \frac{1-q}{1-q/2}>0.0448.
\]
For the numerical inequality, the first \(25\) terms give
\(\zeta(3)>1.201\), and the first \(100\) terms plus
\(\int_{100}^\infty y^{-3/2}\,dy\) give \(\zeta(3/2)<2.613\).

\subsection{An analytic estimate above the cutoff}

The integral of the exponential along the segment from \(0\) to
\(sL_x\) and the triangle inequality give
\[
 |\exp(sL_x)-1|\le\min(1+e_x,|s|L_xe_x),\qquad
 L_xe_x\le\frac{1}{8x^2}\left(1-\frac1{4x^2}\right)^{-5/4}.
\]
For the second inequality use \(-\log(1-v)\le v/(1-v)\).
Also \(1+e_x\le1+(9/8)^{1/4}<2.03\).
Put \(Q=\sqrt t/4\) and suppose \(t\ge64000\).
For \(x\le Q\) use the constant bound and
\(\sum_{x\le Q}\sqrt x\le \frac23(Q+1)^{3/2}\).
For \(x>Q\) use the other bound and
\(\sum_{x>Q}x^{-3/2}\le 2/\sqrt{Q-1}\).
Both sums are over the indicated half-integers, with the integral
comparisons taken on \([x,x+1]\) and \([x-1,x]\), respectively.
This gives
\[
 t^{1/4}\frac{|E(s)|}{|s|}
 \le \frac{q}{t^{3/4}}
 +\frac{2.03}{12}(1+1/Q)^{3/2}
 +\frac{(1-1/(4Q^2))^{-5/4}}{2\sqrt{1-1/Q}}
 <0.68.
\]
Each term decreases with \(t\), so evaluation at \(64000\) suffices.
Since \(0.68/(64000)^{1/4}<0.0448\), this proves the comparison
throughout the infinite tail.

\subsection{A finite interval certificate}

Let \(N=200\) and let \(E_N\) include the initial term of \(E\)
and the terms \(1\le k<N\). Convexity of \(y^{-3/2}\) gives
\(\sum_{k\ge N}(k+1/2)^{-3/2}\le\int_N^\infty y^{-3/2}\,dy\).
Thus
\[
 \frac{|E(s)-E_N(s)|}{|s|}\le
 H=\frac{(1-1/(4N^2))^{-5/4}}{4\sqrt N}.
\]
On \(T\le t\le2T\) define the constants
\begin{align*}
 K_T&=\frac qT+\sum_{1\le k<N}\sqrt x
       \min\bigl((1+e_x)/T,L_x e_x\bigr),\\
 D_T&=\left(\log20+\frac1T\right)K_T+
       \frac1T\sum_{1\le k<N}\sqrt x\,L_xe_x .
\end{align*}
Then \(|E_N(s)|/|s|\le K_T\). To control variation, set
\[
 U(t)=e^{it\log10}E_N(1/2+it)/|1/2+it|.
\]
The phase factors from \(x^{1-s}\), including the initial \(x=1/2\),
now have frequencies \(\log(10/x)\) bounded in absolute value by
\(\log20\). The logarithmic derivative of \(1/|s|\) is at most
\(1/T\) in absolute value. Differentiating \(\exp(sL_x)-1\)
contributes at most \(L_x e_x\) before multiplication by \(\sqrt x\).
Together these estimates give \(|U'(t)|\le D_T\).

For each closed interval \(I=[m-h,m+h]\subseteq[T,2T]\),
bound \(B(t)\) below by \(B_I\) using the upper bound of \(c_2\)
and the lower bounds of \(c_p\) for \(p\in\mathcal P\) on \(I\).
Accept the interval if either
\[
 B_I>H+K_T
 \quad\text{or}\quad
 B_I>H+\frac{|E_N(1/2+im)|}{|1/2+im|}+hD_T.
\]
Otherwise bisect \(I\) and test both closed halves.
The derivative bound proves the second test at every point of
the interval.

The companion script \texttt{high2.py} uses \texttt{python-flint}
0.9.0 at \(80\) bits of precision. All bisection endpoints and
midpoints are exactly representable dyadic numbers. The script
uses Arb and Acb enclosures for the remaining arithmetic and
accepts only strict inequalities certified by those enclosures.
It stops with an error if an interval would need a half-width
below \(2^{-24}\). The completed calculation gave the following counts.
\[
\begin{array}{r|r|r}
 T & \text{Accepted intervals} & \text{Midpoint evaluations}\\ \hline
 500   &1516 &1461\\
 1000  &2043 &1655\\
 2000  &2962 &2036\\
 4000  &4633 &2654\\
 8000  &7372 &3134\\
 16000 &11195&2616\\
 32000 &16206&718
\end{array}
\]
These seven blocks cover \([500,64000]\), completing the proof.

\section{The boundary for the three-sphere at large height}
\label{sec:high3}

We prove by elementary estimates that
\[
 \left|\frac{Z_3(s)}{\zeta(s-2)}-1\right|<0.86
 \qquad\left(s=\tfrac12+it,\quad |t|\ge1000\right).
\]
By conjugation take \(t\ge1000\). The functional equation gives
\[
 |\zeta(s-2)|=\frac{|1-s|\,|2-s|}{4\pi^2}|\zeta(3-s)|
 \ge \frac{t^2}{4\pi^2}\frac{\zeta(5)}{\zeta(5/2)}
 >0.0187\,t^2 .
\]
Indeed, the gamma factor follows by recurrence from
\(\lvert\Gamma(1/2+it)\rvert^2=\pi/\cosh(\pi t)\), and the lower
bound uses \(\prod_p(1+p^{-5/2})^{-1}=\zeta(5)/\zeta(5/2)\).
The first ten terms plus \(\int_{10}^\infty y^{-5/2}\,dy\)
give \(\zeta(5/2)<1.35\).

Write \(x=k+1\), so the eigenvalue is \(x^2-1\) and the
multiplicity is \(x^2\). Put \(f_s(v)=(1-v)^{-s/2}\).
Subtract the linear Taylor term only for \(x>16\). This gives
\begin{align*}
 Z_3(s)-\zeta(s-2)&=A(s)+\tfrac{s}{2}B(s)+C(s),\\
 A(s)&=-1+\sum_{x=2}^{16} x^{2-s}\bigl(f_s(x^{-2})-1\bigr),\\
 B(s)&=\zeta(s)-\sum_{x=1}^{16}x^{-s},\\
 C(s)&=\sum_{x>16} x^{2-s}\bigl(f_s(x^{-2})-1-\tfrac{s}{2x^2}\bigr).
\end{align*}
This holds first for \(\Re s>3\), and the last series converges
locally uniformly for \(\Re s>-1\), giving the identity there by
meromorphic continuation. On the line under consideration,
\[
 |A(s)|\le 1+\bigl(1+(4/3)^{1/4}\bigr)
                  \int_0^{17} y^{3/2}\,dy
 <1000\le 0.001\,t^2 .
\]
For \(0\le j\le3\) we have \(|s+j|\le1.001\,t\).
Taylor's formula with integral remainder therefore gives
\[
 |C(s)|\le
 \frac{(1.001\,t)^2}{8}(1-16^{-2})^{-9/4}
 \int_{16}^\infty y^{-5/2}\,dy
 <0.0014\,t^2 .
\]

For the middle term set \(N=\lceil t/4\rceil\).
Euler--Maclaurin summation through the fourth Bernoulli number gives
\begin{align*}
 B(s)&=\sum_{16<x\le N}x^{-s}
 +\frac{N^{1-s}}{s-1}-\frac{N^{-s}}2
 +\frac{s}{12}N^{-s-1}
 -\frac{s(s+1)(s+2)}{720}N^{-s-3}+\mathcal R,\\
 |\mathcal R|&\le
 \frac{(1.001\,t)^4}{720}\int_N^\infty y^{-9/2}\,dy
 \le \frac{1.001^4\,4^{7/2}}{720\cdot(7/2)}\sqrt{t}
 <0.052\sqrt{t}.
\end{align*}
Here \(\max_{0\le u\le1}|B_4(u)|=1/30\).
Since \(t/4\le N\le0.251t\), the four explicit terms following
the sum have combined absolute value at most
\[
 \frac{1}{\sqrt t}\left(\sqrt{0.251}+1+
 \frac{1.001\cdot4^{3/2}}{12}+
 \frac{1.001^3\cdot4^{7/2}}{720}\right)<1 .
\]
The sum is bounded by \(\int_{16}^N y^{-1/2}\,dy=2\sqrt N-8\).
Consequently \(|B(s)|<1.06\sqrt t-7\).
As \(1.06/\sqrt t-7/t\) decreases for \(t\ge1000\),
\[
 \frac{|Z_3(s)-\zeta(s-2)|}{t^2}
 <0.001+0.0014+0.501\left(\frac{1.06}{\sqrt{1000}}
                                  -\frac{7}{1000}\right)
 <0.016 .
\]
The result follows from \(0.016/0.0187<0.86\).

\section{Certifying the winding on a finite segment}\label{sec:finite}
The preceding two sections reduce the problem for $S^2$ and $S^3$
to the segments $|t|\le500$ and $|t|\le1000$, respectively.
We use the contours $\Gamma_N$ of Section~\ref{sec:momentcriterion}.
We also record several independent local checks in dimensions four
through six. The full winding calculation in those dimensions is
given in Section~\ref{sec:comp}.

\begin{proposition}\label{prop:finite}
For \(n=2,3\), the function \(Z_n\) has no zero on \(\Re s=1/2\).
For all sufficiently large integers \(N\),
\[
 \operatorname{wind}(G_2\circ\Gamma_N,0)=-1,\qquad
 \operatorname{wind}(G_3\circ\Gamma_N,0)=-2 .
\]
For \(n=4,5,6\), the segment \(\Re s=1/2,\ |\Im s|\le100\)
is free of zeros of \(Z_n\). In addition, \(Z_4\) has no zeros
in either of the closed regions
\[
 \begin{aligned}
 -3/4\le\Re s\le1/2,&\qquad |\Im s|\le8,\\
 -7/2\le\Re s\le1/2,&\qquad 8\le|\Im s|\le128.
 \end{aligned}
\]
\end{proposition}

We give the interval calculation proving the proposition. The key is
to enclose the image of each \emph{whole} segment in an open half-plane
with boundary through zero. This both excludes zeros on the path and
determines its winding by integer arithmetic.

\subsection{Enclosing a segment}

Fix positive integers \(K,J,M\), put \(X=K+a\), and form
\[
 U_X(s)=X^{s+1-n}Z_n(s)/C_n,\qquad
 V_X(s)=X^{s+1-n}F_n(s),\qquad
 H_X(z)=X^z\zeta(z,X).
\]
Write \(h_j=(s/2)_j(a/X)^{2j}/j!\), with \((z)_j\) denoting the
rising factorial. Expanding \((1-a^2/x^2)^{-s/2}\) for \(k\ge K\)
and using the multiplicity polynomial gives
\begin{align*}
 U_X(s)
 &=\sum_{k=1}^{K-1}\frac{d_{n,k}}{C_n X^{n-1}}
   \exp\!\left(\frac{s}{2}\log\frac{X^2}{k(k+b)}\right)\\
 &\quad+\sum_{j=0}^{J-1}\sum_{\ell=0}^{\lfloor(n-2)/2\rfloor}
 h_j c_\ell X^{-2\ell}H_X(1-D+2j+2\ell)+R_J(s).
\end{align*}
This identity holds first in the half-plane of absolute convergence
and then by continuation wherever the remainder series converges
locally uniformly. Set
\[
 p=\Re s+2J-n+1,\qquad
 \eta=(a/X)^2\bigl(1+|s|/(2J)\bigr).
\]
For \(p>1\) and \(\eta<1\),
\[
 |R_J(s)|\le\frac{|h_J|}{1-\eta}
                 \left(1+\frac{X}{p-1}\right).
\]
In fact, for \(j\ge J\) and \(x\ge X\) the absolute factor from one
binomial term to the next is at most \(\eta\).
Pairing the factors in the multiplicity gives
\(0<d_{n,k}\le C_n x^{n-1}\). Thus the sum of the absolute first
omitted terms is bounded by
\(|h_J|\sum_{r\ge0}(X/(X+r))^p\), and integration bounds the sum.
For the comparison function we use the exact identity
\[
 V_X(s)=\sum_{\substack{x\in q_n+\mathbb Z_{\ge0}\\x<X}}
  (x/X)^{n-1}\exp\!\bigl(s\log(X/x)\bigr)+H_X(1-D).
\]

Euler--Maclaurin summation gives, for \(\Re z+2M>1\) and \(z\ne1\),
\begin{align*}
 H_X(z)&=\frac{X}{z-1}+\frac12+
 \sum_{m=1}^{M}\frac{B_{2m}}{(2m)!}
 \frac{(z)_{2m-1}}{X^{2m-1}}+E_M(z),\\
 |E_M(z)|&\le
 \frac{|B_{2M}|}{(2M)!}\,
 \frac{|(z)_{2M}|}{X^{2M-1}(\Re z+2M-1)} .
\end{align*}
Here \(B_j\) are the Bernoulli numbers. The Fourier series of the
periodic Bernoulli polynomial bounds its absolute value by
\(|B_{2M}|\). Integrating the resulting multiple of
\(X^{\Re z}y^{-\Re z-2M}\) from \(X\) to infinity gives the stated
remainder. Terms with the same \(j+\ell\) are combined before this
bound is applied. The sum of all error bounds is added to the radius
of each of the real and imaginary components.

\subsection{Recovering the winding}

Use indices \(0,1,2,3\) for the open half-planes where, respectively,
\(\Re w,\Im w,-\Re w,-\Im w\) is strictly positive.
The script \texttt{contours.py} takes the first index certified for
the entire image of a closed segment. If no sign is certified,
it bisects the segment and processes the two halves in order.
The calculation uses \texttt{python-flint} 0.9.0 with \(110\)-bit
precision. All segment endpoints, midpoints and half-widths are
exactly representable dyadics. The initial coordinates are multiples of $1/4$ of absolute value at most $1000$. Through depth $35$, even the additional midpoint and radius calculations need fewer than $53$ significant binary digits. The code checks the remainder
conditions over each segment and stops with an error if a sign
remains undecided at depth \(35\).

For consecutive indices \(i,j\), including the last and first of a
closed path, the two half-planes share the image of a common endpoint.
Thus \(j-i\) has a unique representative
\(\delta(i,j)\in\{-1,0,1\}\) modulo \(4\).
On each segment the argument has a continuous determination within
\(\pi/2\) of its half-plane's central direction. Lifting the successive
central directions by increments \(\delta(i,j)\pi/2\) makes these
determinations agree at common endpoints. Consequently the winding
is \(\sum\delta(i,j)/4\).

For \(n=2,3\) we test
\[
 U_X(s)\overline{V_X(s)}=|V_X(s)|^2 G_n(s).
\]
A strict sign certifies that both factors are nonzero, so the label
applies directly to \(G_n\). The positive scale \(|V_X|^2\) may
change between blocks without changing the argument.
For \(n=4,5,6\) we test \(U_X\) alone on the line.
For all five dimensions we partition the upper segment into blocks
\(t\le\Im s\le t+10\) with \(t=0,10,\ldots,T-10\), taking
\[
 K=3+\lfloor n/3\rfloor+\lfloor(t+9)/4\rfloor,\qquad
 J=n+5,\qquad M=9.
\]
The following counts refer to accepted subsegments of the upper
segment before reflection.
\[
\begin{array}{c|r|r|c}
 n&T&\text{Subsegments}&\text{Winding of }G_n\circ\Gamma_N\\ \hline
 2&500&4821&-1\\
 3&1000&8759&-2\\
 4&100&497&\text{--}\\
 5&100&847&\text{--}\\
 6&100&2347&\text{--}
\end{array}
\]
Conjugation supplies the lower segment by reversing the order of
labels and replacing \(i\) by \(-i\bmod 4\).
For \(n=2,3\), Sections~\ref{sec:high2} and~\ref{sec:high3}
give \(|G_n(s)-1|<1\) on the rest of the line beyond the respective
cutoffs. By the closing-arc estimate in the proof of
Theorem~\ref{thm:momentcriterion}, $G_n$ also lies in the open
right half-plane on the large semicircle. Hence the remaining path
has label \(0\) for sufficiently large \(N\). Inserting this label
closes the path and yields the two winding numbers in the table.

\subsection{The four-sphere rectangles}

Finally we test \(U_X\) around each rectangle
\([L,1/2]+i[u,v]\) counterclockwise, starting at \(L+iu\).
A single scale is used on all four sides, with
\(K=3+\lfloor(v+3)/4\rfloor,\ J=10,\ M=8\).
The factor \(X^{s+1-n}/C_n\) has an entire logarithm, so it
contributes zero winding. The computation gives
\[
\begin{array}{r|r|r|r|r}
 L&u&v&\text{Subsegments}&\text{Winding}\\ \hline
 -3/4&-8&8&1990&0\\
 -7/2&8&16&5604&0\\
 -7/2&16&32&3747&0\\
 -7/2&32&64&3753&0\\
 -7/2&64&128&4717&0
\end{array}
\]
The only possible poles of \(Z_4\) are \(2\) and \(4\), both
outside these rectangles. The strict signs exclude boundary zeros.
The argument principle therefore excludes interior zeros as well.
Reflection in the real axis supplies the remaining rectangles and
completes the proof of Proposition~\ref{prop:finite}.

\section{The complete count for the two- and three-spheres}\label{sec:count}
Proposition~\ref{prop:finite} gives both assertions in
\eqref{eq:target} for $n=2,3$. To obtain the additional information
in Theorem~\ref{th:small}, we locate enough distinct real zeros
to exhaust the count, including multiplicities.

\subsection{The positive real zeros}
Recall the continuous extensions $d_n(x)$, $\lambda(x)$ and
$g_n(\lambda)$ of Section~\ref{sec:pos}. The same argument
also handles the positive zeros in dimension four.

Take $n\in\{2,3,4\}$. Set \(p=1/2\), \(L=\lambda(p)\) and \(F(v)=L^v Z_n(2v)\). We prove \(F'(v)<0\) for \(0<v<n/2\) away from poles. The positive factor \(L^v\) preserves all real zeros and their multiplicities.

Apply \eqref{eq:half} to \(f(z)=d_n(p+z)(\lambda(p+z)/L)^{-v}\), using the sum of the logarithms of the two linear factors for the complex power. For \(\Re v>n/2\) this function is holomorphic on the right half-plane including its boundary and decays there as \(O(|z|^{n-1-2\Re v})\). For real \(v>n/2\) the formula reads
\[
F(v)=M(v)+E(v),\qquad
M(v)=\int_L^\infty g_n(\lambda)(\lambda/L)^{-v}\,d\lambda,\qquad
E(v)=2\int_0^\infty\frac{\Im f(it)}{e^{2\pi t}+1}\,dt .
\]
The expression for \(E(v)\) extends to an entire function of \(v\) by replacing \(2\Im f(it)\) by \((f(it)-f(-it))/i\). We continue \(M(v)\) below by integrating each power of \(\lambda\) explicitly.

For real \(v>0\) and \(t\ge0\), \(|\lambda(p+it)|\ge L\) and
\[
\left|\log\frac{\lambda(p+it)}{L}\right|
\le \left(\frac1p+\frac1{p+b}\right)t=\frac nL t .
\]
The inequality follows by integrating the logarithmic derivative along the vertical segment. The polynomial satisfies
\[
\frac{|d_n(p+it)|^2}{d_n(p)^2}
=\left(1+\frac{t^2}{(p+b/2)^2}\right)
\prod_{j=1}^{b-1}\left(1+\frac{t^2}{(p+j)^2}\right)
\le\cosh(\pi t).
\]
The product bound follows by decreasing the first denominator to \(p^2\) and extending the product to infinity. Consequently
\[
|E'(v)|\le 2d_n(p)\frac nL\int_0^\infty t e^{-3\pi t/2}\,dt
=\frac{2d_n(p)n}{L(3\pi/2)^2}.
\tag{A}
\]

For \(n=2\), \(L=3/4\) and \(g_2=1\). Thus \(M(v)=L/(v-1)\), giving \(-M'(v)\ge 3/4\) for \(0<v<1\), while (A) gives \(|E'(v)|<0.49\).

For \(n=3\), \(L=5/4\) and
\[
g_3(\lambda)=\tfrac12\sqrt{\lambda+1}
=\tfrac12\sqrt\lambda+\frac1{4\sqrt\lambda}+R(\lambda),\qquad
-\frac1{16\lambda^{3/2}}\le R(\lambda)\le0
\]
by Taylor's theorem. Therefore
\[
M(v)=\frac{L^{3/2}}{2(v-3/2)}
+\frac{\sqrt L}{4(v-1/2)}+\int_L^\infty R(\lambda)(\lambda/L)^{-v}\,d\lambda.
\]
The magnitude of the negative derivative of the two rational terms is at least \(\sqrt L\) on \((0,1/2)\), using just the second term. On \((1/2,3/2)\) it is at least \(L^{3/2}/2+\sqrt L/4>0.97\). Differentiating the integral introduces a factor $-\log(\lambda/L)$. Integration against $|R(\lambda)|(\lambda/L)^{-v}$ bounds the magnitude of this derivative by \(L^{-1/2}/(16(v+1/2)^2)<0.224\), and (A) gives \(|E'(v)|<0.49\).

For \(n=4\), \(L=7/4\) and \(6g_4(\lambda)=\lambda+2\). Hence
\[
6M(v)=\frac{L^2}{v-2}+\frac{2L}{v-1}.
\]
For \(0<v<2\) off the poles, \(-6M'(v)\ge L^2/4+2L>4.26\), while (A) gives \(6|E'(v)|<3.1\).

In each of these three dimensions \(F\) is strictly decreasing on each interval under consideration. Theorem~\ref{th:sign} excludes zeros below the first pole on the nonnegative real axis. In each gap between poles the change of sign and the strict derivative bound give exactly one simple zero.

\subsection{Lower bounds for the negative real zero counts}\label{sec:lower}
For $n=2$, $P(y)=y$, $a=1/2$ and all three integrals are positive for every $u>0$. At $u=j$ and $u=j+1/2$, $j\ge1$, \eqref{eq:ap} has opposite signs. This gives one or more zeros in each interval $(-2j-1,-2j)$ of Theorem~\ref{th:small}.

For $n=3$, $P(y)=y^2$, $a=1$ and $A>0$. All negative odd integers are genuine simple poles by \eqref{eq:ap}. For each integer $j\ge1$, between the poles at $u=j-1/2$ and $j+1/2$ the continuous factor
\[
 B(u)+D_0(u)-A(u)\tan(\pi u)
\]
runs from $+\infty$ to $-\infty$. We locate at least one root relative to $j$. The partial fraction expansion
\[
 \pi\cot\pi y=\frac1y-\frac{2y}{1-y^2}
             -2y\sum_{r=2}^\infty\frac1{r^2-y^2}
\]
gives, since the sum lies between $0$ and $\sum_{r=2}^\infty (r^2-1)^{-1}=3/4$,
\[
 \frac{1/2-1/u-3/(4(u+2))}{\pi(u+1)}
 \le D_0(u)\le \frac{1/2-1/u}{\pi(u+1)}.
\]
Here we integrate against $y^2(1-y^2)^u$ and use $\int_0^1 y^3(1-y^2)^u\diff y=1/[2(u+1)(u+2)]$. Expanding $1/(e^{2\pi t}-1)$ into exponentials gives
\[
 B(1)=\frac{\zeta(3)}{2\pi^3}+\frac{3\zeta(5)}{2\pi^5}<\frac1{4\pi},
 \qquad B(2)>\frac1{2\pi^3}+\frac3{\pi^5}>\frac1{16\pi}.
\]
The upper bound uses $\zeta(3),\zeta(5)<2$. Thus $B+D_0<0$ at $1$ and $B+D_0>0$ at $2$. For $u\ge3$ the lower bound on $D_0$ is positive. Besides the exact zeros at $u=j$, this proves the existence of a distinct zero in $(1/2,1)$ and one in each $(j,j+1/2)$ for $j\ge2$. The global count will show these lower bounds are sharp.

\subsection{Exhaustion of the real lists}
\begin{proof}[Proof of Theorem~\ref{th:small}]
For $n=2,3$, Proposition~\ref{prop:finite} gives $w_n(1/2)=-1,-2$,
respectively. Thus Theorem~\ref{thm:momentcriterion} gives
$L_n(1/2)=0$ in both dimensions. Using the notation of
Section~\ref{sec:momentcriterion}, \eqref{eq:divisor-count}
now reads
\[
 R_N=N+1+K_N+w_n(1/2)
\]
for all sufficiently large $N$. The half-disk meets the real axis
in $[-2N-3/2,1/2]$.

For $n=2$ there are no poles in the half-disk, so $R_N=N$.
Section~\ref{sec:lower} supplies $N$ distinct zeros, one in each
of the intervals $(-2j-1,-2j)$ for $1\le j\le N$.

For $n=3$ the poles inside are $-1,-3,\ldots,-2N-1$. Hence
$K_N=N+1$ and $R_N=2N$. The $N$ negative even integers and the $N$
additional zeros in Section~\ref{sec:lower} attain this count.
Every listed zero in either dimension is therefore simple. Letting
$N$ grow exhausts the real axis to the left of $1/2$. The calculation
on the positive axis completes the two lists.
\end{proof}

\section{A common tail bound for dimensions 4 through 24}\label{sec:tail}

We turn to the remaining finite computations in \eqref{eq:target}.
Instead of choosing separate large-height arguments as for $S^2$
and $S^3$, we derive one estimate with two adjustable parameters,
a spectral cutoff $K$ and a height cutoff $T$. Table~\ref{tab:cases}
gives the choices that make the bound strictly smaller than one.

For $n\ge4$ put $b=n-1$, $\nu=n-2d\in\{0,1\}$, $m=d+\nu$.
Take $s=1/2+it$ with $t>0$, $K\ge1$ integral, $X=K+a$. For
$x=k+a$ write
\[
 \frac{d_{n,k}}{C_n}
 =x^b\prod_{j=1}^{d-1}(1-(a-j)^2/x^2)
 =x^b\sum_{\ell=0}^{d-1}c_\ell x^{-2\ell}.
\]
For the bounds below set
\[
 M_h(t)=\sum_{\ell=0}^{\min(h,d-1)}
 |c_\ell|\frac{(0.51\,t a^2)^{h-\ell}}{(h-\ell)!},
 \qquad
 \epsilon_p=\begin{cases}2^{1/2-p}&n\text{ even},\\
 0&n\text{ odd},\end{cases}
\]
\[
 Q_*=\frac{\zeta(b+1/2)}{(1-\epsilon_b)\zeta(2b+1)},
 \qquad \mathcal L(t)=\frac{(t/(2\pi))^b}{Q_*}.
\]
Define five error terms, suppressing $t$ on the right,
\begin{align*}
 A_*&=(1-a^2/(a+1)^2)^{-1/4}\frac{X^{b+1/2}}{b+1/2},\\
 B_*&=\sum_{h=0}^{d-1}M_h\frac{X^{b+1/2-2h}}{b+1/2-2h},\\
 C_*&=M_m(1-a^2/X^2)^{-m-1/4}\frac{(X-1)^{-1/2-\nu}}{1/2+\nu},\\
 D_*&=\tfrac32\nu M_d\sqrt t,\\
 E_*&=Q_*\sum_{h=1}^{d-1} M_h(2\pi/t)^{2h}
             (1+\epsilon_{b-2h})\zeta(b+1/2-2h).
\end{align*}

\begin{lemma}\label{lem:tail}
Suppose $T\ge448$, $X\le T/4$ and
$(d+1/4)^2+T^2/4\le(0.51T)^2$. Then
\begin{equation}\label{eq:uniformtail}
 \sup_{|t|\ge T}|G_n(1/2+it)-1|
 \le \left[\frac{A_*+B_*+C_*+D_*}{\mathcal L}+E_*\right]_{t=T}.
\end{equation}
\end{lemma}
\begin{proof}
It suffices to use $t\ge T$. For $x\ge X$, expand
$(1-a^2/x^2)^{-s/2}$ in $a^2/x^2$. For the term with coefficient
$c_\ell$ retain indices $j$ with $h=\ell+j<m$. This gives the
coefficient
\[
 e_h(s)=\sum_{\ell=0}^{\min(h,d-1)}c_\ell
       \frac{(s/2)_{h-\ell}a^{2(h-\ell)}}{(h-\ell)!}
\]
of $\zeta(s-b+2h,X)$. Here $(z)_j$ is the rising factorial.
Since $|s/2+r|\le0.51t$ for $0\le r\le d$, we have
$|e_h|\le M_h$ through $h=m$. For the remainder with first
omitted index $J=m-\ell$, Taylor's integral formula multiplies
the first omitted term by
\[
 \int_0^1 J(1-y)^{J-1}(1-ya^2/x^2)^{-s/2-J}\,dy .
\]
Its modulus is at most $(1-a^2/X^2)^{-m-1/4}$.
The remaining common power of $x$ in absolute value is
$x^{-3/2-\nu}$. Integration from $X-1$ to infinity gives $C_*$.
The remainder converges locally normally for $\Re s>-\nu$, so
the expansion continues from the domain of absolute convergence
to our line.

Complete every term $h<d$ to shift $q_n$. The term $h=0$
now gives $F_n$. The original terms $1\le k<K$ and the finite
sums subtracted on completion are bounded by $A_*$ and $B_*$
respectively. Indeed $d_{n,k}/C_n\le x^b$ and each increasing
power $x^{b-1/2-2h}$ is bounded by its integral over $[x,x+1]$.

When $\nu=1$ the remaining term $h=d$ uses $\zeta(s,X)$ with
integral $X$. Put $Y=\lceil t/4\rceil$, so $X\le Y\le0.253t$.
The sum from $X$ to $Y-1$ is bounded by $2\sqrt Y$ in modulus.
Euler--Maclaurin summation through $B_2$, with periodic remainder
bounded using $\sup_{[0,1]}|B_2|=1/6$, gives
\[
 |\zeta(s,Y)|\le \frac{\sqrt Y}{t}+\frac1{2\sqrt Y}
 +\frac{|s|}{12Y^{3/2}}\left(1+\frac{|s+1|}{3/2}\right).
\]
Since $|s|,|s+1|\le1.001t$ and $Y\ge t/4$,
\[
 \frac{|\zeta(s,X)|}{\sqrt t}
 \le 2\sqrt{0.253}+\frac{\sqrt{0.253}+1}{448}
 +\frac{2(1.001)}{3}\left(\frac1{448}+\frac{2(1.001)}3\right)<1.5 .
\]
This proves the bound $D_*$.

For any positive integer $p$, the functional equation and gamma
recurrence on this line give
\[
 |\zeta(s-p)|=(2\pi)^{-p}|\zeta(1-s+p)|\prod_{r=1}^p|r-s|.
\]
Indeed $|\Gamma(1/2-it)|^2=\pi/\cosh(\pi t)$ and the squared
modulus of the cosine factor is $\cosh(\pi t)/2$. For the shift
$1/2$ the extra factor $2^{s-p}-1$ has modulus between
$1-\epsilon_p$ and $1+\epsilon_p$. The Euler product bounds
$1/|\zeta(n-s)|$ by $\zeta(b+1/2)/\zeta(2b+1)$, whence
$|F_n|\ge\mathcal L$. In the ratio for a completed term
$1\le h<d$ the first $b-2h$ factors in the product cancel.
Bounding the remaining factors below by $t$ gives $E_*$.
The right side of \eqref{eq:uniformtail} before evaluation at $T$ is
a sum of negative powers of $t$ with nonnegative coefficients.
This proves the assertion.

\end{proof}

\section{Interval certificates in dimensions 4 through 24}\label{sec:comp}

We describe the computation in Table~\ref{tab:cases}.
Each row specifies $T,K$ for Lemma~\ref{lem:tail}. The program
\texttt{tails.py} verifies the displayed strict upper bound for
the right side of \eqref{eq:uniformtail} with 110-bit ball arithmetic.
For the segment $0\le t\le T$ on $s=1/2+it$, the two programs use
160-bit arithmetic in Arb via \texttt{python-flint} \cite{Arb}.
The integer $K$ is chosen anew in each block on the segment.

\subsection{Enclosures and the winding number}
For $D=n-s$ and $X=K+a$ use
\[
 U=X^{1-D}Z_n(s)/C_n,\qquad
 V=Q(1-D)(2\pi X)^{-D}\Gamma(D)\cos(\pi D/2)\zeta(D).
\]
Here $V=X^{-D}F_n(s)/2$ is nonzero, so
$U\overline V=2X|V|^2G_n$. Using different $X$ on adjacent
segments preserves the argument. Thus $U=U_X$ and $V=V_X/(2X)$ with the notation of
Section~\ref{sec:finite}. We evaluate $U$ with exactly the two
truncations and error bounds given there. The parameters now depend
on $n$ and the height block. The programs check $p>1$, $\eta<1$
and $\Re z+2M>1$ for every Euler--Maclaurin argument $z$, adding
all absolute errors to both coordinate radii. The functional
equation above is used to evaluate $V$.

As in Section~\ref{sec:finite}, each accepted closed subsegment
receives an open half-plane label for the image of $U\overline V$.
Failure to find a label triggers bisection or stops the calculation
at the depth limit. The reflected and reversed list gives the lower
path. The remaining rays and large semicircle receive label zero.
The sum of the successive signed increments divided by four is
the winding. In particular, the tables certify nonvanishing on
entire subsegments.

\paragraph{Dimensions four through twelve.}
For each block $[t_0,t_0+8]$ starting at a nonnegative multiple of
eight below $T$, \texttt{wind.py} uses
\[
 K=\max\{3,\lfloor(t_0+15)/4\rfloor-\lfloor b/2\rfloor\},
 \qquad J=n+9,\qquad M=11.
\]
It evaluates both $U$ and $V$ directly on complex rectangles
enclosing the subsegments, with maximum bisection depth 35.
All centers and radii used for the subdivisions are exact dyadic
rationals.

\subsection{Interval enclosures in dimensions 13 through 24}
The program \texttt{fast.py} uses the same 160-bit arithmetic, normalized
functions $U,V$, and half-plane labels. We describe two changes that
reduce interval overestimation. Write $D=n-s$, $a=(n-1)/2$ and $X=K+a$.

\paragraph{Enclosing the denominator.}
Put
\[
 H(D)=(2\pi X)^{-D}\Gamma(D)\cos(\pi D/2),\qquad
 \epsilon_n=\begin{cases}1&n\text{ odd},\\-1&n\text{ even}.\end{cases}
\]
We have $V=\epsilon_n H(D)(1+e(D))$, where $|e(D)|<1/256$.
Indeed $\sigma=\Re D\ge12.5$ gives
\[
 |\zeta(D)-1|\le2^{-\sigma}+\frac{2^{1-\sigma}}{\sigma-1}
 <1/1024,
 \qquad |2^{1-D}|<1/1024.
\]
In odd dimensions the relative factor is $\zeta(D)$ and in even
dimensions it is $(1-2^{1-D})\zeta(D)$, so the bound follows.
For a vertical segment $I$ in the $D$-plane with midpoint $D_0$
and half-length $h$, $H$ is holomorphic and nonzero on $I$. Its
logarithmic derivative is
\[
 L(D)=\psi(D)-\tfrac{\pi}{2}\tan(\pi D/2)-\log(2\pi X),
\]
with $\psi=\Gamma'/\Gamma$. If $[L]$ is a complex rectangle enclosing
$L(I)$, then
\[
 H(I)\subset H(D_0)\exp\bigl(i[-h,h]\,[L]\bigr).
\]
This follows by integrating $L$ along the line from $D_0$ and using
convexity of the rectangle to contain the average. The program multiplies
this enclosure by $\epsilon_n$ and by a square centered at $1$ with
half-side $1/256$.

\paragraph{Taylor evaluation of the numerator.}
Let $P(s)$ denote the finite expression for $U$ after the binomial
and Euler--Maclaurin truncations, before adding either error.
Its only possible poles are at the integers $n-2i$ from the terms
$X/(s+2i-n)$. On a segment centered at $s_0=1/2+ic$ with
half-length $h$, use the radius $R=\max(3/8,\min(4,c/2))$.
Either $R<1/2$ or $R<c$, so the closed disk is free of these poles.
Interval evaluation over the circumscribed square supplies an upper
bound $B$ for $|P|$ on the disk. For $h<R$ use the Taylor polynomial
of $P$ at $s_0$ through degree 13. Its coefficients are computed by
truncated power series arithmetic in \texttt{acb\_series} with
precision 14 in the series variable. Cauchy's estimate bounds the
omitted Taylor tail on the segment by
\[
 B\frac{(h/R)^{14}}{1-h/R}.
\]
We add both original truncation bounds evaluated on the segment.
Thus Cauchy's estimate concerns only the finite expression and
does not require the original error bounds on the larger disk.
The resulting combined error is added to both coordinates of the
polynomial enclosure, evaluated by Horner's method.

\paragraph{Parameters.}
For a block $[t_0,t_0+8]$, $t_0=0,8,\ldots,T-8$, put
$r=\lfloor a\rfloor$, $k=\lfloor(t_0+15)/4\rfloor-r$.
The last column specifies how to evaluate $U$.
\[
\begin{array}{c|c|c|cc|c}
 n&t_0& K&J&M&\text{Method}\\ \hline
 13\text{--}18 &[0,64)&\max(6,k)&n+16&14&\text{Taylor}\\
 &[64,192)&\max(6,k)&n+16&18&\text{Taylor}\\
 &[192,T)&\lfloor(t_0+8)/5\rfloor-r&n+9&23&\text{Direct}\\ \hline
 19\text{--}24 &[0,64)&\max(10,k)&n+16&19&\text{Taylor}\\
 &[64,192)&\max(10,k)&n+16&21&\text{Taylor}\\
 &[192,512)&\lfloor2(t_0+8)/9\rfloor-r&n+9&26&\text{Taylor}\\
 &[512,T)&\lfloor2(t_0+8)/11\rfloor-r&n+9&30&\text{Direct}
\end{array}
\]
Taylor evaluation starts on intervals of length $1/8$ below height
$2$ and length $1$ thereafter. The program bisects and recomputes
the Taylor model if the combined error is not certified to be
less than $|P(s_0)|/8$. This test is only for efficiency.
The actual certificate is always a strict coordinate sign for
$U\overline V$ over each accepted segment. The program bisects
again as necessary to certify such a sign, retaining the Taylor model
when applicable. Direct evaluation starts with the full block.
The computation stops as inconclusive if a Taylor recursion reaches
depth 10 or a coordinate sign still fails at depth 24.
All segment endpoints, midpoints and radii used for subdivision are
exact dyadic numbers.

\clearpage
\subsection{Results of the computation}
\begin{table}[htbp]\centering
\caption{Cutoffs, tail bounds and certified winding numbers.}\label{tab:cases}
\smallskip
\begin{tabular}{rrrrrr}
\toprule
$n$&$T$&$K$&Bound in \eqref{eq:uniformtail}&Upper subsegments&$w_n(1/2)$\\
\midrule
4&512&13&$<0.850$&14419&$ -2$\\
5&448&16&$<0.876$&11236&$ -3$\\
6&448&17&$<0.774$&12310&$ -3$\\
7&448&20&$<0.965$&12427&$ -4$\\
8&512&22&$<0.878$&15106&$ -4$\\
9&576&26&$<0.953$&17671&$ -5$\\
10&704&29&$<0.871$&23673&$ -5$\\
11&832&35&$<0.878$&31004&$ -6$\\
12&960&38&$<0.911$&48334&$ -6$\\
\midrule
13&1152&45&$<0.887$&1425&$ -7$\\
14&1280&48&$<0.953$&1759&$ -7$\\
15&1536&56&$<0.905$&2280&$ -8$\\
16&1792&61&$<0.885$&3015&$ -8$\\
17&2048&70&$<0.879$&3706&$ -9$\\
18&2304&73&$<0.883$&5534&$ -9$\\
\midrule
19&2560&79&$<0.894$&1825&$ -10$\\
20&2816&83&$<0.909$&2113&$ -10$\\
21&3200&88&$<0.879$&2456&$ -11$\\
22&3456&91&$<0.903$&2810&$ -11$\\
23&3840&96&$<0.888$&3444&$ -12$\\
24&4096&100&$<0.918$&4619&$ -12$\\
\bottomrule
\end{tabular}
\end{table}
Each count in the fifth column refers to the upper part of the
diameter up to $T$. All rows give $w_n(1/2)=-\lceil n/2\rceil$.
Theorem~\ref{thm:momentcriterion} now proves the strict inequality
for $4\le n\le24$, including all heights. Together with
Theorem~\ref{th:small} this proves the finite range in
Theorem~\ref{con:strict}. The supplied script \texttt{verify.py}
reruns the bounds and the two interval procedures.

\addtocontents{toc}{\protect\par\protect\addvspace{15pt}\protect\noindent{\protect\color{accent}\protect\sffamily\protect\bfseries\protect\normalsize The proof in dimensions 25 and higher}\protect\par\protect\nobreak}
\section{Boundary integrals for a continuous dimension parameter}\label{sec:transition}

It remains to prove \eqref{eq:target} simultaneously for all
$n\ge25$. We first replace $Z_n$ on the boundary by a normalized
function $J$ with the same zeros there. The integral formula for $J$
continues in the dimension parameter. Once we know that the
continued family is nonzero, the argument at any one point fixes a
continuous choice of argument throughout the family.

Write
\[
 b=n-1,\quad a=b/2,\quad s=2v=1/2+2iB,\quad w=-v,\quad h=B/b.
\]
In Sections~\ref{sec:transition}--\ref{sec:match}, $B$ is half the
height in the frequency variable. The same letter with an argument
in Section~\ref{sec:formula} denoted a moment. In the
low-height estimate we also use $T=B$. Put
\[
 (\chi_n(v),c_+,c_-)=
 \begin{cases}
 (1,1/(2i),-1/(2i))&n\text{ even},\\
 (\cot(\pi v),1/2,1/2)&n\text{ odd}.
 \end{cases}
\]
We extend a normalized boundary function in $b$ while holding one
of the two coefficient pairs fixed. The extension requires no
interpretation of a sphere of nonintegral dimension.

\subsection{The exact pair of integrals}
For any real $b\ge24$ and $\Im\rho<0$ set
\[
 q=\tfrac12-i\sqrt{\rho-1/4},\qquad
 \mathcal{G}_b(\rho)=
 \frac{\Gamma(1+bq)\Gamma(1+b(1-q))}{\Gamma(1+b)}\,e^{-i\pi bq}.
\]
Here $\mathcal{G}_b(\rho)$ denotes an integral kernel, distinct from the
comparison quotient $G_n(s)$ of Section~\ref{sec:left}.
We have $\rho=q(1-q)$ and $q\to0$ at zero. Take lower boundary
values on the positive real axis. Define
\[
 I_-^*(w)=\operatorname{FP}\!\int_0^\infty \rho^{w-1}\mathcal{G}_b(\rho)\,d\rho,
 \qquad I_+^*(w)=\overline{I_-^*(\overline w)},\qquad
 J=c_+e^{-i\pi w}I_+^*(w)+c_-e^{i\pi w}I_-^*(w).
\]
The finite part is the continuation from $\Re w>0$ obtained
by subtracting 1 up to a positive cutoff $r$ and adding $r^w/w$.
This works for $\Re w>-1$, $w\ne0$. The two integrals vary
continuously in $b,B$ by local domination, using $\mathcal{G}_b=1+O(\rho)$
near zero and gamma decay at infinity. All logarithms and square
roots in the integrals use principal branches unless indicated.

\begin{lemma}\label{lem:exact}
At integral $b=n-1\ge24$ with the associated parity choice we have
\begin{equation}\label{eq:pair}
 J=\pi b^{-2w}\chi_n(-w)Z_n(-2w).
\end{equation}
\end{lemma}
\begin{proof}
We use the finite-part formula \eqref{eq:fp}. In the
part $0<\rho<1/4$ put $x=bq$. Set
$D_b(x)=\Gamma(1+x)\Gamma(b-x)/\Gamma(b)$ and
$f(v)=c_+e^{i\pi v}+c_-e^{-i\pi v}$. By recurrence the gamma
quotient is $(1-x/b)D_b(x)$, and $\rho=(x/b)(1-x/b)$.
The contribution to $J$ is
\[
 b^v\operatorname{FP}\!\int_0^a
 x^{-1-v}D_b(x)(1-2x/b)(1-x/b)^{-v}f(v+x)\,dx .
\]
In the even case $f(v)=\sin(\pi v)$, and in the odd case
$f(v)=\cos(\pi v)$. The displayed integral agrees with the
real-axis term of $\pi b^{2v}\chi_n(v)Z_n(2v)$ by that formula,
since the odd multiplier cancels $\tan(\pi v)$. Changes of
variable at the finite endpoint are justified first for $\Re v<0$.

For $\rho>1/4$ put $t=b\sqrt{\rho-1/4}$, so $bq=a-it$.
Let $\mathcal P(t)=|P(it)|$ with $P$ from
Section~\ref{sec:formula}, and set $\eta=1$ in even
dimension and $-1$ in odd dimension. Recurrence and reflection give
\[
 |\Gamma(1+a+it)|^2=
 \frac{\pi(a^2+t^2)\mathcal P(t)}{t}
 \begin{cases}
 1/\cosh(\pi t)& n\text{ even},\\
 1/\sinh(\pi t)& n\text{ odd}.
 \end{cases}
\]
It follows that the added portion in $I_-^*(w)$ equals
\[
 e^{-i\pi a}\frac{4\pi}{b!}
 \int_0^\infty(1/4+t^2/b^2)^w
               \frac{\mathcal P(t)}{e^{2\pi t}+\eta}\,dt .
\]
The other sign changes only the phase to $e^{i\pi a}$.
The sum of the phases with the coefficients in $J$ is
$f(a-w)=(-1)^n(-1)^{d-1}\cos(\pi v)$. Thus this gives exactly
the vertical term in the same formula.
\end{proof}

\subsection{A saddle and its ray}

Write $\zeta=\log\rho$ on the strip $-\pi<\operatorname{Im}\zeta<0$
and put
\[
 F(\zeta)=q\log q+(1-q)\log(1-q)-i\pi q,\qquad
 W=\pi+i\big(\log q-\log(1-q)\big).
\]
Here $\operatorname{Im}q<0$ and $\operatorname{Re}q<1/2$.
The ratio $q/(1-q)$ lies in the lower half of the unit disk
and its argument is $\arg q-\arg(1-q)$. Thus $W=x-iy$ with
$\pi<x<2\pi$ and $y>0$. These parameters describe the strip
bijectively. Indeed $q/(1-q)=e^{-i(W-\pi)}$ determines $q$
with the stated inequalities, whence $\operatorname{Im}(q(1-q))<0$.
Direct calculation gives
\[
 \rho=\frac1{4\sin^2(W/2)},\qquad
 \frac{dW}{d\zeta}=-\tan(W/2),\qquad
 F'(\zeta)=\frac{W}{2\sin W}.
\]
For each $h>0$ there is exactly one $\zeta_h$ in this strip with
$F'(\zeta_h)=ih$. In fact $\operatorname{Re}F'=0$ requires
\[
 \tfrac32\pi<x<2\pi,\qquad x\tan x=-y\tanh y.
\]
The left side increases strictly from $-\infty$ to $0$ since
$x+\sin x\cos x>0$. Hence $x=x(y)$ is smooth. At these points
\[
 F'=ih(y),\qquad h(y)=\frac{x}{2\cos x\sinh y}
                 =\frac{-y}{2\sin x\cosh y}>0.
\]
Differentiation gives
\[
 F''=ih(y)-\frac{1/2+ih(y)}{1+\cos W},\qquad
 \operatorname{Re}F''=
 -\frac{1+\cos x\cosh y-y\tanh y}{2|1+\cos W|^2}<0 .
\]
For the last inequality use
$\cos x=(1+(y\tanh y/x)^2)^{-1/2}>(1+y^2/16)^{-1/2}$
and $\cosh y\ge 1+y^2/2>y\sqrt{1+y^2/16}$.
Since $dW/d\zeta$ is finite and nonzero, differentiating
$F'=ih(y)$ along $x(y)-iy$ shows that $h'(y)\ne0$.
As $y$ goes from zero to infinity, $x$ goes from $2\pi$ to
$3\pi/2$ and $h(y)$ goes from infinity to zero. This proves
existence and uniqueness, as well as smooth dependence on $h$.

Let $\beta_h=-\operatorname{Im}\zeta_h$. Every stationary point
of $\operatorname{Re}F$ along a horizontal line in the strip is
a strict local maximum by the inequality just proved. Thus on
$\zeta=\zeta_h+u$ with $u$ real the unique maximum occurs at
$u=0$, with strict increase before it and strict decrease after it.
Since $F(\zeta)\to0$ at the left end of this line, we have
$\operatorname{Re}F(\zeta_h)>0$.

\subsection{Rotation of the rays}
For any fixed $b$ the ray in $I_-^*$ may be rotated into the
open lower half-plane. The gamma factors have no poles there
and $\mathcal{G}_b$ stays bounded near $1/4$. Uniformly on
$-\beta_*\le\arg\rho\le0$ for fixed $0<\beta_*<\pi$,
\[
 F(\log\rho)=-2\pi\sqrt\rho+O(\log|\rho|)
 \qquad (|\rho|\to\infty)
\]
by $q=1/2-i\sqrt\rho+O(|\rho|^{-1/2})$ and
$\log q-\log(1-q)=-i\pi+O(|\rho|^{-1/2})$.
The arguments of $q$ and $1-q$ stay away from $\pm\pi$ at
infinity in this sector. Stirling's formula at fixed $b$ therefore
gives $\log |\mathcal{G}_b(\rho)|=b\Re F+O_b(\log|\rho|)$, so the large
arcs contribute zero in the limit. Deform first for $\Re w>0$
and continue at the origin. This argument also permits bent
contours in the strip with fixed directions at both ends.
The reflected statement holds for $I_+^*$.

\subsection{How the estimates fit together}\label{sec:ranges}
For a fixed choice of the two coefficients $c_\pm$, the parameters
range over $b\ge24$ and $B\ge0$. The following table lists the
estimates in order of increasing height. Adjacent ranges share their
endpoints, where we will compare the arguments of the normalizing
factors.

\begin{center}
\small\renewcommand{\arraystretch}{1.2}
\begin{tabular}{@{}lll@{}}
\toprule
Height range & Estimate for the normalized integral & Result\\
\midrule
$0\le B\le8$ & Nonvanishing by quadrature & Lemma~\ref{lem:strict-low}\\
$B\ge8$, $0<h\le10^{-3}$ & Real projection $>0.15$ & Theorem~\ref{thm:small-h}\\
$B\ge8$, $10^{-3}\le h\le3/4$ & Real projection $>0.049$ & Theorem~\ref{thm:strip}\\
$3/4\le h\le10$ & Relative error $<0.95$ & Theorem~\ref{thm:strictmiddle}\\
$h\ge10$ & Relative error $<1/5$ & Theorem~\ref{thm:strictfar}\\
\bottomrule
\end{tabular}
\end{center}

The first two estimates use the original gamma factors. For the last
three we work from large $h$ downwards. Section~\ref{sec:strictfar}
introduces a reflected integral and compares its first harmonic
with a Gaussian integral. Section~\ref{sec:strictmiddle} refines
the error bounds on a compact interval. At smaller $h$ the remaining
harmonics are harder to separate, so Section~\ref{sec:strip}
estimates a real projection of the full integral.
Section~\ref{sec:match} then follows the argument in increasing
height to determine the winding.

\section{Low heights \texorpdfstring{$0\le B\le8$}{0 to 8}}\label{sec:strict-low}
We prove a uniform statement in a continuous dimension parameter.
Keep the definitions of $I_\pm^*$ and $c_\pm$ in the exact integral
formula. In this section put
\[
 v=1/4+iT,\qquad w=-v,\qquad L=\log b,\qquad
 J=c_+e^{i\pi v}I_+^*(-v)+c_-e^{-i\pi v}I_-^*(-v).
\]

\begin{lemma}\label{lem:strict-low}
For every real $b\ge24$ and either fixed choice of parity,
$J\ne0$ for $0\le T\le8$. The function $J$ is continuous on this
rectangle and $J<0$ when $T=0$. In particular its argument can
be chosen continuously starting at $\pi$ along the lower edge.
\end{lemma}

\begin{proof}
Put $W=L+i\pi$, $\theta=\arg W$ and $g=-i/W$. In the negative-sign
integral make the substitution $x=bq=gr$, so
$\rho=(x/b)(1-x/b)$. The path for $r$ consists of the segments
from zero to $14$ and then to $r_0=14+24i$, followed by
$r=r_0+Wy$ for $0\le y<\infty$. Define
\[
 E_b(x)=\frac{b^x\Gamma(b-x)}{\Gamma(b)},\qquad
 B(r,v)=e^{ir}\Gamma(1+x)E_b(x)(1-2x/b)(1-x/b)^{-v},
\]
\[
 A(T)=\operatorname{FP}\!\int r^{-1-v}B(r,v)\,dr .
\]
Then $I_-^*(-v)=b^v g^{-v}A(T)$. Indeed $-Wx=ir$,
$d\rho=(1-2x/b)dx/b$ and the other factors follow by gamma
recurrence. On the finite segments $\Im x<0$ away from zero,
$|x|\le|r_0|/|W|<6.25$. On the final ray
$x=\alpha-i(\beta+y)$ with
\[
 0<\alpha=\frac{24L-14\pi}{L^2+\pi^2}<5/2,\qquad
 0<\beta=\frac{14L+24\pi}{L^2+\pi^2}<6.25 .
\]
The bound on $\alpha$ follows by completing the square. The angle $\arg x$ increases from $-\pi/2-\theta$ along the finite path and then stays between $-\pi/2$ and zero. Thus the principal logarithms of $g$ and $r$ add to that of $x$.
The path lies in $\Im x<0$, $\Re x<b/2$, and therefore
$\Im\rho<0$. The original path in $x$ follows $[0,b/2]$ and then
descends vertically. No gamma poles occur in the deformation.
The joining segments at large negative imaginary part contribute
zero in the limit by exponential decay of the gamma factors and
$e^{-i\pi x}$. Deform first for $\Re v<0$, then continue at zero.
The integral varies continuously with $b,T$ by the same estimates
locally uniformly, using subtraction at zero. All powers in the
formula for $A$ use the principal logarithm.

By conjugation and $\arg g=-\pi/2-\theta$ we have
\[
 \frac{J}{c_- e^{-i\pi v} b^v g^{-v}}
 = A(T)+\frac{c_+}{c_-} e^{i(\pi-2\theta)v}\overline{A(-T)}.
\]
We enclose both choices $c_+/c_-=\pm1$. Below, all bounds for $A$
hold on $|T|\le8$.

\paragraph{Gamma estimates.}
For $|x|\le8$ and $q=x/b$ we use
\[
 \log E_b(x)
 =\sum_{j=1}^\infty\frac{q^j}{j}
       \left(\frac{x}{j+1}+\frac12\right)
   +\frac{q}{12b(1-q)}+\epsilon,\qquad
 |\epsilon|\le\frac{1}{180}\left((b-8)^{-3}+b^{-3}\right).
\]
In fact Stirling's expansion through $1/(12z)$ has remainder bounded
by $1/(180(\Re z)^3)$ for $\Re z>0$.
The next term $-1/(360z^3)$ and the integral of the periodic
fourth Bernoulli polynomial divided by $4(z+t)^4$ each have modulus
at most $1/(360(\Re z)^3)$. Apply this to $b-x$ and $b$, and
expand $(b-x-1/2)\log(1-q)+x$. It follows that $|E_b(x)|<8$
for $|x|\le8$ by $|q|\le1/3$. At the quadrature nodes the
program checks $|x|<7$, $|q|<3/10$. The first 15 terms suffice
there with total error below $3\cdot10^{-6}$ in the logarithm,
by bounding the remaining series by
$(7/17+1/2)(3/10)^{16}/(16(1-3/10))$.

\paragraph{End pieces.}
On $|r|\le1$ one has $|x|<1/4$, $|\Gamma(1+x)|<2$ by the gamma
integral, $|E_b(x)|<1.02$ by the estimate above, and
$|(1-x/b)^{-v}|\le\exp(9/95)$. Hence $|B(r,v)|<8$.
The coefficient of $r$ is
\[
 a_1=i+g\big(-\gamma+(v-2)/b+L-\psi(b)\big)
\]
where $\gamma$ is Euler's constant and $\psi=\Gamma'/\Gamma$.
Replace it by $\widetilde a_1$ omitting $L-\psi(b)$.
Log-convexity and the recurrence give
$\psi(b)\le L\le\psi(b+1)=\psi(b)+1/b$.
For $\delta=1/64$ the integral from zero to $\delta$ is therefore
approximated by
\[
 \delta^{-v}\left(-\frac1v+\frac{\delta\widetilde a_1}{1-v}\right)
\]
with error at most
\[
 \frac{1}{96}\frac{\delta^{3/4}}{3/4}
   +\frac{8}{1-\delta}\frac{\delta^{7/4}}{7/4}<0.004
\]
by Cauchy's estimate for the remaining coefficients.

On the final ray $r=r_0+Wy$ the gamma integral and the beta
integral give
\[
 |\Gamma(1+x)E_b(x)|\le
 \Gamma(1+\alpha)\frac{b^\alpha\Gamma(b-\alpha)}{\Gamma(b)}
 \le\Gamma(1+\alpha)
   \left(\frac b{b-\alpha-1}\right)^\alpha <10.
\]
For the middle inequality use
$(1-t)^{b-\alpha-1}\le e^{-(b-\alpha-1)t}$ in
$\alpha\mathrm B(\alpha,b-\alpha)$. Also
$|\arg r|\le\arg r_0<1.05$,
$|\arg(1-x/b)|\le(6.25+y)/21$ and
$|1-x/b|^{-1/4}<1.04$. Since
\[
 |1-2x/b|e^{-(\pi-8/21)y}
 \le (1+2(6.25+y)/24)e^{-(\pi-8/21)y}<2,
 \qquad |r|\ge (27+|W|y)/\sqrt2 ,
\]
the absolute contribution is at most
\[
 10\cdot1.04\cdot2\,e^{-24+8(1.05+6.25/21)}
       \frac{4\cdot2^{5/8}}{27^{1/4}}<0.001.
\]

\paragraph{Quadrature on the two finite segments.}
Partition $[\delta,14]$ by successively multiplying the left endpoint
by $5/4$, shortening the last panel to end at $14$.
Use eight panels of length three on the vertical segment.
For each panel with complex center $c$ and half-displacement $d$,
we have $|d|/|c|<0.112$. In the disk $|r-c|\le |c|/4$
the integrand $r^{-1-v}B(r,v)$ is holomorphic with modulus
below $10^{19}$. To verify this note
$|r|\ge 3\delta/4$, $|\arg r|\le1.05+\arcsin(1/4)<1.31$,
$|x|<8$ and
$-3\pi/4-\arcsin(1/4)\le\arg x<0$.
Thus $|x+j|\ge j/2$ for every positive integer $j$.
For $\Re x<0$, shifting by $\lceil-\Re x\rceil$ and using
the gamma integral gives $|\Gamma(1+x)|\le2$, because the
recurrence denominator is at least $k!/2^k\ge1/2$ for a shift $k$.
For $\Re x\ge0$ the bound $8!$ follows from the same integral.
Finally $|e^{ir}|\le e^7$,
$|1-2x/b|\le5/3$ and
$|(1-x/b)^{-v}|\le(3/2)^{1/4}\exp(8\arcsin(1/3))$.
The product of these bounds, including
$(3\delta/4)^{-5/4}e^{8\cdot1.31}$ and $|E_b(x)|<8$,
is less than $10^{19}$.

The 38-point Gauss--Legendre rule is exact on Taylor polynomials
through degree 75. The weights are positive and sum to two.
By Cauchy's estimate on the disk above, the sum of absolute
quadrature errors on both segments is bounded by
\[
 2\cdot38\cdot10^{19}\frac{0.448^{76}}{1-0.448}<0.001 .
\]
Thus an extra radius $1/50$ on each component of $A(T)$
more than covers all end piece and quadrature errors.

\paragraph{Interval calculation.}
The file \texttt{low.py} uses 76-bit ball arithmetic. It covers
$0<p=1/L\le1/\log24$ by 64 closed equal subintervals of
$[0,81/256]$. The input $1/b=e^{-1/p}$ is extended continuously
to zero, and $g=-ip/(1+i\pi p)$.
For the gamma factor $\Gamma(1+x)$ at a rectangular enclosure of
$x$ with midpoint $x_0$, use its value at $x_0$ times
\[
 \exp\!\left((x-x_0)\psi(1+x_0)+E\right),\qquad
 |E|\le\frac{|x-x_0|^2}{2}
 \left(\sum_{j=1}^{16}|j+x|^{-2}
             +\frac1{16+\Re x}\right).
\]
On the right the rectangle is used for $x$, enclosing the whole
segment from $x_0$. This follows by the trigamma series and an
integral bound on its tail. All enclosures must be finite to
certify a sign or a positive modulus.
For each $p$ interval bisect $[0,8]$ in $T$ until the enclosures
for both signs exclude zero, stopping as inconclusive at depth 16.
All 1,482 quadrature nodes are used in each enclosure. The
calculation terminates successfully with 30,882 accepted rectangles.

At $T=0$ the two terms in $J$ are conjugate, so $J$ is real.
For $b\ge24$ its sign is constant for each parity. At the integer
$b=24$ or $25$ of the appropriate parity, \eqref{eq:pair} and
Theorem~\ref{th:sign} give $J<0$, since $\chi_n(1/4)=1$. Continuity on a simply
connected domain supplies the claimed choice of argument.
\end{proof}

\section{The saddle near zero for \texorpdfstring{$0<h\le10^{-3}$}{small scaled heights}}
\label{sec:small-h}
In the notation of Section~\ref{sec:transition} let $b>0$ be real,
$0<h\le 10^{-3}$, $B=bh\ge6$, $w=-1/4-iB$. Thus $b\ge6000$.
For either fixed choice of $c_+,c_-$ in that section put
$J=c_+e^{-i\pi w}I_+^*(w)+c_-e^{i\pi w}I_-^*(w)$.
Write $\zeta_h=\log r_0-i\beta$ and $F_h=F(\zeta_h)$.

\begin{theorem}\label{thm:small-h}
In this range
\[
 \Re\left(
 e^{-i(\pi/4-0.58)}
 \frac{\sqrt B\,J}{c_- e^{i\pi w}e^{w\zeta_h+bF_h}\sqrt{1+2\pi b r_0}}
 \right)>0.15 .
\]
\end{theorem}

We will bound the projection of an integral along a slanted segment,
then the absolute contributions from its two ends. The point requiring
care is that $|bq|$ at the saddle may be arbitrarily small.

\subsection{Bounds for a gamma factor}
For $z=r e^{-i\theta}$, $r>0$, $0.75\le\theta\le 2.8125$, put
\[
 g(z)=\Gamma(1+z)\exp(z-z\log z),\qquad
 f=\log\Gamma(1+z)+z-z\log z-\tfrac12\log(1+2\pi r).
\]
Use the analytic logarithm of $\Gamma$ on the slit plane real on
the positive axis. The following elementary bounds will suffice:
\begin{align}
 &0.50< e^{\Re f}<1.04,
 \qquad e^{\Re f}>0.67\quad(\theta\le2.11),\label{eq:small-g}\\
 &-1.11-0.75(\theta-2.11)_+<\Im f<0.02,
 \qquad |\psi(1+z)-\max(\log r,0)|<5 .\notag
\end{align}

Write $R(z)=\log\Gamma(z)-(z-1/2)\log z+z-\tfrac12\log(2\pi)$
on the slit plane. For $\Re z\ge0$, $z\ne0$, Euler summation gives
\[
 R(z)=\frac12\int_0^\infty\frac{\{t\}(1-\{t\})}{(t+z)^2}\,dt,
 \quad |R(z)|\le\frac{\pi}{16|z|},
 \quad |\psi(1+z)-\log z|
 \le\frac{1}{2|z|}+\frac{1}{4|z|^2}.
\]
Indeed the first bound uses $|t+z|^2\ge t^2+|z|^2$ and the second
follows by differentiation. For $\Re z<0$ in the lower half-plane use
$R(z)=-R(-z)-\log(1-e^{-2\pi i z})$ by reflection.
For $r\ge e^{1.5}$ in the given sector the reflected logarithm and
its derivative are smaller than $0.001/r$ and $0.005/r$ respectively,
since $|\Im z|\ge r\sin(2.8125)$ in the reflected case.
Thus $|R(z)|<0.198/r$. Since
$f=-i\theta/2+R(z)-\tfrac12\log(1+1/(2\pi r))$,
these estimates give \eqref{eq:small-g} there.
For $r\le e^{-7}$ use the Taylor series
$\log\Gamma(1+z)=-\gamma z+\sum_{k\ge2}\zeta(k)(-z)^k/k$
with $\zeta(k)<2$, also differentiated.

The accompanying program \texttt{small\_h.py} checks the intervening
rectangle $-7\le\log r\le1.5$, $0.75\le\theta\le2.8125$
by ball arithmetic. We describe the enclosures to make the check
reproducible. On a subrectangle let $m$ be the center in $\log z$,
$z_0=e^m$, $d$ its half diagonal and $a$ its horizontal half width.
Then $|z-z_0|\le D=|z_0|e^a d$.
For the derivative $\psi'(1+z)$ on the segment from $z_0$ to $z$
an upper bound is
\[
 U=\sum_{k=1}^{10}(|k+z_0|-D)^{-2}
        +(10-|z_0|e^a)^{-1}
\]
when all denominators before squaring are positive, by the
partial fraction expansion. The digamma variation is at most $DU$.
Integrating the derivative of $\log g$ along the image of the
straight segment in $\log z$ gives an error bound for $f$ of
$D(|\psi(1+z_0)-m|+DU+d)+a/2$. Indeed the image has length at
most $D$, and the preceding bounds apply at each of its points.
The program bisects a longer side whenever a bound is inconclusive.
It verifies \eqref{eq:small-g} on 1584 final rectangles.

\subsection{The saddle and a contour}
Write $W_h=W(\zeta_h)=x-iy$ as in Section~\ref{sec:transition}. We have
\[
 y>9,\quad 3\pi/2<x<5.246,\;
 1.569<\beta<2.105,\; |\log r_0+y|<0.001,
 \; 10.15<|W_h|<y+5.25 .
\]
In fact $h(9)\ge 9/(2\cosh9)>10^{-3}$, and
$x=3\pi/2+\arctan(x/(y\tanh y))$ gives the upper bound by
three substitutions starting at $2\pi$. The remaining estimates
follow from $e^{\zeta_h}=-e^{-iW_h}/(1-e^{-iW_h})^2$.
Put $\rho=e^\zeta$, $A=\sqrt{1-4\rho}=1-2q$,
$H=\log q-\log(1-q)-i\pi$. Then
\[
 F'=\rho H/A,\qquad H'=1/A,\qquad
 H(\zeta_h)=-i W_h,\qquad h=r_0 |W_h|/|A(\zeta_h)|.
\]

Put $\delta=0.7$ and
\[
 z=t+i\max(-\delta,\min(t,\delta)),\qquad
 \zeta=\zeta_h+z,\qquad -\infty<t<\infty .
\]
Use this contour for $I_-^*$ by deformation in the strip,
first for $\Re w>0$ and then by continuation at zero. Write
\[
 p(z)=\frac{F(\zeta_h+z)-F_h}{h}-iz,\qquad
 D(\zeta)=\frac{\mathcal{G}_b(\rho)e^{-bF(\zeta)}}{\sqrt{1+2\pi b r_0}}.
\]
The normalized integral before the fixed rotation in
Theorem~\ref{thm:small-h} is, for the $I_-^*$ term,
\[
 \sqrt B\int e^{Bp(z)-z/4}D(\zeta)\,dz
\]
in the finite-part sense. Stirling's identity, keeping one gamma
factor exact, gives
\[
 D=\frac{g(bq)\sqrt{1-q}}{\sqrt{1+2\pi b r_0}}
      e^{R(b(1-q))-R(b)} .
\]
The two remainders together have modulus below $0.00011$,
since $\Re(1-q)\ge1/2$.
For $|t|\le 2.5$ on the contour and on straight segments
in $z$ from zero to these points we have $|\rho|<0.00151$,
$|q|<0.00152$, $|1/A|<1.0031$. Consequently
\begin{equation}\label{eq:small-derivative}
 \left|\frac{F'(\zeta_h+z)}{ih e^z}-1\right|\le 0.104|z|.
\end{equation}
Indeed $|(A(\zeta_h)/A)'|<0.0031$ by differentiation,
and $|H-H(\zeta_h)|\le1.0031|z|$.
The same estimates apply for $\Re z<-2.5$, $|\Im z|\le0.7$.

Throughout the contour $\theta=-\arg q$ belongs to the sector
of \eqref{eq:small-g}. For $t\le\delta$ use
$\theta=\beta-\Im z+\arg(1-q)$ and $|q|<0.00026$.
On the right ray $\arg\rho=-\alpha$, $\alpha=\beta-\delta$,
the formula $q=2\rho/(1+A)$ gives
$\alpha\le\theta\le(\pi+\alpha)/2$.
On $|t|\le\delta$ it follows that
\[
 \begin{array}{c|cc}
 &-\delta\le t\le0&0\le t\le\delta\\ \hline
 |e^{-z/4}D|\ \text{lower bound}&0.495 e^{-|t|/4}&0.665 e^{-|t|/4}\\
 |e^{-z/4}D|\ \text{upper bound}&1.05 e^{|t|/4}&1.05 e^{|t|/4}\\
 |\arg D+0.58-t/4|\ \text{upper bound}&0.61+0.5|t|&0.61+0.25|t|
 \end{array}
\]
Here $|1-q|(1+2\pi b|q|)=|1-q|+2\pi b r_0 e^t$.
The same identity yields $|D|\le1.05$ on the left ray and
$|D|\le1.06e^{t/2}$ on the right ray for $t\ge0$, using
$|1-q|\le1+\sqrt{|\rho|}$.

\subsection{Projection on the central segment}
For $z=(1+i)t$ with $|t|\le\delta$ compare $p$ with
$p_0=i(e^z-1-z)$. Integration of \eqref{eq:small-derivative} gives
\[
 |p-p_0|\le 0.208 t^2\int_0^1 v e^{vt}\,dv
 \le\begin{cases}0.11t^2&t\le0,\\0.18t^2&t\ge0.\end{cases}
\]
Using $\Re p_0=t-e^t\sin t$ and
$\Im p_0=e^t\cos t-1-t$ we obtain
\[
 \begin{array}{c|cc}
 &-\delta\le t\le0&0\le t\le\delta\\ \hline
 -\Re p/t^2 &[0.65,1.11]&[0.82,1.43] \\
 |\Im p|/t^2 &\le0.11+0.34|t|&\le0.18+0.50|t|
 \end{array}
\]
by continuous extension at zero. For example, the two expansions
for $-\Re p_0/t^2$ and $-\Im p_0/t^3$ start with
$1+t/3-t^3/30$ and $1/3+t/6+t^2/30$. For the first the omitted
terms have modulus at most $0.016 |t|^4$, and for the second at most
$0.004 |t|^3$, by the exponential series.

Put $u=\sqrt B|t|$, $v=\min(0.7,u/\sqrt6)$. For the negative
and positive halves respectively set
\[
 \begin{array}{c|cc}
 &t\le0&t\ge0\\ \hline
 (l,L,m)&(0.65,1.11,0.495)&(0.82,1.43,0.665)\\
 P&0.61+0.5v+(0.11+0.34v)u^2&0.61+0.25v+(0.18+0.50v)u^2 .
 \end{array}
\]
With $C=\cos(\min(\pi,P))$, either half contributes at least
\[
 \sqrt2\int_0^\infty
 \left(m e^{-Lu^2-v/4}\max(C,0)
       +1.05e^{-lu^2+v/4}\min(C,0)\right)\,du
\]
to the rotated projection. Indeed $dz=(1+i)dt$ cancels the angle
$\pi/4$, and $|t|\le v$ on the segment. The extended part after
$u=0.7\sqrt B$ has nonpositive integrand.
The sum exceeds $0.65$, as checked in \texttt{small\_h.py}.
On $[0,5]$ use intervals of length $1/512$, taking $C$ at the
right endpoint and the smaller or larger exponential bound according
to sign. The absolute tail after $5$ is below $10^{-6}$ on each
side by integration against $u/5$.

\subsection{Left ray}
For $-2.5\le t\le-0.7$ inequality \eqref{eq:small-derivative}
gives $\Re p'(t-i\delta)\ge0.35e^t$.
For $t\le-2.5$ integrate the same estimate for $F'$ from
$-\infty$, and use $\Re F_h>0$. This yields
\[
 \Re p(t-i\delta)\le-\delta+
 e^t(\sin\delta+0.104(1+\delta+|t|))<-0.6.
\]
Thus $\Re p(t-i\delta)\le-d(|t|)$, where
\[
 d(u)=
 \begin{cases}
 0.318+0.35(e^{-0.7}-e^{-u})&0.7\le u<2.5,\\
 0.6& u\ge2.5 .
 \end{cases}
\]
For $t\le0$ on either horizontal ray the derivative in $\zeta$
satisfies
\[
 |(\log \mathcal{G}_b(e^\zeta))'|
 =\frac{b|\rho|}{|A|}\,
 |\psi(1+bq)-\psi(1+b(1-q))-i\pi|
 \le B e^t(1.85+0.11|t|).
\]
To see this, the two digamma estimates give a bound
$5+\pi+0.01+\log(1/|q|)$ for the absolute value inside the formula,
since $0\le\log b-\max(\log(b|q|),0)\le\log(1/|q|)$.
Use $\log(1/|q|)\le y+|t|+0.002$ and
$|W_h|>\max(10.15,y)$.

Integrate $e^{w\zeta}\mathcal{G}_b(e^\zeta)$ by parts on this left ray.
The initial boundary term vanishes for $\Re w>0$ and the formula
continues to $\Re w>-1$, $w\ne0$, since the derivative of the
kernel is $O(e^t)$ at the left end. Using $|w|\ge B$, the normalized
modulus is bounded by
\[
 1.05\left(
 \frac{e^{0.175-0.318B}}{\sqrt B}
 +\sqrt B\int_{0.7}^\infty
 (1.85+0.11u)e^{-3u/4-Bd(u)}\,du
 \right)<0.42.
\]
The right side before the inequality decreases for $B\ge6$.
The program uses the left sums of step $0.01$ on $[0.7,2.5]$ and
integrates the remaining exponential tail exactly.

\subsection{Right and opposite rays}
For $0.7\le t\le2.5$ we similarly have
$\Re p'(t+i\delta)\le-0.35e^t$, so
\[
 \Re p(t+i\delta)\le-0.40-0.35(e^t-e^{0.7}).
\]
We claim on the same ray for $t\ge2.5$ that
\begin{equation}\label{eq:small-right}
 \Re F(\zeta)/h\le-1.9 e^{(t-2.5)/2}.
\end{equation}
Use
\[
 F(\zeta)=-\int_0^\infty\log\left(1+\frac{\rho}{v(v+1)}\right)dv
          -i\pi q ,
\]
which follows by differentiation and the limit at zero.
Here $\cos\alpha>0.16$, $\sin\alpha>0.76$.
Writing $r=|\rho|$, we have $-\Im q=r\sin\alpha/\Re A$.
Thus $\Re F\le -0.76\pi r/\sqrt{1+4r}<0$.
For $r\le0.02$ improve this by bounding the integral of the
logarithm from below in real part by the integral with
$\rho$ replaced by $0.16r$. That real integral is at least
$0.16r\log(1/r)$, since for $q_0(1-q_0)=0.16r$,
$0<q_0<1/2$, its value is
$-q_0\log q_0-(1-q_0)\log(1-q_0)$ and $0.16r\le q_0\le r$.
For $y>9$, the saddle relation gives
$h/r_0\le (y+5.25)/\sqrt{1-4e^{0.001-y}}\le y+6.3$.
Consequently
\[
 -\Re F/h\ge
 e^t\frac{0.16(y-t)+2.18}{y+6.3}\qquad(r\le0.02).
\]
At $t=2.5$ this is at least $0.16e^{2.5}>1.9$ and its logarithmic
derivative is greater than $1/2$ throughout the interval.
For $r\ge0.02$ the earlier bound gives
\[
 -e^{-t/2}\Re F/h\ge
 \frac{0.76\pi\sqrt{0.02}\exp((y-0.001)/2)}
 {\sqrt{1.08}(y+6.3)}>1.9 e^{-1.25}.
\]
This proves \eqref{eq:small-right}. The normalized contribution
from the right ray in absolute value is at most
\[
 1.06\sqrt B\left(
 \frac{\exp(0.175-0.40B)}{0.35e^{0.7}B-0.25}
 +\frac{\exp(0.625-1.2B)}{0.95B-0.25}
 \right)<0.075,
\]
by the tangent line bounds on the two exponentials in the phase.
The maximum occurs at $B=6$.

For $I_+^*(w)=\overline{I_-^*(\overline w)}$ take the entire
ray $\arg\rho=-\alpha$ in $I_-^*(\overline w)$.
In the normalized expression, including the external exponentials,
the angular factor contributes $e^{-(2\pi-\beta-\alpha)B}$
and the remaining real exponential is no larger than
$\exp(b\Re F-t/4)$. For $t\le0$ use integration by parts as before,
now with $\Re F\le0$ and endpoint $t=0$. For $0\le t\le2.5$
bound $|D|$ by $1.06 e^{t/2}$ and use \eqref{eq:small-right}
thereafter. In total we get an upper bound of
\[
 1.06\sqrt B e^{-2.7B}
 \left(\frac1B+\int_0^\infty(1.85+0.11u)e^{-3u/4}\,du
       +4(e^{0.625}-1)+
       \frac{e^{0.625-1.9B}}{0.95B-0.25}\right)<0.001 .
\]
The bounds give $0.65-0.42-0.075-0.001>0.15$, proving
Theorem~\ref{thm:small-h}.

\section{Reflection and the large-height estimate for \texorpdfstring{$h\ge10$}{h at least 10}}\label{sec:strictfar}

Let $b\ge24$ be real, $h\ge10$, $v=1/4+ibh$ and $w=-v$.
Use the two integrals $I_\pm^*$ of Section~\ref{sec:transition}
with this real $b$, and define
\[
 J=c_+e^{-i\pi w}I_+^*(w)+c_-e^{i\pi w}I_-^*(w)
\]
with either fixed choice of the coefficients $c_\pm$ there.
We prove the following estimate, which in particular allows
continuous variation of $b$.

\begin{theorem}\label{thm:strictfar}
With $F,\zeta_h$ as in Section~\ref{sec:transition},
\[
 \left|
 \frac{J}{c_-e^{i\pi w}}
 \frac{\sqrt{-F''(\zeta_h)}}
 {2\pi\exp\{\zeta_h/4+b(F(\zeta_h)-ih\zeta_h)\}}-1
 \right|<\frac15 .
\]
The square root is principal.
\end{theorem}

\subsection{Reflection and amplitude estimates}
On an upper ray put $\lambda=u^2$, $u=t e^{i\theta}$,
$0<\theta<\pi/4$, $t>0$, and
\[
 Q=\sqrt{u^2+1/4}-1/2,\qquad
 A_b=\frac{b\Gamma(b+bQ)}{\Gamma(b)\Gamma(1+bQ)},\qquad
 K=\frac{e^{2\pi i bQ}}{1-e^{2\pi i bQ}} .
\]
Define, using a fixed ray in each integral,
\[
 I(v)=\operatorname{FP}\!\int_0^{\infty e^{2i\theta}}
                 \lambda^{-v} A_b K\,d\lambda .
\]
Then
\begin{equation}\label{eq:strictreflection}
 \frac{J}{-2\pi i c_-}=I(v)-(c_+/c_-)\overline{I(\bar v)} .
\end{equation}
Indeed rotate the lower integral to $\rho=-\lambda$,
$\log\rho=\log\lambda-i\pi$, as in Section~\ref{sec:transition}.
This rotation for fixed $b,\theta$ uses only positivity of $b$.
There $q=-Q$ and the reflection formula gives
$\mathcal{G}_b(-\lambda)=-2\pi i\lambda A_b K$.
The result follows first by ordinary integration for $\Re v<0$,
then by continuation using the constant term of $\lambda A_b K$
at zero. The two rays in \eqref{eq:strictreflection} can be chosen
independently.

For $|\arg u|<\pi/4$, $\Re Q>0$. Write
\[
 H=(1+Q)\log(1+Q)-Q\log Q
 =1+\frac12\int_0^1\log(u^2+a(1-a))\,da .
\]
The last equality follows by factoring the argument as
$(Q+a)(Q+1-a)$. With $R(z)$ the logarithmic remainder in
Stirling's formula for $\Gamma(z)$ after the leading term, put
\[
 E(u)=\exp\{R(b+bQ)-R(bQ)-R(b)\}.
\]
We have
\begin{equation}\label{eq:strictA}
 A_b=\sqrt{b/(2\pi)}\,u^{-1}e^{bH}E(u),\qquad |E(u)|<1.004 .
\end{equation}
Indeed on $\Re z>0$ the two Binet formulas give
\[
 \Re R(z)>0,\quad |R(z)|\le\frac1{12\Re z},
 \quad |R'(z)|\le\frac1{12(\Re z)^2}.
\]
For positivity use the formula with integrand
$2\arctan(y/z)/(e^{2\pi y}-1)$, whose real part is positive
for $y>0$. For the bounds use the Laplace integral with density
$(1/(e^y-1)-1/y+1/2)/y$, between $0$ and $1/12$ by the partial
fraction expansion of $\coth(y/2)$. In particular
$|E|\le e^{1/(12b)}$. All logarithms of $u,Q,1+Q$ are principal.

Put $m=h/\pi$. The phase for the first term of the geometric series
in $K$ is
\[
 P(u)=H+2\pi iQ-2ih\log u
     =1-i\pi+(1-2ih)\log u+2\pi i u+g(u).
\]
Let $D=u\,d/du$. We first locate the saddle $U$ of $P$ and
record bounds for $S=\Re P(U)$. On $|u|\ge3.1$ in our sector,
\[
 |Dg|<0.28,\qquad |D^2g|<0.31,
\]
and on $|u|\ge2.4$ we have $|D^3g|<0.60$.
Indeed for $j=1,2,3$, $r=|u|$, $a_0=1/(4r^2)$, an upper bound is
\[
 \frac1{12r^2}\sum_{k\ge1}\frac{(2k)^j}{k}a_0^{k-1}
 +\frac{\pi}{4r}
 \left(1+\tfrac14\sum_{k\ge2}(2k-1)^j a_0^{k-1}\right).
\]
Expand the logarithm in $H$ and use
$\int_0^1 (a(1-a))^k da\le 4^{1-k}/6$.
For $\sqrt{u^2+1/4}-u$ expand the square root and use
$|\binom{1/2}{k}|\le1/8$ for $k\ge2$.
The sums are geometric series and their derivatives.

Since $DP=2\pi i(u-m-i/(2\pi))+Dg$, Rouch\'e's theorem gives
a unique root $U$ on the inside of the circle of radius $0.05$
about $m+i/(2\pi)$, and $|U-m-i/(2\pi)|<0.045$.
Writing $U=R_0e^{i\theta_0}$, we obtain
\[
 0<\theta_0<0.066,\qquad
 0.985<R_0/m<1.018,\qquad
 S\ge 1+\log m-0.01 .
\]
For the last inequality note $\Re g(U)\ge0$, since
$|1+a(1-a)/U^2|\ge1$ and
$\Im\sqrt{U^2+1/4}<\Im U$. Put $x=R_0/m$.
The remaining difference from $1+\log m$ is
$\log x-2h\sin\theta_0(x-1)+2h(\theta_0-\sin\theta_0)$.
Use $0.68<2h\sin\theta_0<1.31$ and
$\log x\ge x-1-(x-1)^2$ in this range.
Also
\begin{equation}\label{eq:strictsecond}
 \Re D^2P(U)<0,\qquad
 \Im D^2P(U)>1.94h,\qquad |D^2P(U)|<2.2h ,
\end{equation}
since $D^2P(U)=2ih-1+D^2g(U)-Dg(U)$.

The main term for the right side of
\eqref{eq:strictreflection} is
\[
 M=\frac{2\sqrt U}{\sqrt{-D^2P(U)}}\,e^{bP(U)},\qquad
 |M|>0.75 e^{bS}.
\]
Indeed for $\zeta=2\log u-i\pi$ in the upper $u$ sector,
$F(\zeta)=H+2\pi iQ$ and $P(u)=F(\zeta)-ih\zeta+\pi h$.
Thus $2\log U-i\pi=\zeta_h$ by uniqueness, and
$D^2P(U)=4F''(\zeta_h)$. Consequently $-2\pi i c_-M$ is precisely
the main term of Theorem~\ref{thm:strictfar}.

\subsection{The first harmonic}
Replace $K$ by $e^{2\pi i bQ}$ in $I(v)$ and start with
$\theta=\theta_0$. There is no pole at zero in the kernel after
this replacement and the integral converges there. In the coordinate
$z=\log(u/U)$ deform the real line to
\[
 z=x+i\max(-1/4,\min(x,1/4)),\qquad -\infty<x<\infty.
\]
This deformation is for the first harmonic alone. No kernel poles
are crossed. The connecting arcs vanish by integrability at zero
and exponential decay at infinity, since the angles at infinity
are in $[\theta_0,\theta_0+1/4]$. By \eqref{eq:strictA}, after
extracting $\sqrt{2b/\pi}\sqrt U e^{bP(U)}$ the integral becomes
\[
 \int e^{z/2} E(Ue^z)\exp\{b(P(Ue^z)-P(U))\}\,dz .
\]
Write $B=bh\ge240$. On $|x|\le1/4$ put $z=(1+i)x$.
Here $|Ue^z|\ge2.4$ and $|D^3P(Ue^z)|\le2.7h$, from the bound
for $D^3g$ and $R_0/m<1.018$. Thus
\[
 \left|P(Ue^z)-P(U)-D^2P(U)z^2/2\right|
 \le1.28h|x|^3,\qquad
 \Re(P(Ue^z)-P(U))\le-1.6h x^2 .
\]
We also have $\Re Q>1.7$, since
$\Re\sqrt{u^2+1/4}\ge\Re u$ and $|\arg u|<0.316$.
The Binet bounds give $|E-1|<0.008$ and hence
$|e^{z/2} E-1|\le0.01+0.83|x|$.
Comparing the two exponentials by interpolation along their line
segment, the integrated error on this central part is at most
\[
 \sqrt2\int_{\mathbb R}
 (0.01+0.83|x|+1.28B|x|^3)e^{-1.6Bx^2}\,dx
 \le\frac{0.021}{\sqrt B}+\frac{1.45}{B}.
\]
The full quadratic Gaussian on this line is
$\sqrt{2\pi}/\sqrt{-bD^2P(U)}$, of modulus $>1.68/\sqrt B$.
The branch follows from \eqref{eq:strictsecond}, and the omitted
Gaussian tails have modulus at most $4e^{-0.1B}/B$ by direct
integration against $4|x|$.

On the left horizontal part $\arg u=\theta_0-1/4<0$.
The real part of $P$ is increasing with $x$ there. Indeed each
$|u^2+a(1-a)|$ increases with $|u|$, and $\Im Q$ decreases,
as $\Im(u^2/\sqrt{u^2+1/4})<0$. On the right horizontal part
$\arg u=\theta_0+1/4$, and for $x\ge1/4$
\[
 \Re DP\le1.28-2\pi R_0 e^x\sin(1/4)\le-1 .
\]
Since the exponential is at most $e^{-0.1B}$ at both ends of
the central part, the integrals on the two horizontal parts together
have modulus at most
$1.004(2+e^{1/8}/(b-1/2))e^{-0.1B}$.
Adding the errors proves that the first harmonic differs from
$M$ by less than $0.08|M|$.

\subsection{The other harmonics and the opposite ray}
For the rest of $I(v)$ set $\theta=1/(2h)$ and
$K_2=K-e^{2\pi i bQ}$. For $I(\bar v)$ set $\theta=1/4$ and keep $K$.
We first give a finite-part bound valid for both choices.
On $|\lambda|\le1/(4b)$, the functions $\lambda A_b K_j$,
$K_1=K$, $j=1,2$, are holomorphic with modulus at most $4b^{0.26}$.
Indeed $|bQ|\le0.26$ follows by rationalizing the square root.
Logarithmic convexity gives
$|\Gamma(b+bQ)/\Gamma(b)|\le b^{0.26}$, since the gamma function
is increasing on $[2,\infty)$. Euler's product gives
$|1/\Gamma(1+bQ)|<1.3$, using
$0.26\gamma+0.26^2\zeta(2)/(2(1-0.26))<\log(1.3)$,
where $\gamma$ is Euler's constant. For $z=2\pi i bQ$ use
$|2\sinh(z/2)|\ge0.87|z|$ by the power series and
$|e^{(j-1/2)z}|\le e^{1.5|z|}$.
This gives the claimed bound, using $\lambda/Q=1+Q$.

Set $t_0=(8b)^{-1/2}$. On $|\lambda|\le t_0^2$ the difference
of either function from its value at zero is bounded by
$4b^{0.26}|\lambda|/t_0^2$ by the Taylor coefficient estimates.
Integrating the constant in the finite-part sense, we find that
the initial piece for either choice has modulus at most
\[
 4b^{0.26}(8b)^{1/4}(1/(bh)+4/3)e^b <10^{-6}e^{bS}.
\]
On the rest of either ray, write $X=\sqrt{t^2+1/4}$. Then
\[
 \Re H\le1+\log X,\qquad
 2\pi\Im Q\ge\frac{\pi t^2\sin(2\theta)}{X},\qquad
 |K_j|\le e^{-2\pi j b\Im Q}\left(1+\frac1{2\pi b\Im Q}\right).
\]
These follow from the integral for $H$, from
$2\Im Q\,\Re\sqrt{u^2+1/4}=t^2\sin(2\theta)$, and from the
geometric series.

For $I(\bar v)$, $2\pi\Im Q\ge1.5t^2/X$ and
$1+1/(2\pi b\Im Q)\le4$ for $t\ge t_0$.
By \eqref{eq:strictA} the modulus of the remaining integral divided
by $e^{bS}$ is bounded by
\[
 4.02\sqrt{2b/\pi}\int_{t_0}^\infty t^{-1/2}
 \exp\{b(0.01-h/2+\log(X/m)-1.5t^2/X)\}\,dt <10^{-6}.
\]
Indeed the exponent divided by $b$ is below $-6$ for $t\le1$,
and below $-6-0.3t$ for $t\ge1$ by $X\le1.12t$ and $\log t\le t$.

For $K_2$ on $t_0\le t\le1$ use
$2\pi\Im Q\ge0.998t^2/(mX)$. The modulus of this part divided by
$e^{bS}$ is at most
\[
 1.004\sqrt{2b/\pi}\int_{t_0}^1 t^{-1/2}
 \left(1+\frac{1.13m}{bt^2}\right)
 \left(\frac{e^{1.01}X}{m}e^{-1.996t^2/(mX)}\right)^b\,dt
 <0.0001 .
\]
Indeed the expression in the last parentheses increases with
$X\in[1/2,\sqrt{5/4}]$, since $1.996(X+1/(4X))<m$.
Its logarithmic derivative in $\log m$ is at most $-0.43$, so even
after multiplication by the preceding factor the worst case is
$m=10/\pi$. Then the last parentheses are less than $0.56$.
Integrate the two powers of $t$ using
$2+1.13m(8b)^{3/4}2/(3b)$ as an upper bound for the integral
without that power, and take $b=24$ in the resulting decreasing bound.

\paragraph{Oscillation on $t\ge1$.}
Expand $K_2=\sum_{k\ge2}e^{2\pi i k bQ}$, justified by absolute
convergence for fixed $b,h$. Put $y=kt/m$ and
\[
 \psi_k(t)=2\pi k\Re Q-2h\log t,\qquad
 B_k(t)=\left(\frac{3.08\,y}{k}e^{-0.89y}\right)^b .
\]
By \eqref{eq:strictA}, after extraction of
$\sqrt{2b/\pi}\,e^{bS}$ and a constant of modulus one, each
integrand has the form $a_k(t)e^{ib\psi_k(t)}\,dt$, with
\[
 a_k=t^{-1/2}E(u)
      \exp\{b(H+1-2\pi k\Im Q-S)\}.
\]
For $t\ge1$ we have
\[
 |a_k|\le1.004t^{-1/2}B_k,\qquad
 |a_k'|\le1.004b\,t^{-3/2}(1.1+1.3y)B_k,\qquad
 \psi_k''(t)\ge2h/t^2.
\]
For the first bound use $X\le\sqrt{5/4}\,t$.
For the second use $|DH|\le1$ from the integral for $H$,
$\Re Q\ge0.49t$ and
$|d(\log E)/dt|\le1/(bt^2)$ from the Binet bounds.
Also $Q'=e^{i\theta}(1+e^{-2i\theta}/(4t^2))^{-1/2}$ has modulus
at most one and argument in $[\theta,1.25\theta]$, whence
$2\pi|\Im Q'|\le1.25/m$.
Finally $Q''=e^{2i\theta}/(4(u^2+1/4)^{3/2})$ has positive
real part, proving the phase bound.

On each interval $[r,2r]$, $r=2^j$, $j\ge0$, a primitive of
$e^{ib\psi_k}$ vanishing at the left endpoint is bounded by
$6\sqrt2r/\sqrt{bh}$. Indeed the second derivative of the phase
is at least $d=bh/(2r^2)$. The part where its first derivative
has modulus below $\sqrt d$ has length at most $2/\sqrt d$.
On each remaining interval integration by parts and monotonicity
of the first derivative give a bound $2/\sqrt d$.
For partial integration against $a_k$ bound its right endpoint
value by $r^{-1}\int|a_k|+\int|a_k'|$ on the interval.
Summing the bounds over the intervals, using $r\le t$, and
substituting $y=kt/m$, the total modulus for $t\ge1$, divided
by $e^{bS}$, is at most the following expression, using $1.004\cdot12/\pi<7/\sqrt\pi$.
\[
 \frac7{\sqrt\pi}\sum_{k\ge2} k^{-b-1/2}
 \int_0^\infty y^{-1/2}\{1+2b(1.1+1.3y)\}
               (3.08\, y e^{-0.89y})^b\,dy <0.01 .
\]
The integral without the braces satisfies
\[
 \frac{3.08^b\Gamma(b+1/2)}{(0.89 b)^{b+1/2}}
 \le\frac{3(1.28)^b}{\sqrt b}
\]
by log convexity and Stirling's bound
$\Gamma(b)\le\sqrt{2\pi}b^{b-1/2}e^{-b+1/(12b)}$.
The braces multiply that integral by at most $1+6b$ since the
mean of $y$ is $(b+1/2)/(0.89 b)$. Finally
$\sum_{k\ge2}k^{-b-1/2}\le1.1\,2^{-b-1/2}$ by integral comparison.
The resulting bound decreases for $b\ge24$ and is below $0.01$
at $24$. Together with the first harmonic estimate and
$|M|>0.75 e^{bS}$ this proves Theorem~\ref{thm:strictfar}.

\section{The first harmonic for \texorpdfstring{$3/4\le h\le10$}{intermediate heights}}
\label{sec:strictmiddle}

\begin{theorem}\label{thm:strictmiddle}
For every real $b\ge24$ and $3/4\le h\le10$ the relative error
in Theorem~\ref{thm:strictfar} is less than $0.95$.
\end{theorem}

We give the bounds and the interval verification in detail. All
notation is as in Section~\ref{sec:strictfar}, except that we now
construct the saddle directly from the parametrization of
Section~\ref{sec:transition}. Put $b_0=24$, $\delta=0.3$ and
$W=x-iy$ with $3\pi/2<x<2\pi$, $x\tan x=-y\tanh y$. Then
\[
 h=\frac{x}{2\cos x\sinh y},\quad U=\frac{i}{2\sin(W/2)},\quad
 Q(U)=\frac1{\exp(y+ix)-1},\quad
\]
\[
 P(U)=\log(1+Q(U))+(y+ix)Q(U)-2ih\log U .
\]
Indeed $\rho=-U^2$ and $\zeta_h=2\log U-i\pi$. The formula for
$Q(U)$ follows from $q/(1-q)=e^{-i(W-\pi)}$, $q=-Q(U)$.
As in Section~\ref{sec:strictfar}, $DP(U)=0$ and
\[
 f_2=D^2P(U)=4\left(ih-\frac{1/2+ih}{1+\cos W}\right).
\]
We put $S=\Re P(U)$, $M_0=2\sqrt{|U|/|f_2|}$, so that
$|M|=M_0e^{bS}$.

\subsection{First harmonic error}
Use the same contour in $z=\log(u/U)$ as before with $1/4$
replaced by $\delta$. The interval checks below give
$0<\theta_0=\arg U<\delta$ and $\theta_0+\delta<\pi/4$.
On the central part $z=(1+i)r$, $|r|\le\delta$, take
\[
 A=\Im f_2/h,\quad C\ge\frac{\sqrt2}{3h}
 \max |D^3P(Ue^z)|,\quad c=A-\delta C,\quad
 0<q_*\le\min\Re Q(Ue^z).
\]
The extrema are over that part. To compute derivatives put
$a=u^2+1/4$, $V=u^2(\log(1+Q)-\log Q+2\pi i)/\sqrt a$ and
$L=1+1/(4a)$. Then
\[
 D^2P=LV-u^2/a,\qquad
 D^3P=L D^2P-u^2(V+1)/(2a^2).
\]
The cubic Taylor remainder has modulus at most $hC|r|^3$,
so the exponential is bounded by $e^{-cbhr^2}$ after the saddle
value has been extracted. Moreover
\[
 |e^{z/2}E(Ue^z)-1|\le E_*+0.83|r|,\quad
 E_*=e^{\delta/2}\left(\exp((2+1/q_*)/288)-1\right),
\]
by the Binet bounds. Define
\[
 d_\pm=S-\Re P(U e^{\pm(1+i)\delta}),\qquad
 t_*=|U|e^\delta,\quad
 l=\frac{2\pi t_*^2\sin(\theta_0+\delta)}{\sqrt{t_*^2+1/4}}-1.
\]
The real phase on the left horizontal part increases as before.
On the right horizontal part $\Re DP\le-l$, since $|DH|\le1$,
$DQ=u^2/\sqrt{u^2+1/4}$ has argument between $\arg u$ and
$2\arg u<\pi/2$, and $t^2/\sqrt{t^2+1/4}$ increases with $t$.

Set $B_0=b_0 h$. With $c>0$, $b_0d_\pm>1$ and $b_0 l>1$,
the following upper bound for the relative error of the first
harmonic follows by the Gaussian integration in Section~\ref{sec:strictfar}.
\begin{align*}
 e_1&=\sqrt{\frac{|f_2|}{2\pi h}}\,(e_c+e_g+e_t),\\
 e_c&=\sqrt2\left(E_*\sqrt{\pi/c}
                     +\frac{0.83/c+C/c^2}{\sqrt{B_0}}\right),\\
 e_g&=\frac{\sqrt2\,e^{-A B_0\delta^2}}{A\delta\sqrt{B_0}},\\
 e_t&=1.004\sqrt{B_0}
 \left(2e^{-b_0d_-}+\frac{e^{\delta/2-b_0d_+}}{b_0l-1/2}\right).
\end{align*}
Here $e_c$ bounds the central error, $e_g$ the omitted Gaussian
tails and $e_t$ the two horizontal parts, after multiplication
by $\sqrt{bh}$. Each bound decreases as $b$ increases from $b_0$.

\subsection{The other terms}
For the integral with $K_2$ take
$\theta=0.2/(h+0.6)$, $\sigma=\sin(2\theta)$ and
$g=S-2h\theta$. For $I(\bar v)$ take $\theta=1/4$.
Use the finite part up to $t_0=1/(4\sqrt b)$, where $t=|u|$.
On $|\lambda|\le1/(8b)$ the argument of Section~\ref{sec:strictfar}
gives $|\lambda A_b K_j|\le0.8 b^{0.13}$. Indeed
$|bQ|\le0.127$, $|1/\Gamma(1+bQ)|\le1.10$ and for
$z=2\pi i bQ$ we have $|2\sinh(z/2)|\ge0.97|z|$.
Thus the finite part with $K_2$, divided by $e^{bS}$ in modulus,
is bounded by
\[
 e_f=0.8 b_0^{0.13}(16b_0)^{1/4}
             (1/(b_0 h)+4/3)e^{-b_0g},
\]
where $b_0g>1$ implies monotonicity in $b$. For $I(\bar v)$
replace $g$ by $S+h/2$. The checks give $S>0.38$ and $h>0.72$.
The remaining part of $I(\bar v)$ divided by $e^{bS}$ is bounded by
\[
 7.03\sqrt{2b/\pi}\int_{t_0}^\infty
 t^{-1/2}\exp\{b(1+\log X-S-h/2-1.5t^2/X)\}\,dt,
 \qquad X=\sqrt{t^2+1/4}.
\]
Here $1+X/(1.5bt^2)\le7$ on the ray.
The expression in braces divided by $b$ is below $-0.43$ at zero
and decreases, with derivative at most $-1/2$ for $t\ge1$.
Indeed the derivative is $(t/X)(1/X-1.5(1+1/(4X^2)))$.
The integral including the prefactor is therefore at most
$7.03\sqrt{2b/\pi}\,(2+2/b)e^{-0.43b}$.
Including the initial finite part gives $|I(\bar v)|<0.004e^{bS}$.

For $K_2$ on $t\ge t_0$ set
\[
 G(t)=g-H(t)+2\pi\sigma t^2/X.
\]
Here $H(t)$ is the real value at positive $t$, an upper bound
for $\Re H(u)$ by the integral representation. We must bound
\begin{equation}\label{eq:strictmiddleK}
 1.004\sqrt{2b/\pi}\int_{t_0}^\infty
 t^{-1/2}\left(1+\frac{X}{\pi b\sigma t^2}\right)e^{-bG(t)}\,dt
\end{equation}
to control this remaining part divided by $e^{bS}$. On each
mesh interval $[a,d]\subset[0,10]$, a lower bound is
\[
 G_{a,d}=g-H(d)+\frac{2\pi\sigma a^2}{\sqrt{a^2+1/4}},
\]
since $H(t)$ and $t^2/X$ increase with $t$.
We check $b_0G_{a,d}>1$ throughout.
For $a\ge a_0=0.14$ an upper bound for that part of the integral,
without the prefactor, is
\[
 e^{-b_0 G_{a,d}}
 \left(2(\sqrt d-\sqrt a)+
 \frac{2\sqrt{d^2+1/4}}{3\pi\sigma b_0}(a^{-3/2}-d^{-3/2})\right).
\]
For $t_0\le t\le a_0$ use the maximum of $e^{-b_0G_{a,d}}$
over all mesh intervals in $[0,a_0]$, multiplied by
\[
 2\sqrt{a_0}+
 \frac{2\sqrt{a_0^2+1/4}}{3\pi\sigma b_0}
       ((16b_0)^{3/4}-a_0^{-3/2}).
\]
Indeed $((16b)^{3/4}-a_0^{-3/2})/b$ decreases for $b\ge24$.
For the tail $t\ge10$, $G'(t)>0.1$ because
$H'(t)\le1/t$, $(t^2/X)'\ge1$ there and $\sigma>0.035$.
Also $1+X/(\pi b\sigma t^2)<1.1$ there, so we use the last
interval's exponential bound multiplied by $1.1/(0.1 b_0)$.
Summing and restoring the prefactor with $b=b_0$ gives a bound
$e_r$ for \eqref{eq:strictmiddleK}, since
$\sqrt b\,e^{-b G_{a,d}}$ is decreasing.

\subsection{The finite verification}
The program \texttt{middle.py} uses Arb at 112 bits with
python-flint 0.9.0. It partitions the range
$300/1024\le y\le2200/1024$ into 1900 intervals of length
$1/1024$. At each endpoint it
brackets the unique root $x(y)$ by 42 bisections starting inside
$(3\pi/2,2\pi)$. Monotonicity gives an enclosure of $x$ on the
whole interval. The endpoint checks and strict decrease of $h(y)$
in Section~\ref{sec:transition} ensure coverage of $[3/4,10]$.
For $C$ and $q_*$ it encloses the entire central segment using
60 intervals of length $0.01$. The mesh in $t$ has spacing
$1/200$ up to $1/2$, then successive ratio $1.01$ with the
last interval shortened at $10$, for a total of 402 intervals.
Besides all positivity and angle checks used above, the program
checks on each height interval that
\[
 e_1+\frac{e_f+e_r+0.004}{M_0}<0.95.
\]
The largest upper bound obtained is below $0.911$. This proves
Theorem~\ref{thm:strictmiddle}.

\section{The full integral for \texorpdfstring{$10^{-3}\le h\le3/4$}{the remaining heights}}\label{sec:strip}

We now treat the region in which taking only the first term of the
geometric series would incur a large relative error. We keep the
whole denominator and estimate a real projection.
Use $w=-v=-1/4-iB$, $B=bh$, $b\ge24$. Write
\[
 \ell=U^2=e^{\zeta_h+i\pi},\quad \phi=\arg\ell,\quad R_0=|\ell|,
 \quad F_h=F(\zeta_h),\quad B_0=\max(8,24h).
\]
Here $U$ is as in Section~\ref{sec:strictmiddle}.

\begin{theorem}\label{thm:strip}
If $10^{-3}\le h\le3/4$ and $B\ge8$, then
\[
 \Re\left[
 e^{-i\pi/4}\,
 \frac{\sqrt B\,J}
 {c_- e^{i\pi w}\sqrt{2\pi b}\exp\{\zeta_h/4+bF_h-iB\zeta_h\}}
 \right]>0.049 .
\]
\end{theorem}

\subsection{A slanted contour and its normalization}
Use $\lambda=\ell e^z$, with
\[
 z=x+i\max(-L,\min(x,D)),\qquad
 L=\min(0.67\phi,0.59),\quad D=0.48.
\]
The checks below give $\phi>0.41$, $0<L<\phi$,
$\phi+D<\pi/2$ and $R_0>0.00008$. Deform the first integral
of \eqref{eq:strictreflection} to this contour. For the deformation
near zero one starts with $\Re v<0$ and continues in $v$ afterwards,
as before. Put
\[
 A=\sqrt{1+4\lambda},\quad Q=(A-1)/2,\quad
 f(\lambda)=\log(1+Q)+Q\big(\log(1+Q)-\log Q+2\pi i\big).
\]
Then $f=F(\log\lambda-i\pi)$ and $f(\ell)=F_h$. Primes on $f$
denote differentiation in $\log\lambda$. Thus
\[
 f'=\frac{\lambda}{A}\big(\log(1+Q)-\log Q+2\pi i\big),
 \qquad f''=\frac{1+A^{-2}}2 f'-\frac{\lambda}{A^2}.
\]
Set $p(z)=(f(\ell e^z)-F_h)/h-iz$. By \eqref{eq:strictA} the
contribution of $I(v)$ inside the real part in the theorem is
\begin{equation}\label{eq:proj}
 e^{-i\pi/4}\sqrt B
 \int e^{z/4+Bp(z)}\frac{E(\sqrt\lambda)}{1-e^{2\pi i bQ}}\,dz .
\end{equation}
Indeed the normalizing factor for $I(v)$ before the rotation and
multiplication by $\sqrt B$ is
$\sqrt{b/(2\pi)}\,\ell^{1/4}e^{bF_h-iB\log\ell}$.
The integral at zero is interpreted in the finite-part sense.

\subsection{Projection on the slanted segment}
For each sign $\epsilon=\pm1$ write $x=\epsilon t$ with $0\le t\le d$,
where $d=L$ for the minus sign and $d=D$ for the plus sign.
In both cases the integration in increasing $x$ cancels the rotation
in \eqref{eq:proj} and gives the positive factor $\sqrt2$.
Put $u=t\sqrt B$. The ratio
\[
 p_2(t)=\frac{p(\epsilon(1+i)t)}{t^2}
 =2\int_0^1(1-r)\frac{i f''(\ell e^{\epsilon(1+i)rt})}{h}\,dr
\]
is regular at zero by stationarity. We explain how the program
\texttt{strip.py} obtains enclosures on an initial interval
$0\le t\le (j+1)d/48$. This use of initial intervals allows $B$
to be arbitrarily large.

Partition $[0,d]$ in 48 equal parts of length $\Delta$. Enclose
$i f''/h$ on the $j$th part by a rectangle $C_j$, starting at $j=0$.
With $G_0=H_0=0$ form rectangles by
\[
 G_{j+1}=G_j+C_j,\qquad H_{j+1}=H_j+2G_j+C_j.
\]
In units of $\Delta$ these enclose the integral and twice the
iterated integral of $i f''/h$ up to $j+1$. For $t=(j+r)\Delta$,
$0\le r\le1$, the ratio $p_2$ belongs to
$(H_j+2rG_j+r^2 C_j)/(j+r)^2$. For $j\ge1$ this lies in the
rectangular hull of
\[
 H_j/j^2,\qquad (H_j+G_j)/(j(j+1)),\qquad H_{j+1}/(j+1)^2.
\]
Indeed expand numerator and denominator in the three nonnegative
polynomials $(1-r)^2,2r(1-r),r^2$ and take a weighted average.
For $j=0$ simply use $C_0$. Accumulating these hulls encloses
$p_2$ on the required initial interval.

On that same interval take upper bounds
\[
 e\ \ge\ \frac{(2+1/\Re Q)h}{12 B_0},
 \qquad r_*\ \ge\ e^{-2\pi B_0\Im Q/h}.
\]
The program checks $\Re Q>0$, $r_*<1$ and $\Re p_2<0$.
The Binet bounds give $|\log E|\le e$ for the specified logarithm,
and $e^{-e}\le |E|\le1.004$. For $u$ in
$[j\Delta\sqrt{B_0},(j+1)\Delta\sqrt{B_0}]$ we have
$t\le(j+1)\Delta$. Set
\[
 \alpha=|\Im p_2|u^2+(j+1)\Delta/4+e,\qquad
 Y=\frac{\cos(\min(\pi,\alpha))-r_*}{1-r_*^2}.
\]
The phase of the numerator after the rotation has absolute value
at most $\alpha$. The map $z\mapsto 1/(1-z)$ takes $|z|\le r_*$
to the disk of center $1/(1-r_*^2)$ and radius $r_* /(1-r_*^2)$.
Consequently a lower bound for the projection per unit $du$ is the
lower endpoint of
\[
 \sqrt2\, Y\exp\{\Re p_2\,u^2+\epsilon t/4\}\,[e^{-e},1.004],
 \qquad 0\le t\le(j+1)\Delta,
\]
using interval operations even if $Y$ changes sign. The program
sums this lower bound times the interval length.

The part from $u_0=d\sqrt{B_0}$ to $d\sqrt B$ may be empty.
Take $a_*>0$ with $\Re p_2\le-a_*$ on the full segment and use the
full bounds for $e,r_*$ and $|\Im p_2|$. With $(j+1)\Delta=d$ in
$Y$, deduct at most
\[
 1.004\sqrt2\,e^{d/4}
 \left(\int_{u_0}^{5} e^{-a_*u^2}\max(0,-Y)\,du+
 \frac{e^{-25a_*}}{10a_*(1-r_*)}\right).
\]
Here $u_0<5$ is checked. The integral uses 72 equal subintervals
with interval evaluation. After 5, integrate against $u/5$.

\subsection{Finite part and the left horizontal portion}
Write $c=1/4$ and split at $|\lambda|=c/b$. We check
$B_0 R_0e^{-L}/h>c$. Define
\[
 d_0=0.254,\qquad
 M_b=1.002\,\Gamma(1-d_0)(1+b)^{d_0}e^{\pi d_0}.
\]
The sum of the absolute Taylor coefficients of $\mathcal{G}_b(-\lambda)$
weighted by $(c/b)^j$ is at most $M_b$. To see this, the series
for $bQ$ has absolute sum
$b(1-\sqrt{1-4c/b})/2<d_0$. In
\[
 \mathcal{G}_b(-\lambda)=\Gamma(1-bQ)
     \frac{\Gamma(1+b+bQ)}{\Gamma(1+b)}e^{i\pi bQ}
\]
the first factor has majorant $\Gamma(1-d_0)$ by the series for
$\log\Gamma(1-z)$. For the logarithm of the quotient, the linear
term has majorant $d_0\log(1+b)$ by log-convexity. The higher
terms have total majorant at most $d_0^2/(2b(1-d_0))$ by
$\sum_{k\ge1}(b+k)^{-2}\le1/b$ and the polygamma series.
Its exponential is below $1.002$. This proves the claim.

Each monomial in the finite-part integral contributes a divisor
$j-v$ of modulus at least $B$. Since $\lambda A_bK=-\mathcal{G}_b(-\lambda)/(2\pi i)$,
the normalized initial part is bounded by
\[
 \frac{M_b\,e^{-B(L+\Re F_h/h)}}{\sqrt{2\pi B}(cbR_0)^{1/4}} .
\]
This decreases with $B$ for fixed $h$. Use $B=B_0$, $b=B_0/h$.

On the remainder of the left horizontal portion use $x=-t$, $t\ge L$,
and $\lambda_t=\ell e^{-t-iL}$. Partition $[L,4]$ in 256 equal parts.
For each part $[a,d]$ set
\[
 g=L+\Re(F_h-f(\lambda_a))/h,\quad
 B_1=\max(B_0,ch/|\lambda_a|),\quad B_2=\max(B_1,1/(2g)).
\]
We check $g>0$ and $\Re f'(\lambda_a)>0$. The latter makes
$\Re f(\lambda_t)$ decreasing for $t\ge a$, since every stationary
point on a horizontal line in logarithmic coordinates is a strict
maximum by Section~\ref{sec:transition}. Also $\Im Q$ increases with
radius on these rays because $\lambda/A$ has positive imaginary part.
Where $|\lambda_t|\ge c/b$ we have $B\ge B_1$.
The contribution in modulus is therefore at most
\[
 1.004(d-a)e^{-a/4}
 \frac{\sqrt{B_2}e^{-B_2g}}{1-\exp(-2\pi B_1\Im Q(\lambda_d)/h)} .
\]
This uses the maximum of $\sqrt B e^{-Bg}$ on $B\ge B_1$.
It applies also if the cutoff lies within the part.

For $t\ge4$ let $r$ be an upper bound for $R_0e^{-4}$, put
$B_1=\max(B_0,ch/r)$, and now use
\[
 g=L+(\Re F_h-H(\sqrt r))/h .
\]
The integral representation of $H$ gives $\Re f(\lambda_t)\le
H(\sqrt r)$. We check $B_1g>1$.
As $b\Im Q\ge c\sin(\phi-L)/\sqrt{1+4r}$ prior to the cutoff
in increasing $t$, the bound on this piece is
\[
 \frac{4.016 e^{-1}\sqrt{B_1}\,e^{-B_1g}}
 {1-\exp(-2\pi c\sin(\phi-L)/\sqrt{1+4r})}.
\]

\subsection{Right and opposite rays}
On the right ray take $\lambda_x=\ell e^{x+iD}$, $x\ge D$. Set
$g=\Re(F_h-f(\lambda_D))/h-D$. We check $gB_0>1$ and find
$\sigma>0$ with $\sigma B_0>1$ and $\Re f'(\lambda_x)/h\le-\sigma$.
The program bounds the derivative on consecutive intervals of length
$1/50$ until $|\lambda_x|>1$. Thereafter, with $\gamma=\phi+D$,
\[
 \Re f'\le 1/2-\frac{2\pi\sin(\gamma/2)}{\sqrt5}
\]
by the integral for $H$, since $|\lambda/A|\ge1/\sqrt5$ and
$\gamma/2\le\arg(\lambda/A)\le\gamma<\pi/2$. Integration gives
the upper bound
\[
 \frac{1.004\sqrt{B_0}\exp(D/4-B_0 g)}
 {(B_0\sigma-1/4)(1-\exp(-2\pi B_0\Im Q(\lambda_D)/h))}.
\]
Again the corresponding expression decreases for $B\ge B_0$.

For the opposite term use $I_+^*(w)$ on the original positive ray.
There $|\mathcal{G}_b|\le1$ by log-convexity of $\Gamma$ for $0\le q\le1/2$
and by $|\Gamma(1+bq)|\le\Gamma(1+b/2)$ and
$|e^{-i\pi bq}|\le1$ for $\rho\ge1/4$. The same coefficient bound
on $[0,c/b]$, followed by absolute integration, gives a normalized
contribution at most
\[
 \sqrt{\frac B{2\pi b}}\,R_0^{-1/4}
 e^{-B(\pi+\phi)-b\Re F_h}(b/c)^{1/4}(4+M_b/B)<0.001 .
\]
For example, use $24\le b\le1000 B$, $R_0>0.00008$,
$\phi>0.41$, $\Re F_h>0$ and $M_b<4(1+b)^{0.254}$.
The resulting bound decreases from $B=8$.

\subsection{Verification over the scaled heights}
The program uses 85-bit Arb arithmetic and the parametrization of
Section~\ref{sec:strictmiddle}. The initial mesh covers
$137/64\le y\le594/64$ in steps of $1/64$. The endpoint checks
and monotonicity give coverage of the stated $h$ interval. Each
endpoint root $x(y)$ is bracketed by 37 bisections from $[5,6]$,
and both endpoint brackets are used for each interval.
The program bisects in $y$ if any required inequality is inconclusive
or if the sum of the two central lower bounds after deducting the
initial, left and right bounds does not exceed $0.05$. It stops
with failure at depth eight if needed. It succeeds on 1,425 final
intervals, with maximum depth five and smallest certified lower
bound greater than $0.05002$. Deducting the opposite term proves
Theorem~\ref{thm:strip}.

\section{Matching the arguments and completing the proof}\label{sec:match}

Fix one of the two parity choices. By Lemma~\ref{lem:strict-low}
and Theorems~\ref{thm:small-h}, \ref{thm:strip},
\ref{thm:strictmiddle} and~\ref{thm:strictfar}, the continuous
function $J$ is nonzero on the entire quadrant $b\ge24$, $B\ge0$.
The next step determines the integer ambiguity of its argument
on this quadrant. We write $F_h=F(\zeta_h)$, $W_h=W(\zeta_h)$,
$q_h=q(e^{\zeta_h})$, $H_h=\log q_h-\log(1-q_h)-i\pi$ and
$\zeta_h=\log r_0-i\beta$.

\subsection{Anchoring the argument at fixed height}
Keep $B=bh$, $w=-1/4-iB$ and $L=\log b$. We normalize the
continuous argument of $J$ to be $\pi$ at $B=0$, for real $b\ge24$
and either parity. Joint continuity of the lift follows from
nonvanishing on a simply connected set.

To fix the branch at $B=8$, let $b\to\infty$. Uniformly for
$0\le B\le8$, we have
\[
 (bL)^w J=\Gamma(w) f(-w)+o(1),\qquad
 f(v)=c_-e^{-i\pi v}+c_+e^{i\pi v}.
\]
Indeed set $r=bL\rho$ in $I_-^*$. On the positive axis $|\mathcal{G}_b|\le1$.
On $(0,1/4)$ use log-convexity of $\Gamma$, and for $\rho\ge1/4$
use $|\Gamma(1+bq)|\le\Gamma(1+b/2)$ and the nonpositive real part of
$-i\pi bq$. For every fixed $r>0$ we have
$x=bq=r/L+O_r(1/(bL^2))$, so
$\mathcal{G}_b(r/(bL))\to e^{-r}$ by the gamma ratio estimate. On $0<r\le1$
the derivative in $r$ is bounded independently of large $b$, since
$dx/dr=1/(L(1-2q))$ and
$\psi(1+x)-\psi(1+b-x)-i\pi=O(L)$.
Subtracting 1 on $(0,1)$ leaves integrands dominated by a constant
times $r^{-1/4}$ there and $r^{-5/4}$ thereafter. Dominated convergence
therefore gives $(bL)^w I_-^*(w)=\Gamma(w)+o(1)$ uniformly. The
same proof gives the other sign.

The limiting function does not vanish on this compact interval.
Consequently the lift is, up to $o(1)$, the imaginary part of
\[
 -w\log(bL)+\log\Gamma(1+w)-\log w+
 \log c_-+i\pi w+\log(1+(c_+/c_-)e^{-2i\pi w}).
\]
Here $\arg w$ starts at $-\pi$, the analytic logarithm of $\Gamma$
is real on the positive axis, and the last logarithm is principal.
At zero the last three terms sum to a real number for either parity.

Now take $B=8$, $z=-8i$. As $b\to\infty$, the saddle equations
give
\[
 \zeta_h=\log z-\log(bL)+o(1),\qquad b F_h=-z+o(1).
\]
Indeed $y\to\infty$, $|W_h|\sim y$, $r_0\sim e^{-y}$ and
$\beta\to\pi/2$, so $8/b\sim y e^{-y}$ and $y\sim L$.
Also $F_h=\log(1-q_h)+q_h H_h$ with
$F'(\zeta_h)=q_h(1-q_h)H_h/(1-2q_h)=ih$ and $bq_h=O(1/L)$.

At this height the error in
\[
 \log\Gamma(1+w)-\log w
 =(w-1/2)\log z-z+\tfrac12\log(2\pi)+E
\]
has modulus below $0.2$. In fact use Stirling at $z+3/4$, where
$|R(z+3/4)|\le\pi/(16|z+3/4|)$. The remaining error is
$(z+1/4)\log(1+3/(4z))-3/4-\log(1-1/(4z))$, of modulus
below $0.11$ by the logarithm series. The final logarithm in
the lifted expression above has modulus below $2e^{-16\pi}$.
Thus the lifted argument at $B=8$ differs from
\[
 \arg c_-+\Im(i\pi w+w\zeta_h+bF_h)+\pi/4-0.58
\]
by less than $1$ for large $b$. By Theorem~\ref{thm:small-h}
the difference belongs to $(-\pi/2,\pi/2)+2\pi\mathbb Z$
throughout the connected region $B\ge8$, $B/b\le10^{-3}$.
It must therefore stay in $(-\pi/2,\pi/2)$ throughout that region.

\subsection{Joining the phases}

Let $\Theta(b,B)$ be the continuous argument just fixed. The regions
used below are connected in the $(b,B)$ plane. In particular every
point in the region of Theorem~\ref{thm:strip} can be joined to
$h=10^{-3}$ there by first increasing $b$ at fixed $h$ to at least
$8000$ and then decreasing $h$ at fixed $b$. Define
\[
 A_0=\arg c_-+\Im\{i\pi w+bF_h-iB\zeta_h+\zeta_h/4\}+\pi/4 .
\]
Theorem~\ref{thm:strip} gives
$\Theta-A_0\in(-\pi/2,\pi/2)+2\pi\mathbb Z$. At $h=10^{-3}$
the earlier center from Theorem~\ref{thm:small-h} minus $A_0$ is
$\beta/2-0.58$, which has modulus less than $1$. The previous
subsection places $\Theta$ within $\pi/2$ of that earlier center.
Only the interval with integer zero is possible for $\Theta-A_0$.
By continuity it remains so throughout the region of
Theorem~\ref{thm:strip}.

For $h\ge3/4$ set
\[
 A_1=\arg c_-+\Im\{i\pi w+bF_h-iB\zeta_h+\zeta_h/4
                     -\tfrac12\log(-F''(\zeta_h))\}.
\]
We use $\arg c_-=\pi/2$ for even dimension and $0$ for odd dimension.
Here $\Re(-F'')>0$, so $A_1$ is continuous and $|A_1-A_0|<\pi/2$.
By Theorems~\ref{thm:strictmiddle} and~\ref{thm:strictfar},
$\Theta-A_1$ lies within $\pi/2$ of a multiple of $2\pi$.
At $h=3/4$ the preceding paragraph forces this multiple to be
zero. It is zero on the entire connected region $h\ge3/4$.
In particular
\begin{equation}\label{eq:upper-lift}
 |\Theta-A_1|\le\arcsin(1/5)\qquad(h\ge10).
\end{equation}
This argument uses connectedness in both variables. A fixed integer
$b$ need not pass through the small-$h$ estimate on its way from
$B=8$ to $h=3/4$.

\subsection{The upper endpoint at fixed dimension}
Now fix an integer $b=n-1\ge24$ with its own parity choice, and
let $B\to\infty$. Write $W_0=b-2iB$. Section~\ref{sec:strictfar}
gives
\[
 U=\frac{iW_0}{2\pi b}+O(1/h),\qquad
 D^2P(U)=2ih+O(1).
\]
Indeed $Dg(U)=O(1/h)$ by the convergent series there. Substituting
in $P$ and using $\log(iW_0)=\log W_0+i\pi/2$ yields
\[
 bP(U)=b-i\pi b+
 W_0\left(\log\frac{W_0}{2\pi b}+\frac{i\pi}2-1\right)+o(1).
\]
The relative change in $U$ in this substitution is $O(h^{-2})$,
and $b$ is fixed. Since $bF_h-iB\zeta_h=bP(U)-\pi B$ and
$\Im(\zeta_h/4-\tfrac12\log(-F''(\zeta_h)))\to0$, we obtain
\[
 A_1=\arg c_- -\frac\pi4-\frac{\pi b}2+\mathcal T+o(1),
 \qquad
 \mathcal T=\Im\left[W_0\left(\log\frac{W_0}{2\pi b}-1\right)\right].
\]

For $s=1/2+2iB$, define the reference function by using $C_n F_n$ in place of $Z_n$ in \eqref{eq:pair}. This gives
\[
 J_{\mathrm{ref}}=\pi b^{-2w}\chi_n(-w)C_n F_n(s),
 \qquad J/J_{\mathrm{ref}}=G_n(s).
\]
Put $\iota=1$ for even $n$, $\iota=0$ for odd $n$, and
$D_0=n-s=W_0+1/2$. Use the functional equation in
Section~\ref{sec:momentcriterion}. Take the logarithm of
$Q(1-D_0)$ to be zero for odd $n$ and
$i\pi+\log(1-2^{1-D_0})$ for even $n$. Use the Euler product
logarithm of $\zeta(D_0)$. The sum of these two arguments differs
from $\iota\pi$ by less than $0.001$, uniformly in $B$, since
$|2^{1-D_0}|\le2^{-23.5}$ and
$|\zeta(D_0)-1|\le 2^{-24.5}+2^{-23.5}/23.5$.
For the cosine use
\[
 \log\cos(\pi D_0/2)=i\pi D_0/2-\log2+\log(1+e^{-i\pi D_0}),
\]
with the final logarithm principal. It starts with imaginary part
$d\pi$ for the whole expression. The factor $\cot(\pi(1/4+iB))$
in odd dimension starts at 1, stays in the right half-plane and
tends to $-i$. Take the logarithm of $\Gamma$ real on the positive
axis and analytic in the right half-plane. These choices give a
continuous argument $\Theta_{\mathrm{ref}}$ starting at
$(d+\iota)\pi$. Stirling's formula for $\Gamma(W_0+1/2)$ gives
\[
 \Theta_{\mathrm{ref}}=\mathcal T+\frac{\pi b}2+\frac\pi4+
 \iota\pi-\frac\pi2(1-\iota)+\epsilon(B)+o(1),
 \qquad |\epsilon(B)|<0.001 .
\]
The term involving $\log b$ in $\mathcal T$ includes the argument
of $b^{-2w}$. In particular this computation does not take the
Euler product error to tend to zero at fixed $b$.

Since $b+\iota=2d$ and $\arg c_-=\pi\iota/2$, equation
\eqref{eq:upper-lift} implies that
\[
 |(\Theta-\Theta_{\mathrm{ref}})+2d\pi|<1/4
\]
at all sufficiently large heights. By Theorem~\ref{thm:left},
$G_n$ tends to 1 up the line and the large closing arcs in
Section~\ref{sec:momentcriterion} map into the right half-plane.
Thus the lift of $G_n$ at the far real endpoint of each such upper
half-contour is exactly $-2d\pi$. It started at $(1-d-\iota)\pi$.
The reflected lower half gives the same change by symmetry, hence
\[
 w_n(1/2)=-2d-(1-d-\iota)=-\lceil n/2\rceil .
\]
The boundary is zero-free by the estimates above, conjugation and
the nonvanishing of the elementary multipliers in $J$.
This proves both assertions of \eqref{eq:target} for $n\ge25$.

\subsection{Conclusion in all dimensions}
\begin{proof}[Proof of Theorem~\ref{con:strict}]
For $n=2,3$ use Theorem~\ref{th:small}. For $4\le n\le24$ the
certificates in Section~\ref{sec:comp} give \eqref{eq:target}.
For $n\ge25$ we have just proved the same two assertions by a
continuous choice of argument. In every case, the boundary is
zero-free and Theorem~\ref{thm:momentcriterion} yields
\[
 0\le L_n(1/2)\le w_n(1/2)+\lceil n/2\rceil=0 .
\]
Thus every nonreal zero lies strictly to the right of the line.
\end{proof}

\subsection{The exact count in large left half-disks}
For each fixed $n\ge2$ and every sufficiently large $N$, let $R_N$
and $K_N$ denote the real zeros and poles inside $\Gamma_N$, counted
with multiplicity. Then
\[
 R_N=N+1+K_N-\lceil n/2\rceil .
\]
Indeed \eqref{eq:divisor-count}
gives this identity on substituting $L_n(1/2)=0$ and
$w_n(1/2)=-\lceil n/2\rceil$. It counts only genuine poles. In
odd dimensions, the residue test of Section~\ref{sec:momentcriterion}
accounts for any cancellation. In even dimension $K_N=0$.
This formula gives a total count without locating every real zero
individually.

\addtocontents{toc}{\protect\par\protect\addvspace{15pt}\protect\noindent{\protect\color{accent}\protect\sffamily\protect\bfseries\protect\normalsize Further zeros and applications}\protect\par\protect\nobreak}
\section{Nonreal zeros in the half-plane of absolute convergence}\label{sec:right}
The use of twists and vertical translates to study zeros in the half-plane of absolute convergence has classical precedents \cite{DH,SW}. Here the support consists of the integers $k(k+n-1)$, whose successive gaps tend to infinity. These coefficients are not periodic. We construct a twist by using the two linear factors of each eigenvalue.
\begin{proposition}
For every $n\ge2$ and $\varepsilon>0$ there are infinitely many nonreal zeros in $n<\Re s<n+\varepsilon$.
\end{proposition}
\begin{proof}
Put $b=n-1$ and fix $\sigma_1=n+\varepsilon$ and choose $K$ so large that the sum of the first $K$ terms at $\sigma_1$ exceeds the remaining tail. Put $M=K+n$. By Dirichlet's theorem on primes in progressions choose a prime $p>M$ with $p\equiv1\bmod 8M!$. For the quadratic character $\chi$ modulo $p$, put $f(m)=\chi(m/p^{v_p(m)})$, where $v_p$ denotes the exponent of $p$. This completely multiplicative sign function equals $1$ on $1,\ldots,M$ by quadratic reciprocity and the supplement for $2$. The twisted Dirichlet series
\[
 Z_{n,f}(s)=\sum_{k\ge1}d_{n,k}f(k)f(k+b)\la_k^{-s/2}
\]
is therefore positive at $\sigma_1$.

The mean of $f$ is zero. Indeed the terms with any fixed $p$-adic exponent have mean zero by summing $\chi$ on the units, and exponents at least $r$ have density $p^{-r}$. Consequently the residue classes $k\equiv0,-b\bmod p$ have zero contribution to the mean of $f(k)f(k+b)$, since one factor there is constant and the other averages to zero. More explicitly, on $k=pj$ the product is $\chi(b) f(j)$ and on $k+b=pj$ it is $\chi(-b) f(j)$. The remaining classes give
\[
 \lim_{X\to\infty}\frac1X\sum_{k\le X}f(k)f(k+b)
 =\frac1p\sum_{x\bmod p}\chi(x(x+b))=-\frac1p.
\]
For the last step count solutions to $y^2=x(x+b)$ over $\mathbb F_p$. The equation $(2x+b-2y)(2x+b+2y)=b^2$ gives exactly $p-1$ solutions because $p\nmid 2b$.

For $0<h\le1$ the untwisted summand at $n+h$ equals $C_n k^{-1-h}+O_n(k^{-2-h})$. If $S(x)$ denotes the partial sum of the signs, then
\[
 h\sum_{k\ge1}f(k)f(k+b)k^{-1-h}
 =h(1+h)\int_1^\infty S(x)x^{-2-h}\diff x\longrightarrow -1/p .
\]
Indeed $S(x)=-x/p+o(x)$, and the error estimate follows by splitting the integral at a fixed large $x$. Thus $Z_{n,f}$ is negative near $n$ on the right and has a real zero between $n$ and $\sigma_1$.

The logarithms of any finite set of distinct primes are rationally independent by unique factorization. The continuous form of Kronecker's approximation theorem gives a sequence $t_j\to\infty$ for which $q^{-it_j/2}\to f(q)$ simultaneously for every prime $q$, by taking successively longer lists. The times may be chosen arbitrarily large because every forward tail of the flow is also dense. Absolute convergence gives $Z_n(s+it_j)\to Z_{n,f}(s)$ uniformly on compact subsets of $\Re s>n$. Since $Z_{n,f}(\sigma_1)>0$, the twisted function is not identically zero. Choose a small closed disk around the twisted zero inside the strip with no boundary zero. Rouch\'e's theorem supplies actual zeros at unbounded heights.
\end{proof}

\clearpage
\section{Locating and counting zeros}\label{sec:examples}
We first enclose individual real and nonreal zeros. We then combine
the disk enclosures with a separate contour count to locate every
zero of $Z_2$ and $Z_3$ between two prescribed heights.

\subsection{Real brackets}
Each decimal $c$ in Table~\ref{tab:real} represents a bracket $[c-5\cdot10^{-9},c+5\cdot10^{-9}]$. All brackets are disjoint from integer poles. In \eqref{eq:hz} take $K=12$ and $0\le j<64$. With $J=64$, $p=\Re s+2J-n+1$ and $\eta=(a/X)^2(1+|s|/(2J))$, the unscaled tail bound from Section~\ref{sec:finite} is
\begin{equation}\label{eq:tail}
 \mathcal E(s)=C_n\frac{|(s/2)_J|a^{2J}}{J!}
 X^{-p}\frac{1+X/(p-1)}{1-\eta}.
\end{equation}
Here $\eta$ can be replaced by the larger $2(a/X)^2$. With $80$ decimal digits of working precision, \texttt{checkreal.py} verifies opposite endpoint signs for the truncated sum in every bracket, magnitude greater than $2\cdot10^{-11}$ at every endpoint, and tail less than $10^{-92}$. Continuity proves existence. The brackets alone give no uniqueness assertion.

\begin{table}[htbp]\centering\small
\renewcommand{\arraystretch}{1.23}
\begin{tabular}{@{}rll@{}}
\hline
$n$ & Positive centers & Negative centers apart from exact even integers\\ \hline
2 & None & $-2.67210604,\ -4.92494352,\ -6.98924703,\ -8.99902194$\\
3 & $1.54443600$ & $-1.45974854,\ -4.16173918,\ -6.61281020,\ -8.85860815$\\
4 & $3.00982787$ & $-2.87637330,\ -5.59396666,\ -8.14879919$\\
5 & $1.45615804,\ 4.35186702$ & $-1.44429352,\ -4.27294282,\ -9.61251619$\\
6 & $2.84988271,\ 5.59062428$ & $-2.85255992,\ -5.65830651,\ -8.39192122$\\ \hline
\end{tabular}
\caption{Selected real zeros of the unshifted sphere zeta functions. In particular, the exact intervals for $S^2$ do not extend unchanged to $S^4$.}\label{tab:real}
\end{table}

\subsection{Nonreal disks}
Let $P_*(s)$ denote the truncated sum in \eqref{eq:hz} with $K=24$, $J=40$. For each complex center $c$ in Table~\ref{tab:nonreal}, take $r=10^{-11}$ and the enclosing square $Q=\{s:\ |\Re(s-c)|,|\Im(s-c)|\le r\}$. The script \texttt{checkexamples.py} uses $55$ decimal digits of working precision and interval differentiation of the finite sum. It verifies $P_*'(c)\ne0$, $\sup_Q\mathcal E<2\cdot10^{-66}$ and
\[
 \frac{|P_*(c)|+r\sup_Q|P_*'(s)-P_*'(c)|+\sup_Q\mathcal E(s)}
 {r|P_*'(c)|}<0.08 .
\]
Integrating the derivative along the radius shows that on the circle $|s-c|=r$ the difference between $Z_n(s)$ and $P_*'(c)(s-c)$ has smaller modulus than the linear function. Rouch\'e's theorem gives exactly one simple zero inside. Each disk has a reflected partner in the lower half-plane.

\begin{table}[htbp]\centering\small
\renewcommand{\arraystretch}{1.15}
\begin{tabular}{@{}rrr@{\qquad\qquad}rrr@{}}
\hline
$n$&$\Re c$&$\Im c$&$n$&$\Re c$&$\Im c$\\ \hline
2&1.753977730351&17.653164262659&3&2.645932246279&19.742983004775\\
2&2.009293811335&30.214297829358&3&3.007798313916&33.513603797985\\
2&0.813811538233&71.439204230383&4&3.344368520998&21.157104675933\\
2&0.686410638874&180.977250623561&4&2.968182348904&30.115452656136\\
2&0.736165845029&271.961990253766&5&3.918372172183&22.186145021612\\
2&0.725452684583&1622.509433138825&5&3.631641550006&31.569738772102\\ \hline
\end{tabular}
\caption{Centers of certified disks of radius $10^{-11}$. This selection includes zeros on both sides of the abscissa of convergence.}\label{tab:nonreal}
\end{table}

\clearpage
\subsection{Zeros of \texorpdfstring{$Z_2$ and $Z_3$}{Z2 and Z3} between heights 1 and 200}\label{sec:plot}
\begin{figure}[!htbp]
\centering
\definecolor{boundary}{HTML}{AA4524}
\begin{tikzpicture}[x=47pt,y=1.57pt,every node/.style={font=\footnotesize,text=ink},
    gridline/.style={line width=.3pt,color=muted!23}]
\begin{scope}[xshift=0pt]
  \node[anchor=west,inner sep=0pt,font=\normalsize] at (0,211)
    {$\boldsymbol{S^{2}}$};
  \node[anchor=east,inner sep=0pt,font=\small\sffamily,text=muted] at (4,211)
    {69 zeros};
  \fill[boundary!6] (0,1) rectangle (.5,200);
  \foreach \yy in {1,25,50,75,100,125,150,175,200}{
    \draw[gridline] (0,\yy)--(4,\yy);
    \node[anchor=east,inner sep=3pt] at (0,\yy) {$\yy$};
  }
  \foreach \xx in {0,1,2,3,4}{
    \draw[gridline] (\xx,1)--(\xx,200);
    \node[anchor=north,inner sep=3pt] at (\xx,1) {$\xx$};
  }
  \draw[muted,thin] (0,200)--(0,1)--(4,1);
  \draw[boundary,line width=.72pt,dash pattern=on 3pt off 2pt] (.5,1)--(.5,200);
  \node[anchor=north,inner sep=3pt,text=boundary] at (.5,1) {$1/2$};
  \draw[muted,line width=.8pt,densely dotted] (2,1)--(2,200);
  \node[font=\small,rotate=90,anchor=south] at (-.41,100.5) {$\Im s$};
  \node[font=\small,anchor=north] at (2,-7) {$\Re s$};
  \foreach \xx/\yy in {
   1.7539777/17.6531643, 1.3714587/25.4568968, 2.0092938/30.2142978, 0.9322066/35.5973970,
   2.3027278/39.6488561, 1.1840721/43.7911015, 1.4036891/47.4520975, 2.3203017/51.7804510,
   0.9250016/54.1349123, 1.5867607/58.4153887, 1.7633934/61.9097300, 1.3941184/64.2224178,
   1.7760662/67.5151189, 0.8138115/71.4392042, 2.3076721/73.6886151, 1.4941640/76.4554506,
   1.5050377/80.0544376, 1.0477810/82.2949301, 2.2070659/85.4678458, 1.6799767/88.1058320,
   1.0035326/90.4210925, 1.3277188/93.8013471, 2.3114306/96.0349456, 0.9804922/99.2051020,
   1.7747929/100.6341423, 1.4334410/104.0221246, 1.4295926/107.1151083, 1.9669868/108.7765635,
   1.3336171/110.9218174, 1.6280984/114.0058201, 1.0644112/117.2232818, 1.7584330/118.1345653,
   1.9858206/121.6495511, 1.5814026/123.0026773, 0.9216723/126.3567493, 1.4469951/128.4759749,
   2.1095227/130.5462080, 1.8345028/133.2064776, 0.9374905/135.2035010, 1.6329825/137.5683422,
   1.3469471/139.9700884, 2.0867386/142.6590419, 1.6558221/144.6223053, 1.0534988/145.8240043,
   1.4739128/149.3593997, 1.8593807/151.3294482, 1.0656376/153.5321513, 2.0754594/155.4957164,
   1.3390092/157.3750475, 1.7501431/159.9827083, 0.7668355/162.5620921, 1.7918205/164.3477319,
   2.1861369/166.1203624, 1.2724292/168.4766165, 1.5557282/171.0188263, 1.1880323/172.7104894,
   1.4645252/174.8084151, 2.0685385/177.4524807, 1.9116181/178.8965762, 0.6864106/180.9772506,
   1.7650299/183.3523083, 1.1968037/185.4969595, 2.3215648/187.6363825, 1.1961684/189.6256890,
   1.2855758/191.3659859, 1.8379053/193.1662308, 1.3710193/195.8152024, 1.1532005/198.2602439,
   2.0616374/199.6768924}{
    \ifdim\xx pt>2pt\relax
      \filldraw[fill=ink,draw=white,line width=.32pt] (\xx,\yy)
        ++(0,2.52pt)--++(2.52pt,-2.52pt)--++(-2.52pt,-2.52pt)--++(-2.52pt,2.52pt)--cycle;
    \else
      \filldraw[fill=accent,draw=white,line width=.28pt] (\xx,\yy) circle[radius=1.63pt];
    \fi
  }
  \draw[boundary,line width=.82pt] (0.6864106,180.9772506) circle[radius=3.25pt];
\end{scope}
\begin{scope}[xshift=230pt]
  \node[anchor=west,inner sep=0pt,font=\normalsize] at (0,211)
    {$\boldsymbol{S^{3}}$};
  \node[anchor=east,inner sep=0pt,font=\small\sffamily,text=muted] at (4,211)
    {63 zeros};
  \fill[boundary!6] (0,1) rectangle (.5,200);
  \foreach \yy in {1,25,50,75,100,125,150,175,200}{
    \draw[gridline] (0,\yy)--(4,\yy);
    \node[anchor=east,inner sep=3pt] at (0,\yy) {$\yy$};
  }
  \foreach \xx in {0,1,2,3,4}{
    \draw[gridline] (\xx,1)--(\xx,200);
    \node[anchor=north,inner sep=3pt] at (\xx,1) {$\xx$};
  }
  \draw[muted,thin] (0,200)--(0,1)--(4,1);
  \draw[boundary,line width=.72pt,dash pattern=on 3pt off 2pt] (.5,1)--(.5,200);
  \node[anchor=north,inner sep=3pt,text=boundary] at (.5,1) {$1/2$};
  \draw[muted,line width=.8pt,densely dotted] (3,1)--(3,200);
  \node[font=\small,rotate=90,anchor=south] at (-.41,100.5) {$\Im s$};
  \node[font=\small,anchor=north] at (2,-7) {$\Re s$};
  \foreach \xx/\yy in {
   2.6459322/19.7429830, 2.2160599/28.1843631, 3.0077983/33.5136038, 1.8122324/38.9655806,
   3.2160411/43.8722696, 2.0982061/47.7475657, 2.4810782/51.8917351, 2.3895959/56.9848533,
   2.8373993/58.6501135, 2.2986253/63.5606012, 2.1878114/67.1440299, 2.9315960/69.9473055,
   2.8041285/73.7625318, 1.7999180/76.3443739, 2.5985480/80.5791204, 3.0722462/83.0280537,
   1.9298282/85.9068951, 2.7562261/88.9642335, 2.1708129/92.7049569, 2.5119551/94.9958665,
   3.0320641/97.6577910, 2.3217178/100.5331380, 1.6948439/103.9713982, 3.1770550/106.1153379,
   2.6382182/109.4666771, 2.4968011/111.6263864, 2.2153060/114.0816005, 2.3895993/117.2160989,
   2.9981788/120.6142348, 2.1332203/121.8345141, 2.7508449/124.4531539, 2.1563175/127.8635125,
   2.6953376/130.1595724, 1.9741069/132.4239168, 3.3457118/135.2390099, 2.5247105/137.3508101,
   1.7516730/139.9326424, 2.6361046/142.5306654, 2.6059917/145.3049721, 2.8949390/147.2030102,
   1.9896896/149.7645783, 2.7210311/151.6036045, 2.5883090/154.7553349, 1.9520211/157.0176742,
   2.5970210/159.9268621, 3.1178509/160.5278449, 2.2149664/163.8717324, 2.6652032/166.6138078,
   1.8485674/168.0564017, 2.9744563/170.9484869, 2.6030070/173.3901681, 2.6013679/175.0742554,
   2.2579852/177.2984031, 2.2699809/179.5251198, 2.5849066/182.6606821, 2.9075916/184.6249857,
   2.1158249/185.8624127, 2.7060875/188.5071126, 2.5846375/191.1513432, 2.2841213/192.7473916,
   1.7467901/195.6659594, 3.2289015/197.2695647, 2.8955383/199.6463636}{
    \ifdim\xx pt>3pt\relax
      \filldraw[fill=ink,draw=white,line width=.32pt] (\xx,\yy)
        ++(0,2.52pt)--++(2.52pt,-2.52pt)--++(-2.52pt,-2.52pt)--++(-2.52pt,2.52pt)--cycle;
    \else
      \filldraw[fill=accent,draw=white,line width=.28pt] (\xx,\yy) circle[radius=1.63pt];
    \fi
  }
  \draw[boundary,line width=.82pt] (1.6948439,103.9713982) circle[radius=3.25pt];
\end{scope}
\end{tikzpicture}
\caption{Zeros of $Z_2$ and $Z_3$ for $1\le\Im s\le200$. The dashed line marks
$\Re s=1/2$. Circles lie to the left of the dotted line $\Re s=n$,
the abscissa of absolute convergence, and diamonds lie to its right.
The ring marks the leftmost zero in each panel.}\label{fig:zeros}
\end{figure}
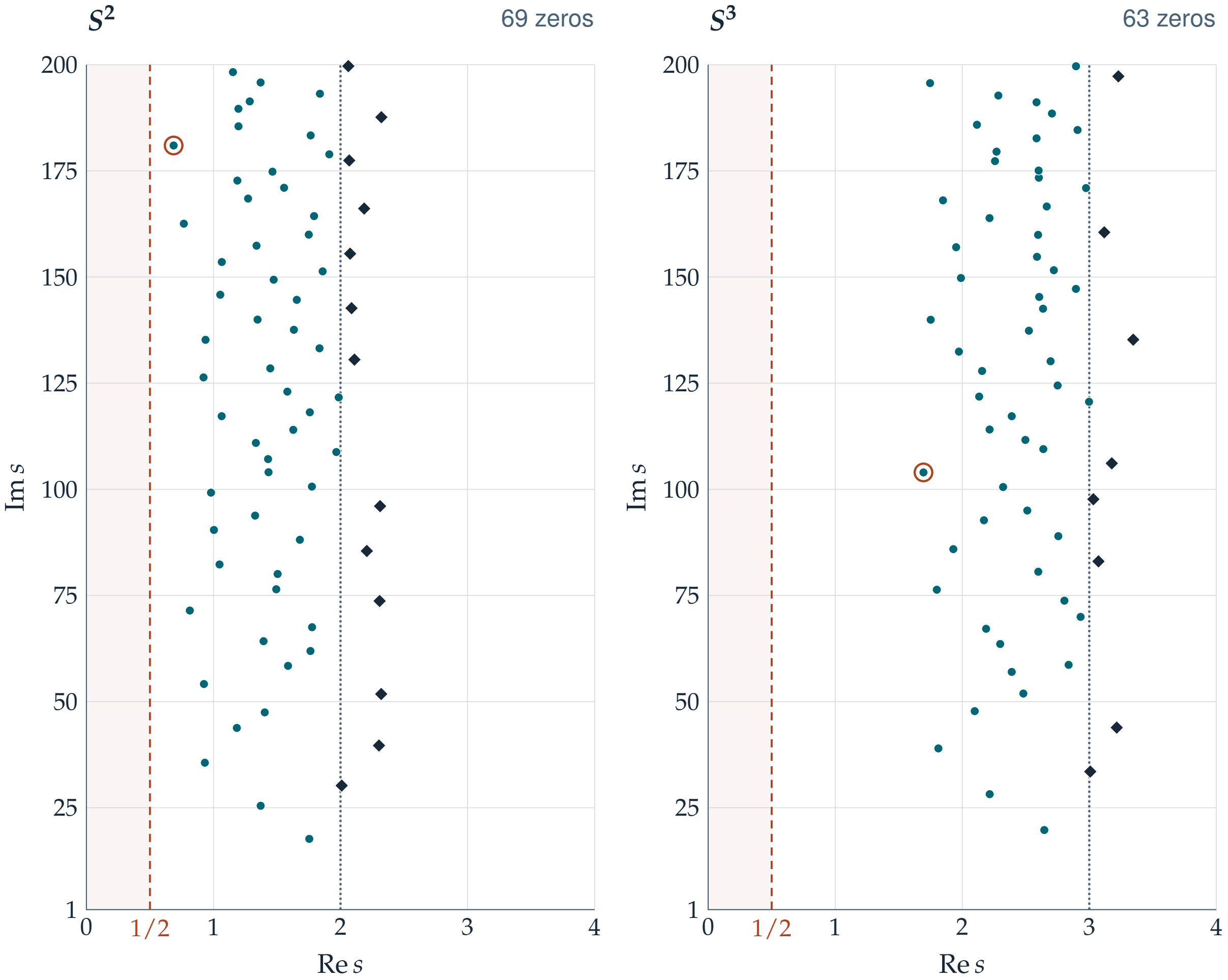

Figure~\ref{fig:zeros} shows all zeros with $1\le\Im s\le200$.
Of the $69$ zeros of $Z_2$, exactly $13$ satisfy $\Re s>2$.
Of the $63$ zeros of $Z_3$, exactly $8$ satisfy $\Re s>3$.
All are simple. Conjugation gives the corresponding zeros at negative heights.

\noindent\textbf{Completeness in a rectangle.}
Let $R=\{s:1/2\le\Re s\le5,\ 1\le\Im s\le200\}$.
We count the zeros in $R$ independently of the plotted points.
Using the enclosures of
Section~\ref{sec:finite}, \texttt{countplot.py} follows $U_X$ around
$\partial R$ counterclockwise from $1/2+i$, at $160$ bits with
$(K,J,M)=(58,12,14)$. We keep $X=58+(n-1)/2$ fixed, so the
nonvanishing factor $X^{s+1-n}/C_n$ contributes no winding.
The four side counts below give the numbers of subsegments on which
the image lies in a certified open half-plane. The signed sum includes
the return to the first label.
\[
\begin{array}{c|rrrr|r|r}
 n & \text{Bottom}&\text{Right}&\text{Top}&\text{Left}
 &\sum\delta &\text{Zeros}\\ \hline
 2 &125&517&28&3686&276&69\\
 3 &1329&532&16&30531&252&63
\end{array}
\]
Neither function vanishes on $\partial R$, and all poles are real.
The argument principle
gives the last column, counting multiplicities. For each $n$,
\texttt{checkplot.py} applies the preceding Rouch\'e test to the
centers in \texttt{plotzeros.csv} at $55$ digits of precision. The disks of radius $10^{-11}$
are pairwise disjoint, lie strictly inside $R$ with $\Re s<4$, and
avoid $\Re s=n$. Their number equals the contour count in each case.
This proves completeness in $R$ and the stated counts on either side
of the dotted lines.

\medskip\noindent\textbf{Outside the rectangle.}
Theorem~\ref{th:small} excludes nonreal zeros with $\Re s\le1/2$.
For $n=2,3$ and $k\ge2$, put $x=k+(n-1)/2\ge5/2$.
Then $d_{n,k}/(n+1)\le4x^2/15$ and $\lambda_k\ge8x^2/9$.
For $\Re s\ge5$ the first summand in \eqref{eq:spec} dominates, since
\[
 \left|\frac{n^{s/2}Z_n(s)}{n+1}-1\right|
 \le\frac4{15}\left(\frac{27}8\right)^{5/2}
 \left[\left(\frac25\right)^3+\int_{5/2}^{\infty}u^{-3}\diff u\right]<1 .
\]
Here we bounded $\sum_{k\ge2}x^{-3}$ by its first term and the
integral of the decreasing function $u^{-3}$ from $5/2$ onwards.

\subsection{How sharp is the lower bound?}
Put
\[
 \beta_n=\inf\{\Re\rho: Z_n(\rho)=0,\ \Im\rho\ne0\}.
\]
The set is nonempty by Section~\ref{sec:right}. In fact
$\beta_n>1/2$ for every fixed $n\ge2$. Choose
$1/2<c<n-1$. Theorem~\ref{thm:left} gives only finitely many
nonreal zeros with $\Re s\le c$. If there are any, the smallest
of their real parts is strictly greater than $1/2$ by
Theorem~\ref{con:strict}. Otherwise $\beta_n\ge c$.

In Figure~\ref{fig:zeros} the smallest real parts are approximately
$0.686410639$ for $Z_2$ and $1.694843940$ for $Z_3$. These are
minima over the indicated heights only.
The estimate for a fixed dimension does not determine the largest
common lower bound. The disk in the fourth row of the left half
of Table~\ref{tab:nonreal} gives
\[
 \tfrac12\ \le\ \inf_{n\ge2}\beta_n\ <\ 0.686410638884 .
\]
What is the exact value of this infimum? In particular, can a
sequence of nonreal zeros in unbounded dimensions have real parts
tending to $1/2$? The bound for $n\ge2$ gives no implication for
the classical Riemann hypothesis.

\section{Applications to Fourier multipliers and Mellin inversion}\label{sec:applications}
\subsection{Inverting a weighted sum of translations}
The strict bound gives an invertible Fourier multiplier on the boundary. For real $\sigma\le1/2$ and fixed $n\ge2$ set $\alpha=n-1/2-\sigma$. Theorem~\ref{thm:left} and the functional equation on the fixed line imply
\[
 |Z_n(\sigma+it)|\asymp_{n,\sigma} (1+|t|)^\alpha
 \qquad (|t|\to\infty).
\]
Indeed Stirling's formula gives the matching upper and lower powers in the comparison term, and the Euler product and $Q_n$ factor are uniformly bounded above and away from zero there. Assume $\sigma$ is neither a real zero nor a pole. Theorem~\ref{con:strict} excludes all other zeros on this line. By compactness the same two-sided estimate holds for all $t$.

For a Schwartz function $f$, define a Fourier multiplier $\mathcal M_{n,\sigma}$ by
$\widehat{\mathcal M_{n,\sigma}f}(t)=Z_n(\sigma+it)\widehat f(t)$, using $\widehat f(t)=\int f(x)e^{-itx}\diff x$. For $\sigma>n$ absolute convergence in $L^1$ identifies the multiplier with the weighted translate sum $\sum_k d_{n,k}\la_k^{-\sigma/2} f(x-\tfrac12\log\la_k)$. On a left line the multiplier is defined by meromorphic continuation of the symbol. No convergence of that translate sum is required there.

Use the norm $\|f\|_{H^r}^2=\int_{\R} (1+t^2)^r|\widehat f(t)|^2\diff t$. On a line $\sigma\le1/2$ containing no pole or zero, the two-sided estimate gives
\[
 \|\mathcal M_{n,\sigma}f\|_{H^{r-\alpha}}\asymp_{n,\sigma}\|f\|_{H^r}.
\]
Multiplication by $1/Z_n(\sigma+it)$ gives the reverse bounded map, so by density we have an isomorphism $H^r(\R)\to H^{r-\alpha}(\R)$ for each real $r$. Conversely, if the line is pole-free but has a zero at height $t_0$, choose unit vectors in $H^r$ with smooth Fourier transforms supported on $|t-t_0|<1/j$. Their image norms tend to zero by continuity. Thus no bounded inverse exists.

In particular Theorems~\ref{th:sign} and~\ref{con:strict} give the
boundary isomorphism in every dimension $n\ge2$,
\[
 \mathcal M_{n,1/2}\colon H^r(\R)\ \longrightarrow\ H^{r-n+1}(\R).
\]
Its inverse is the multiplier with symbol $1/Z_n(1/2+it)$.

\subsection{Real powers in a smoothed inverse Mellin transform}
The strict bound allows the initial contour to be the boundary
itself. Take $0<c\le1/2$ and $n\ge2$, and put
\[
 \mathcal K_{n,c}(x)=\frac{1}{2\pi i}
     \int_{c-i\infty}^{c+i\infty}
        \frac{e^{s^2} x^{-s}}{Z_n(s)}\diff s,\qquad x>0 .
\]
The factor $e^{s^2}$ gives Gaussian smoothing in the imaginary direction. Theorems~\ref{th:sign} and~\ref{con:strict} keep the denominator nonzero on the line. For any $d<c$ with no zero on $\Re s=d$, the residue theorem gives
\begin{equation}\label{eq:mellin}
 \mathcal K_{n,c}(x)=
 \sum_{\substack{Z_n(\rho)=0\\ d<\Re\rho<c}}
 \operatorname*{Res}_{s=\rho}\frac{e^{s^2}x^{-s}}{Z_n(s)}
 +O_{n,c,d}(x^{-d})\qquad (x\downarrow0).
\end{equation}
The sum runs over distinct zeros, each residue taken once. For the proof, apply Theorem~\ref{thm:left} uniformly in the strip $d\le\Re s\le c$. At large heights the reciprocal has at most polynomial growth there, so both horizontal integrals tend to zero by Gaussian decay. The remaining vertical integral is $O(x^{-d})$. At a pole of $Z_n$ its reciprocal extends holomorphically with value zero and gives no residue. The sum is finite by the same theorem and discreteness on the compact real interval.

Every zero contributing to \eqref{eq:mellin} is real by Theorem~\ref{con:strict}. By conjugation symmetry each term is $x^{-\rho}$ times a real polynomial in $\log x$, of degree one less than the multiplicity. For a simple zero it is $e^{\rho^2}x^{-\rho}/Z_n'(\rho)$. For example, for $S^2$ choose $d=-4$. The only term comes from $\rho$ near $-2.67210604$, and the error is $O(x^4)$. For $S^3$ the same choice of $c$ and $d=-3$ gives terms from the zero near $-1.45974854$ and the zero at $-2$, with error $O(x^3)$.

For comparison, a simple pair $\rho=\beta\pm i\gamma$ in a
residue expansion of this type would contribute
\[
 2x^{-\beta}\Re\left(
 \frac{e^{(\beta+i\gamma)^2}}{Z_n'(\beta+i\gamma)}
 e^{-i\gamma\log x}\right).
\]
The theorem excludes such oscillations in $\log x$ from
\eqref{eq:mellin}, including when $c=1/2$.

\clearpage
\phantomsection\addcontentsline{toc}{section}{Reproducibility and status}
\section*{Reproducibility and status}
The source archive contains the complete \LaTeX{} manuscript,
verification programs and reference transcripts. The computations
use \texttt{python-flint} 0.9.0 with FLINT 3.6.0 and Arb ball
arithmetic \cite{Arb}. In the extracted directory install the
dependency in \texttt{requirements.txt} and run
\texttt{python check\_all.py 5} with assertions enabled.
The optional argument sets the maximum worker count for the
parallel checks. The following table also permits separate runs.

\begin{center}
\small\renewcommand{\arraystretch}{1.23}
\begin{tabular}{@{}llp{.49\linewidth}@{}}
\toprule
Program & Precision & Check in the supplied run\\
\midrule
\texttt{high2.py} & 80 bits & 45,927 accepted intervals on $[500,64000]$.\\
\texttt{contours.py} & 110 bits & Winding numbers $-1,-2$, three further line segments and five rectangles.\\
\texttt{verify.py} & 110, 160 bits & Tail estimates and 21 windings in Table~\ref{tab:cases}.\\
\texttt{low.py} & 76 bits & 30,882 rectangles, both choices of parity.\\
\texttt{small\_h.py} & 100 bits & 1,584 gamma rectangles and integral bounds.\\
\texttt{middle.py} & 112 bits & 1,900 height intervals with relative error below $0.911$.\\
\texttt{strip.py} & 85 bits & 1,425 intervals with projection above $0.05002$ before the opposite term.\\
\midrule
\texttt{checkreal.py} & 80 decimal digits & 23 sign changes, with the tail bound included.\\
\texttt{checkexamples.py} & 55 decimal digits & 12 disjoint disks, each containing one simple zero.\\
\texttt{countplot.py} & 160 bits & Winding numbers $69$ and $63$ on $\partial R$.\\
\texttt{checkplot.py} & 55 decimal digits & All $132$ disks in Figure~\ref{fig:zeros} and their positions relative to $\Re s=n$.\\
\bottomrule
\end{tabular}
\end{center}

\paragraph{Role of each check.}
The first two programs enter Theorem~\ref{th:small}.
The driver \texttt{verify.py} runs \texttt{tails.py},
\texttt{wind.py} and \texttt{fast.py} for Sections~\ref{sec:tail}
and~\ref{sec:comp}. Each ray estimate must be below one, every
finite segment must receive an open half-plane label and every
winding must equal $-\lceil n/2\rceil$.

For $b\ge24$ the low-height calculation must exclude zero for
both signs. The small-height calculation verifies \eqref{eq:small-g}
and the stated integral inequalities. The comparison in
Section~\ref{sec:strictmiddle} requires a relative error below
$0.95$ on every interval. Section~\ref{sec:strip} requires a
projection greater than $0.05$ before the opposite term is
subtracted. The high-height estimates and the determination of
the continuous argument are analytic. The last four programs verify the
examples and Figure~\ref{fig:zeros} in Section~\ref{sec:examples}.
The proof of Theorem~\ref{con:strict} is independent of these four checks.

\paragraph{Verification status.}
All tests use enclosures for rounding error and analytic bounds
for truncation error. The programs compare the enclosures before
formatting their output. The numbers of subdivisions can vary
with the arithmetic library. The decisive tests are strict
inequalities, coverage without undecided segments and the
winding numbers. The analytic arguments and programs are
supplied for independent review. This manuscript has not
undergone external peer review.

\clearpage
\phantomsection
\par\medskip
\noindent\begin{minipage}{\linewidth}
\small
\textbf{Hao Xu}\\
Chongqing University of Technology\\
\href{mailto:haoxu@cqut.edu.cn}{\texttt{haoxu@cqut.edu.cn}}
\end{minipage}
\end{document}